\documentclass[12pt]{amsart}

\usepackage{amsmath,amsfonts,amsthm,amssymb}
\usepackage{hyperref}
\usepackage{tikz}
\usetikzlibrary{arrows.meta, positioning, calc}

\usepackage{xcolor}

\newcommand{\nodedistance}{0.5}
\newcommand{\circleinnersep}{1.6}

\usepackage{a4wide}
\usepackage{enumerate}
\usepackage{multicol, multirow, longtable}
\newtheorem{theorem}{Theorem}[section]
\newtheorem{lemma}[theorem]{Lemma}
\newtheorem{proposition}[theorem]{Proposition}

\newtheorem{definition}[theorem]{Definition}

\newtheorem{theo}{Theorem}

\newtheorem{coro}{Corollary}

\theoremstyle{remark}
\newtheorem{remark}[theorem]{Remark}

\newtheorem*{claim*}{Claim}

\numberwithin{equation}{section}

\newcommand{\kro}{\,\widehat{\oplus}\,}
\newcommand{\CP}{\mathbb{CP}}

\newcommand{\C}{\ensuremath{\mathbb{C}}}
\newcommand{\R}{\ensuremath{\mathbb{R}}}

\newcommand{\sph}{\mathbb{S}}
\newcommand{\g}[1]{\ensuremath{\mathfrak{#1}}}

\newcommand{\cal}[1]{\ensuremath{\mathcal{#1}}}

\DeclareMathOperator{\tr}{tr}

\DeclareMathOperator{\ind}{ind}
\DeclareMathOperator{\id}{Id}
\DeclareMathOperator{\Ad}{Ad}
\DeclareMathOperator{\ad}{ad}

\DeclareMathOperator{\spann}{span}
\DeclareMathOperator{\diag}{diag}
\DeclareMathOperator{\Ric}{Ric}

\DeclareMathOperator{\rank}{rank}

\renewcommand{\H}{\ensuremath{\mathbb{H}}}
\renewcommand{\Im}{\ensuremath{\mathrm{Im}}}
\newcommand{\T}{\ensuremath{\mathsf{T}}}
\renewcommand{\mod}[1]{\ensuremath{\;(\mathrm{mod\;}#1)}}

\newcommand{\spin}[1]{\ensuremath{\mathsf{Spin}_{#1}}}
\newcommand{\su}[1]{\ensuremath{\mathsf{SU}_{#1}}}
\renewcommand{\u}[1]{\ensuremath{\mathsf{U}_{#1}}}
\newcommand{\so}[1]{\ensuremath{\mathsf{SO}_{#1}}}
\newcommand{\oo}[1]{\ensuremath{\mathsf{O}_{#1}}}
\renewcommand{\sp}[1]{\ensuremath{\mathsf{Sp}_{#1}}}

\newcommand{\ff}{\ensuremath{\mathsf{F}_4}}
\newcommand{\ee}[1]{\ensuremath{\mathsf{E}_{#1}}}

\renewcommand{\gg}{\ensuremath{\mathsf{G}_2}}

\usepackage{parskip}

\begin{document}
\title[Normal homogeneous spaces with $\Ric_2>0$]{Normal homogeneous spaces with positive second intermediate Ricci curvature}

\author[J.~DeVito]{Jason DeVito}
\address{The University of Tennessee at Martin, Tennessee, USA}
\email{jdevito1@ut.utm.edu}

\author[M.~Dom\'{\i}nguez-V\'{a}zquez]{Miguel Dom\'{\i}nguez-V\'{a}zquez}
\address{CITMAga, 15782 Santiago de Compostela, Spain.\newline\indent Department of Mathematics, Universidade de Santiago de Compostela, Spain}
\email{miguel.dominguez@usc.es}

\author[D.~Gonz\'alez-\'Alvaro]{David Gonz\'alez-\'Alvaro}
\address{Universidad Polit\'ecnica de Madrid, Spain.}
\email{david.gonzalez.alvaro@upm.es}

\author[A.~Rodr\'iguez-V\'azquez]{Alberto Rodr\'iguez-V\'azquez}
\address{Department of Mathematics, Universidade de Santiago de Compostela, Spain}
\email{a.rodriguez@usc.es}


\begin{abstract}
 We classify compact normal homogeneous spaces with positive $2^{\text{nd}}$ intermediate Ricci curvature. As a consequence, the only spaces that admit such a metric are those with positive sectional curvature, classified by Berger in 1961 and Wilking in 1999, together with $W_6 = \su{3}/\mathsf{T}^2$, $\mathbb{S}^3\times \mathbb{S}^3$, $\mathbb{S}^7\times \mathbb{S}^7$, and their finite quotients.  Such quotients are all obtained via subgroups of $S_3$, $\mathbb{Z}_2^2,$ and $\mathbb{Z}_2^2$, respectively.  These include $\mathbb{R}P^3\times \mathbb{R}P^3$  and $\mathbb{R}P^7\times \mathbb{R}P^7$, and, apart from $W_6/\mathbb{Z}_2$, cannot admit metrics of positive sectional curvature. 
\end{abstract}



\maketitle



\section{Introduction}

A fundamental problem in Riemannian geometry is to understand how curvature conditions restrict the topology of the underlying manifold.  The case of positive sectional curvature, denoted by $\sec>0$, is particularly intriguing, as the collection of known compact examples is remarkably small. For a long time, the only known compact Riemannian manifolds with $\sec>0$ were CROSSes (compact rank one symmetric spaces). In 1961, Berger discovered two new examples \cite{Berger:normal}, namely the homogeneous spaces $B^7=\spin{5}/\spin{3}$ and $B^{13}=\su{5}/\sp{2}\mathsf{S}^1$ in dimensions 7 and 13, respectively. These findings came out as part of his classification of homogeneous spaces with a normal (homogeneous) metric of $\sec >0$. Recall that a metric on a compact homogeneous space $G/H$ is called \emph{normal} if it is the quotient of a bi-invariant metric on $G$. In 1999, Wilking \cite{wilking:pams} corrected a gap in Berger's classification and found a third example, $(\su{3}\times\so{3})/\u{2}$, which is diffeomorphic to the Aloff-Wallach space $W_{1,1}^7$. The complete list can be found in Table~\ref{TABLE:b1} below.

After Berger's work, during the 1970s, there was a series of papers which achieved the classification of simply connected homogeneous spaces with a (not necessarily normal) homogeneous metric of $\sec >0$. We refer to \cite{WZ:crelle} for a modern and complete classification. These works yielded new examples of $\sec>0$: three spaces by Wallach  $W^6=\su{3}/\mathsf{T}^2$, $W^{12}$ and $W^{24}$ \cite{Wa72}, and an infinite family due to Aloff-Wallach $W_{p,q}^7$ \cite{AW75}. 

After the homogeneous case was completed, the remaining known simply connected examples of $\sec >0$ were found among biquotients (i.e.\ quotients of homogeneous spaces) and cohomogeneity one manifolds, see \cite{Ziller:survey} for a survey. More precisely, Eschenburg \cite{Es82} found in 1982 a biquotient in dimension 6 and an infinite family in dimension 7, and Bazaikin \cite{Ba96} in 1996 found an infinite family of biquotients in dimension 13. Finally, in 2011 Grove-Verdiani-Ziller \cite{GVZ11} and Dearricott \cite{De11} constructed a cohomogeneity one $\sec>0$ metric on a $7$-dimensional space. Apart from these published works, since August 2026 more than thirty preprints have been posted in the arXiv presenting constructions of $\sec>0$ metrics. Representative examples include $\sec>0$ metrics on some products of spheres \cite{BH26,WULLE}, exotic spheres \cite{HLY26,GG26} (see also~\cite{PW08} for an earlier precedent) and cohomogeneity one manifolds~\cite{GQT}.

In this paper we consider spaces with positive $2^{\text{nd}}$-intermediate Ricci curvature, denoted by $\Ric_2>0$. Recall that a Riemannian manifold $M$ is said to have $\Ric_2>0$ if 
\[
\sec(x,y)+\sec(x,z)>0 \text{ for all orthonormal } x,y,z\in T_p M \text{ and any } p\in M.
\]
This belongs to a family of curvature conditions  $\Ric_k>0$, with $k\in\{1,\dots\dim M-1\}$, which interpolate between $\sec>0$ and $\Ric>0$, where $\Ric_2>0$ is the most restrictive next to $\sec>0$; see Section~\ref{sec:generalities} for more information and context. The study of these curvature conditions has become very active in recent years, see e.g.\ the collection of papers in~\cite{Mo}.

Examples of $\Ric_2>0$, other than those of $\sec >0$, have been constructed only very recently. There exist homogeneous spaces and biquotients which admit $\Ric_2>0$, and topologically different to the known $\sec>0$ examples as of July 2026, in dimensions $4,5,6,10,11,12,13,14$, see \cite{DDGR24}. This includes the following products of spheres: $\mathbb{S}^2\times\mathbb{S}^2$, $\mathbb{S}^2\times\mathbb{S}^3$, $\mathbb{S}^3\times\mathbb{S}^3$, $\mathbb{S}^6\times\mathbb{S}^7$ and $\mathbb{S}^7\times\mathbb{S}^7$.

The goal of this paper is to classify the compact homogeneous spaces $G/H$ which admit a normal metric of $\Ric_2>0$. 

\begin{theo}\label{thm:main}
	Let $\bar G$ be a compact connected Lie group and $\bar H$ a closed connected subgroup of $\bar G$ such that $\bar G/\bar H$ is simply connected and of dimension $\geq 3$. Assume $\bar G$ acts effectively on $\bar G/\bar H$. Then a normal homogeneous metric on $\bar G/\bar H$ has $\Ric_2>0$ if and only if it has $\sec >0$ or $(\bar G,\bar H)$ is isomorphic to $(G/C,H/C)$ for one of the triples $(G,H,C)$ in Table~\ref{table:main}. 
\end{theo}

\begin{table}[h!]\vspace{-1ex}
	\[
	\begin{array}{llllc} 
		\hline
		G & H  &  G/H & C & N_{G}(H)/H \\  
		\hline
		\su{3} & \mathsf{T}^2 & W^6 & \mathbb{Z}_3 & S_3  
		\\
		\su{2}\times\su{2}\times\su{2} & \Delta\su{2} & \mathbb{S}^3\times\mathbb{S}^3 & \mathbb{Z}_2 & \mathbb{Z}_2^2
		\\
		\spin{8} & \gg & \mathbb{S}^7\times\mathbb{S}^7 & \{1\} &\mathbb{Z}_2^2
		\\
		\hline 
	\end{array}
	\]\medskip
	\caption{Normal homogeneous spaces with $\Ric_2>0$ and without $\sec>0$. \label{table:main}}
\end{table}

In Theorem \ref{thm:main}, $\Delta \su{2}$ denotes the image of the diagonal embedding $A\mapsto (A,A,A)$ while in the other pairs the embedding is the standard one (which is unique for those pairs, up to inner automorphism). 

The spaces $(\su{2}\times\su{2}\times\su{2})/\Delta\su{2}$ and $\spin{8}/\gg$ were already known to carry normal metrics of $\Ric_2>0$; the first example is due to Wilking and the second one is due to the authors of the present paper in the recent work \cite{DDGR24}. As for $W^6=\su{3}/\mathsf{T}^2$, it was known since Wallach's work that it carries (not normal) homogeneous metrics of $\sec>0$, and here we prove that a normal metric has $\Ric_2>0$. The group $C$ is the kernel of the $G$-action on $G/H$, and corresponds to the intersection of $H$ with the center of $G$.

The fifth column in Table~\ref{table:main} is used to derive the classification of all (not necessarily simply connected) normal homogeneous spaces with $\Ric_2>0$ (note that those of $\sec >0$ have been classified, see \cite[Corollary]{WZ:crelle}). In more detail, if $(G,H)$ is in Table \ref{table:main} and $H'< G$ is a finite extension of $H$, then a bi-invariant metric on $G$ also descends to a $\Ric_2 > 0$ metric on $G/H'$.  As $H$ is normal in $H'$, it follows that $H' < N_{G}(H)$.  Thus, the computation of the normalizer $N_{G}(H)/H$ allows us to find non-simply connected normal homogeneous spaces of $\operatorname{Ric}_2 > 0$.  Conversely, given a non-simply connected normal homogeneous space $G/H'$ with $\operatorname{Ric}_2 > 0$ (but not $\sec > 0$), taking $H$ to be the identity component of $H'$, we find that the universal cover $G/H$ also has $\operatorname{Ric}_2 > 0$ but not $\sec > 0$.  In particular, the following corollary now follows easily from Theorem \ref{thm:main}.

\begin{coro}\label{cor:main}
Suppose $(G,H, N_{G}(H)/H)$ is a portion of one of the rows in Table \ref{table:main}.  Then for any $H'/H < N_{G}(H)/H$, a normal metric on the homogeneous manifold $G/H'$ has $\operatorname{Ric}_2 > 0$.  Conversely, any normal homogeneous manifold with $\operatorname{Ric}_2 > 0$ which does not have $\sec > 0$ is of this form.
\end{coro}

Theorem~\ref{thm:main} and Corollary~\ref{cor:main} yield the following non-simply connected spaces with normal homogeneous metrics of $\Ric_2>0$, see Remark~\ref{rem:quotients}. As quotients of $\mathbb{S}^k\times\mathbb{S}^k$ with $k\in\{3,7\}$ we get $\mathbb{R}P^k\times \mathbb{S}^k$, $\mathbb{R}P^k\times \mathbb{R}P^k$ and $(\mathbb{S}^k\times \mathbb{S}^k)/\{\pm (\id, \id)\}$, which is $\so{4}$ for $k=3$. None of them carry metrics of $\sec>0$ by Synge's Theorem.  Note that there are further quotients of $\mathbb{S}^k\times\mathbb{S}^k$ which are known to carry $\Ric_2>0$ metrics, see \cite[Theorem 9.1 and Proposition 9.5]{DDGR24}. Out of $W^6$ we get quotients with fundamental group $\mathbb Z_2$, $\mathbb Z_3$ and $S_3$ (the symmetric group or order $3$). Note that the $\mathbb Z_2$-quotient has a $\sec>0$ metric (see \cite[Corollary]{WZ:crelle}), whereas the $\mathbb Z_3$ and $S_3$-quotients cannot admit $\sec >0$ by Synge's Theorem.

Let us remark that the classification of homogeneous spaces with a (not necessarily normal) homogeneous metric with $\Ric_2>0$ is still open. Currently there exist two examples which carry such metrics apart from those in Theorem~\ref{thm:main}, namely $\spin{4}/\mathsf{S}^1\cong\mathbb{S}^2\times\mathbb{S}^3$ and $\spin{7}/\su{3}\cong\mathbb{S}^6\times\mathbb{S}^7$, see \cite[Theorem~F]{DDGR24}. Let us also mention that, by work of Wilking \cite[Remark~3, p.~666]{Wi06}, any homogeneous space with $\Ric_2>0$ and dimension greater than $3600$ is homotopy equivalent to a CROSS, hence it is diffeomorphic to a CROSS and thus has a homogeneous metric of $\sec > 0$.

Note from Theorem~\ref{thm:main} that each of the three pairs $(G,H)$ from Table~\ref{table:main} allows an intermediate Lie subgroup $H< K< G$. That is, for a normal homogeneous metric on $G/H$ with $\Ric_2>0$, the identity component of $H$ is not a maximal connected subgroup of $G$, unless the metric is of $\sec>0$. In particular, the corresponding homogeneous spaces $G/H$ in Table~\ref{table:main} are not strongly isotropy irreducible.  We recall that $G/H$ is called strongly isotropy irreducible if the connected component of the isotropy group acts irreducibly (see \cite{Wolf:Acta, WZ:isotropy} for more information on this notion). Consequently, among strongly isotropy irreducible spaces, a normal metric of $\Ric_2>0$ has in fact $\sec>0$. At the same time, all (not necessarily normal) homogeneous metrics on isotropy irreducible spaces are normal, up to scaling. Combining both facts we can remove the normality assumption, thus providing a first step towards the classification of general homogeneous spaces with $\Ric_2>0$ by considering those spaces with exactly one isotropy summand. 

\begin{coro}
Let $G/H$ be strongly isotropy irreducible Riemannian homogeneous space with $\Ric_2>0$. Then $G/H$ has $\sec>0$.
\end{coro}

Let us outline the proof of  Theorem~\ref{thm:main} together with the organization of the paper. The crucial property of normal homogeneous spaces $G/H$ is that their sectional curvature quantities can be computed in terms of Lie brackets of their tangent space, which is identified with the orthogonal complement $\g{p}$ of the Lie subalgebra $\g{h}$ of $\g{g}$. Specifically, the problem reduces to the determination of those compact Lie algebra pairs $\g{h}\subset\g{g}$ such that the integer
\[
b(\g{h}\subset\g{g})=\max_{x\in\g{p}\setminus\{0\}}\dim Z_\g{p}(x),
\]
introduced in~\cite{DGM}, is less than or equal to two, where $Z_\g{p}(x)$ denotes the centralizer in $\g{p}$ of an element $x$. The case $b=1$ corresponds to spaces whose normal homogeneous metrics have $\sec>0$, whereas $b=2$ means that normal homogeneous metrics on $G/H$ have $\Ric_2>0$ but not $\sec>0$.
We recall these and other related definitions and basic facts in Section~\ref{sec:generalities}, where we also state the Lie algebraic version of Theorem~\ref{thm:main}. In Section~\ref{SEC:estimating_b} we state some known results and derive new results proving lower bounds to $b(\g{h}\subset\g{g}$).  We then apply these bounds to some concrete examples. In Section~\ref{sec:complex} we review  Dynkin's classification of all maximal (proper) subalgebras $\g{h}\subset\g{g}$, which is fundamental to our approach. In Section~\ref{SEC:certain_pairs} we estimate $b$ in some explicit pairs $\g{h}\subset\g{g}$. In Section~\ref{sec:maximal}  we show that if $\g{h}\subset\g{g}$ is maximal then $b\neq 2$, that is, the associated normal homogeneous space does not have $\Ric_2>0$ unless it has $\sec>0$. In Section~\ref{sec:triples} we complete the classification in the case where $\g{h}\subset\g{g}$ is non-maximal. Finally, in Section~\ref{sec:algebras_groups} we determine which group pairs $(G,H)$ realize the allowed Lie algebra pairs $\g{h}\subset\g{g}$.

\subsection*{Acknowledgements} 

This paper grew out of conversations at the Workshop on Manifolds with Symmetries, which took place at the  Universit\"at Stuttgart in 2022. Also, the authors have benefited from visits to the Université Libre de Bruxelles, the Universidad Politécnica de Madrid, and the Universidade de Santiago de Compostela, as well as from a Leibniz fellowship for a research stay at Mathematisches Forschungsinstitut Oberwolfach in 2024. These visits were crucial to advance several aspects of this paper. We thank all these institutions for their hospitality and favorable working conditions.

After completion of a first draft of this article, Lee Kennard and Lawrence Mouillé shared that they had AI perform this classification, agreeing with our results. We thank them for informing us about it.

The first author is grateful to be supported by NSF DMS 2405266. The second author has been supported by grant PID2025-175773NB-I00 funded by MICIU/AEI/10.13039/ 501100011033. The third author has been supported by grant PID2024-158664NB-C21 from the Agencia Estatal de Investigación and the Ministerio de Ciencia, Innovación y Universidades
(Spain). The fourth author acknowledges support from the program Ram\'on y Cajal with grant number
RYC2024-050605-I funded by MICIU/AEI/10.13039/501100011033 and by ESF+.


\section{From normal homogeneous spaces to Lie algebra pairs}\label{sec:generalities}

Here we recall the characterization of positive $k$-intermediate Ricci curvature on normal homogeneous spaces in terms of Lie brackets in pairs of Lie algebras $\g{h}\subset\g{g}$, and we recall the definition of the invariant $b$. In Theorem~\ref{thm_classification_b_2} below we state the algebraic result behind Theorem~\ref{thm:main}. We also recall the classification of pairs $\g{h}\subset\g{g}$ with $b=1$, which correspond to normal homogeneous spaces of $\sec >0$.

A Riemannian manifold $M^n$ is said to have $\Ric_k>0$ if $\sum\sec(x,y_i)>0$ for all orthonormal sets $\{x,y_1,\dots,y_k\}$ of vectors in $T_pM$ and for all $p\in M$. Note that $\Ric_1>0$ and $\Ric_{n-1}>0$ correspond to the classical notions of positive sectional $\sec>0$ and positive Ricci curvature $\Ric>0$, respectively. Also, it is straightforward to see that $\Ric_k>0$ implies $\Ric_{k+1}$, thus they constitute an interpolating set of conditions between $\sec>0$ and $\Ric>0$.

Let $G$ be a compact connected Lie group and $H$ a closed subgroup of $G$. Then $G/H$ is a homogeneous space and we can endow it with a normal homogeneous metric. Recall that a normal (homogeneous) metric on $G/H$ is the quotient of a bi-invariant metric on $G$, and is determined by the choice of an $\Ad(G)$-invariant inner product on $\g{g}$, the Lie algebra of $G$. To each homogeneous space $G/H$ we can associate an integer $b(G/H)$ as follows. In case $G/H$ has finite fundamental group, we define 
$$
b(G/H)=\min\{k\in\{1,\dots, \dim G/H-1\}\; :\; \text{a normal metric has } \Ric_k>0 \}.
$$
It turns out that the minimum $k$ for which $\Ric_k>0$ is the same for all normal metrics on $G/H$ \cite[Corollary~3.3]{DGM}. Observe that $b(G/H)$ is well defined since, by \cite{Berestovski}, a normal metric on $G/H$ has positive Ricci curvature. In contrast, if $G/H$ has infinite fundamental group, by Bonnet-Myers theorem $G/H$ cannot admit any metric of $\Ric>0$; in this case we define $b(G/H)=\dim G/H$.

In this terminology, spaces $G/H$ with $b(G/H)=1$ correspond to normal homogeneous spaces of $\sec>0$, which were classified by Berger with an omission fixed by Wilking, as explained in the introduction. On the other side, those $G/H$ with $b(G/H)=\dim G/H -1$ have recently been classified and correspond to those which locally split off a factor isometric to a round $2$-sphere $\mathbb S^2$, see \cite[Theorem~C]{DGM}. 

Note that normal homogeneous spaces $G/H$ with $\Ric_2>0$ are precisely those $G/H$ with $b(G/H)\in\{1,2\}$. Since $G/H$ with $b(G/H)=1$ have been classified, the core of this paper consists in classifying those $G/H$ with $b(G/H)=2$. 

Let us mention that $b(G/H)$ has been only determined for few homogeneous spaces. Roughly, apart from the cases $b\in\{1,2,\dim G/H -1\}$ discussed above, it has only been computed for symmetric spaces, see \cite{DGM,AQZ}.

As we explain next, determining $b$ for a given $G/H$ simplifies to Lie bracket computations.

Let $\g{g}$ be a compact Lie algebra and $\g{h}$ a Lie subalgebra of $\g{g}$. Endow $\g{g}$ with an $\ad(\g{g})$-invariant inner product $\langle \cdot,\cdot\rangle$. Consider the orthogonal complement $\g{p}=\g{h}^\perp$ of $\g{h}$ in $\g{g}$ with respect to this inner product. Then we define
\begin{equation}\label{eq:characterization_b}
b(\g{h}\subset\g{g})=\max_{x\in\g{p}\setminus\{0\}}\dim Z_\g{p}(x),
\end{equation}
where $Z_\g{p}(x)=\{y\in\g{p}:[x,y]=0\}$ is the centralizer of $x$ in $\g{p}$. This integer is independent of the $\ad(\g{g})$-invariant inner product chosen on $\g{g}$, see \cite[Corollary~3.3]{DGM}. The crucial property of normal homogeneous spaces is the following, see~\cite[Proposition~3.1]{DGM} and~\cite[Section 2]{DDGR24} for a proof.

\begin{proposition}
For any homogeneous space $G/H$ it holds that 
$$
b(G/H)=b(\g{h}\subset\g{g}),
$$
where $\g{g}$ and $\g{h}$ are the Lie algebras of $G$ and $H$, respectively.
\end{proposition}

Both at the level of Lie group $(G,H)$ or Lie algebra pairs $\g{h}\subset\g{g}$ there is a natural equivalence relation. As for groups, let $G$, $G'$ be two compact connected Lie groups, and $H<G$, $H'<G'$ two closed subgroups. We say that $(G,H)$ and $(G',H')$ are \emph{pair-isomorphic} if there is a Lie group isomorphism $\varphi\colon G\to G'$ such that $\varphi(H)=H'$.  

At the Lie algebra level, we use the following equivalent notion, see~\cite{KerrTapp}. We will say two pairs $\g{h}\subset \g{g}$ and $\g{h}'\subset\g{g}'$ are \emph{pair-isomorphic} if there is a Lie algebra isomorphism $\varphi\colon \g{g}\to\g{g}'$ such that $\varphi(\g{h})=\g{h}'$. 

It is clear that if $\g{h}\subset \g{g}$ and $\g{h}'\subset\g{g}'$ are pair-isomorphic, then $b(\g{h}\subset \g{g})=b(\g{h}'\subset\g{g}')$. Equivalently, if $(G,H)$ and $(G',H')$ are pair-isomorphic then $b(G/H)=b(G'/H')$.

\begin{remark}\label{rem:iterated_conjugacy}
	Let $\g{k}\subset\g{g}$ be a pair of compact Lie algebras, and let $\g{h}\subset\g{k}$ and $\g{h}'\subset\g{k}$ be pair-isomorphic subalgebras of $\g{k}$. If the pair-isomorphism $\varphi\colon\g{k}\to\g{k}$ between $\g{h}\subset\g{k}$ and $\g{h}'\subset\g{k}$ is an inner automorphism of $\g{k}$, then $\g{h}\subset\g{g}$ and $\g{h}'\subset\g{g}$ are pair-isomorphic (and hence they have equal $b$). 
	However, if $\varphi$ is an outer automorphism, then $\g{h}\subset\g{g}$ and $\g{h}'\subset\g{g}$ may be non-pair-isomorphic and their $b$'s can be different. An example is given by $\g{g}=\g{spin}_{9}$, $\g{k}=\g{spin}_{8}$, and $\g{h}\cong \g{h}'\cong \g{spin}_{7}$ given by the standard and spin embeddings into $\g{spin}_{8}$, respectively. In the case of $\g{h}\subset\g{g}$ we observe the existence of an intermediate subalgebra $\g{so}_7\subset\g{so}_2\oplus\g{so}_7\subset\g{so}_9$, so $b(\g{h}\subset\g{g})\geq b(\g{so}_2\oplus\g{so}_7\subset\g{so}_{9})=7$, where the inequality follows from Lemma~\ref{lemma:nested} below and $b(\g{so}_2\oplus\g{so}_7\subset\g{so}_{9})=7$ is known because it corresponds to a symmetric space, see \cite[Table~2]{DGM}. On the other hand $\g{h}'\subset\g{g}$ corresponds to Type~4 in Table~\ref{TABLE:b1}, so it has $b=1$.
\end{remark}

\begin{remark}\label{rem:pair-isomorphism_versus_conjugacy}
	Unless otherwise stated, in this paper we will  consider pairs up to pair-isomorphism. In particular, the discussion of $b$ of maximal (proper) subalgebras $\g{h}\subset\g{g}$ in Section~\ref{sec:maximal}, as well as the known classifications reviewed in Tables~\ref{table:extended2} and~\ref{TABLE:b1}, are given up to pair-isomorphism. However, in some parts, the equivalence relation under consideration is that of inner conjugacy, for example when we list certain maximal subalgebras of compact simple Lie algebras, as in Tables~\ref{table:S-sub_exceptional} and~\ref{table:maximal_of_classical} (in this case, only for $\g{g}\in\{\g{su}_n,\g{sp}_n\}$). In Table~\ref{table:maximal_of_classical}, for $\g{g}=\g{so}_n$, the list is given up to conjugation by an element of the Lie group $\mathsf{O}_n$; clearly, conjugation in $\mathsf{O}_n$ yields pair-isomorphic pairs. 
\end{remark}

One way to construct a new pair from a given one $\mathfrak{h}\subset \mathfrak{g}$ is to take the direct sum with another Lie algebra $\mathfrak{h}\oplus\mathfrak{k}\subset \mathfrak{g}\oplus \mathfrak{k}$, however $b(\mathfrak{h}\subset \mathfrak{g})=b(\mathfrak{h}\oplus\mathfrak{k}\subset \mathfrak{g}\oplus \mathfrak{k})$. At the group level, given a pair $(H,G)$ one can construct a new one as $(H\times K,G\times K)$ but the corresponding homogeneous spaces are diffeomorphic, the difference being that $G\times K$ does not act effectively. To avoid these trivialities, we will say that a pair $\g{h}\subset\g{g}$ is \emph{reduced} if $\g{h}$ and $\g{g}$ share no common nonzero ideals (see again~\cite{KerrTapp}).

Now we are ready to state the Lie algebra version of Theorem~\ref{thm:main}.

\begin{theorem}\label{thm_classification_b_2}
Suppose $\g{h}\subset\g{g}$ is a reduced pair with $\dim\g{g}-\dim\g{h}>2$. Then $b= 2$ if and only if $\g{h}\subset\g{g}$ is pair-isomorphic to one of the following:
\begin{enumerate}[\rm(1)]
\item $\Delta \g{so}_3 \subset\g{so}_3\oplus\g{so}_3\oplus\g{so}_3$,
\item $\g{t}^2 \subset\g{su}_{3} $, or
\item $\g{g}_2\subset\g{so}_{8}$.
\end{enumerate}
\end{theorem}

Here $\Delta  \g{so}_3$ denotes the diagonal embedding $x\mapsto (x,x,x)$, while in (2) and (3) the embedding is the standard one (which is unique for those pairs, up to inner automorphism).

The proof of Theorem~\ref{thm_classification_b_2} will be achieved in Section~\ref{sec:triples}, and it will be a consequence of Theorem~\ref{thm:maximal_b_neq_2} and Propositions~\ref{prop:fiber_1_base_maximal} and \ref{prop:fiber_b_1}. 

To finish this section we recall in Table~\ref{TABLE:b1} the well-known classification of pairs $\g{h}\subset\g{g}$ with $b=1$ \cite{Berger:normal,wilking:pams}. This table has been extracted from \cite{KerrTapp} and we refer to that paper or to \cite[Section~5]{DDGR24} for information on the embeddings. In each case $n$ can be taken to be $\geq 1$, so the case of Type 1 with $n=1$ is the pair $\{0\}\subset\g{so}_2$ whose corresponding homogeneous space is a one-dimensional circle. Note that this table contains all the intermediate subalgebras in $\g{h}\subset\g{g}$, and also the diffeomorphism type of the simply connected associated homogeneous manifold $G/H$. We will use this table throughout the article.

\begin{center}
\begin{table}
\caption{Reduced pairs with $b=1$.}
\begin{tabular}{c l l c} 
 \hline
Type & $G/H$ & $\g{h}\subset$ any intermediate subalgebras $\subset\g{g}$\\\hline
1 & $\sph^n$ & $\g{so}_n\subset\g{so}_{n+1}$\\ 
2 & $\sph^{2n+1}$ & $\g{su}_n\subset\g{u}_n\subset\g{su}_{n+1}$\\ 
3 & $\sph^{4n+3}$ & $\g{sp}_n\subset\g{u}_1\oplus\g{sp}_n\subset\g{sp}_1\oplus\g{sp}_n\subset\g{sp}_{n+1}$\\ 
4 & $\sph^{15}$ & $\g{spin}_7^{+}\subset\g{spin}_8\subset\g{spin}_9$\\ 
5 & $\sph^{7}$ & $\g{g}_2\subset\g{spin}_7$\\ 
6 & $\sph^{6}$ & $\g{su}_3\subset\g{g}_2$\\ 
7 & $\CP^{n}$ & $\g{u}_n\subset\g{su}_{n+1}$\\ 
8 & $\CP^{2n+1}$ & $\g{sp}_n\oplus\g{u}_1\subset\g{sp}_n\oplus\g{sp}_1\subset\g{sp}_{n+1}$ \\ 
9 & $\mathbb{HP}^{n}$ & $\g{sp}_n\oplus\g{sp}_1\subset\g{sp}_{n+1}$\\
10 & $\mathbb{OP}^{2}$ & $\g{spin}_9\subset\g{f}_{4}$\\
11 & $B^7$ & $\g{so}_3^{\max}\subset\g{so}_5$\\
12 & $B^{13}$ & $\g{sp}_2\oplus\g{u}_1\subset\g{u}_4\subset\g{su}_5$\\
13 & $W_{1,1}^7$ & $\Delta\g{u}_2\subset\g{u}_2\oplus\g{so}_3\subset\g{su}_3\oplus\g{so}_3$\\
14 & $\sph^{2n+1}$ & $\g{u}_n\subset\g{u}_1\oplus\g{u}_n\subset\g{u}_{n+1}$\\ 
15 & $\sph^{4n+3}$ & $\g{sp}_n\oplus\Delta\g{u}_1\subset\g{sp}_n\oplus\g{u}_1\oplus\g{u}_1\subset\g{sp}_n\oplus\g{sp}_1\oplus\g{u}_1\subset\g{sp}_{n+1}\oplus\g{u}_1$\\ 
16 & $\sph^{4n+3}$ & $\g{sp}_n\oplus\Delta\g{sp}_1\subset\g{sp}_n\oplus\g{sp}_1\oplus\g{sp}_1\subset\g{sp}_{n+1}\oplus\g{sp}_1$\\ 
 \hline
\end{tabular}\label{TABLE:b1}
\end{table}
\end{center}


\section{Estimating $b$}\label{SEC:estimating_b}

In Section~\ref{subsec:lemmas} we will derive some general results to estimate $b$. Then, we compute or bound $b$ in some particular examples: in Section~\ref{subsec:particular} we consider Wallach flag manifolds, Aloff-Wallach spaces and pairs $\g{h}\subset\g{g}$ with $\g{h}$ abelian, and in Section~\ref{subsec:Kronecker} we consider the case where $\g{h}$ is a Kronecker sum subalgebra of a classical Lie algebra.

\subsection{Some general lemmas}\label{subsec:lemmas}\hfill

We will now recall and derive several rather general results that will be very helpful for estimating $b$. The first one bounds $b$ in terms of the rank of the Lie algebras \cite[Proposition~3.8]{DGM}.

\begin{lemma}\label{lemma:corank}
For any pair $\g{h}\subset\g{g}$ of compact Lie algebras we have 
$$b(\g{h}\subset\g{g})\geq \rank \g{g}-\rank \g{h}.$$
\end{lemma}

The second one is very useful when there is an intermediate algebra \cite[Lemma~2.3(b)]{DDGR24}.

\begin{lemma}\label{lemma:nested}
	If $\g{h}\subset\g{k}\subset\g{g}$ is a nested triple of compact Lie algebras, then:
$$b(\g{h}\subset\g{g})\geq \max\{b(\g{k}\subset\g{g}),b(\g{h}\subset\g{k})\}.$$
\end{lemma}

Next we observe that Lemma~\ref{lemma:nested} generalizes to some situations where there is an intermediate subspace that is not necessarily a subalgebra of $\g{g}$.

\begin{lemma}\label{lemma:S-sub_orthogonal}
	Let $\g{h}\subset\g{g}$ be a pair of compact Lie algebras such that $\g{h}$ is a Lie algebra direct sum $\g{h}=\g{h}_1\oplus\g{h}_2$. Assume that there is a Lie subalgebra $\g{k}$ of $\g{g}$ with $\g{h}_1\subset \g{k}$ and $\g{k}\perp \g{h}_2$ with respect to some $\ad(\g{g})$-invariant inner product on $\g{g}$. Then 
$$b(\g{h}\subset\g{g})\geq b(\g{h}_1\subset\g{k}).$$	
\end{lemma}
\begin{proof}
By assumption we have the vector space inclusions 
$$
\g{h}_1\oplus\g{h}_2\subset\g{k}\oplus\g{h}_2\subset\g{g}.
$$
Note that $\g{k}\oplus\g{h}_2$ is not a Lie subalgebra in general, so Lemma~\ref{lemma:nested} does not apply here. By the definition of $b$ in Equation~\eqref{eq:characterization_b}, it is enough to show that:
\begin{equation}\label{eq:inclusion_Z}
Z_{\g{h}_1^\perp\cap\g{k}}(x)\subset Z_{\g{h}^\perp}(x)
\end{equation}
for any $x\in \g{h}_1^\perp\cap\g{k}$. For that, observe that $\g{h}^\perp=(\g{h}_1\oplus\g{h}_2)^\perp =\g{h}_1^\perp\cap\g{h}_2^\perp$. Since $\g{k}\perp\g{h}_2$, it follows that $\g{k}\subset\g{h}_2^\perp$ and hence $\g{h}_1^\perp\cap\g{k}\subset\g{h}^\perp$. This clearly implies Equation~\eqref{eq:inclusion_Z}.
\end{proof}

Now we present a result which gives lower bounds for $b$ and will be very useful in this work. Recall that a pair of compact Lie algebras $\g{k}\subset\g{g}$ is called a symmetric pair if $[\g{p},\g{p}]\subset\g{k}$. In this case, the maximal dimension of an abelian subspace of $\g{p}$ is well defined, and is called the rank of the pair, which will be denoted by $\rank(\g{k}\subset\g{g})$.

\begin{proposition}\label{lem:b_subalgebra_k}
Let $\g{h}\subset\g{g}$ be a pair of compact Lie algebras. Suppose there exists a subalgebra $\g{k}$ of $\g{g}$ such that $\g{k}\subset\g{g}$ is a symmetric pair and 
\begin{equation}\label{eq:hypothesis_subalgebra_k}
\dim\g{g} - \dim\g{h} - \dim\g{k} +\rank\g{h}+\rank\g{k}-\rank\g{g} >0.
\end{equation}
Then it holds that
$$
b(\g{h}\subset\g{g})\geq \rank(\g{k}\subset\g{g})-\dim\g{g}-\dim \g{h}+2\dim\g{k}+1.
$$
\end{proposition}

\begin{remark}
Proposition~\ref{lem:b_subalgebra_k} may seem unnatural at first glance, but the idea behind it is simple. Instead of estimating $b(\g{h}\subset\g{g})$ directly, 
one does so by considering an auxiliary subalgebra $\g{k}$ of $\g{g}$. 
First, condition~\eqref{eq:hypothesis_subalgebra_k}, which is just a convenient refinement of the condition $\dim\g{h}^\perp+\dim\g{k}^\perp>\dim\g{g}$, guarantees the existence of a nonzero $x\in \g{h}^\perp$ that also lies in $\g{k}^\perp$. Second, given such an $x$, one has $b(\g{h}\subset\g{g})\geq \dim Z_{\g{h}^\perp}(x)=\dim Z_\g{g}(x)\cap\g{h}^\perp\geq \dim Z_\g{g}(x)-\dim\g{h}$. But $Z_\g{g}(x)\supset\R x\oplus Z_\g{k}(x)$, and $Z_\g{k}(x)$ is nothing but the Lie algebra of the isotropy at $x$ of the $K$-action on $\g{k}^\perp$, which can be written in terms of the rank of the naturally associated symmetric space $G/K$. This essentially yields the conclusion.
\end{remark}

\begin{proof} 
	Let  $\g{t}_\g{g}$ be a maximal abelian subalgebra of $\g{g}$ that contains a maximal abelian subalgebra $\g{t}_\g{h}$ of $\g{h}$. Notice that there is a Lie subalgebra $\tilde{\g{k}}$ of $\g{g}$ that is conjugated to $\g{k}$ in $\g{g}$ and admitting a maximal abelian subalgebra $\g{t}_{\tilde{\g{k}}}$  with $\g{t}_{\tilde{\g{k}}}\subset\g{t}_\g{g}$. 
	
	We shall show that $\g{h}^\perp\cap\tilde{\g{k}}^\perp\neq 0$. For that, note that $\g{t}_\g{h}\cap\g{t}_{\tilde{\g{k}}}$ is contained in a maximal abelian subalgebra $\g{t}_{\g{h}\cap\tilde{\g{k}}}$ of $\g{h}\cap\tilde{\g{k}}$. Then 
	\begin{align*}
		\dim \g{h}\cap \tilde{\g{k}}&\geq \rank \g{h}\cap\tilde{\g{k}}=\dim \g{t}_{\g{h}\cap\tilde{\g{k}}}\geq \dim \g{t}_{\g{h}}\cap\g{t}_{\tilde{\g{k}}} 
		=  \dim \g{t}_{\g{h}}+ \dim\g{t}_{\tilde{\g{k}}}-\dim \g{t}_{\g{h}}+\g{t}_{\tilde{\g{k}}}\\&\geq\dim \g{t}_{\g{h}}+ \dim\g{t}_{\tilde{\g{k}}}-\dim \g{t}_{\g{g}}=\rank \g{h}+\rank \tilde{\g{k}} - \rank \g{g}.
	\end{align*}
	This, along with the assumption \eqref{eq:hypothesis_subalgebra_k} in the statement, yields
$$
	\dim \g{g}-\dim\g{h}-\dim\tilde{\g{k}}+\dim\g{h}\cap \tilde{\g{k}}>0.
$$
	
By adding $\dim\g{g}-\dim\g{h}\cap\tilde{\g{k}}$ to both sides of this inequality, we get
\begin{equation}\label{EQ:ineq}
	\dim \g{h}^\perp+\dim \tilde{\g{k}}^\perp> \dim \g{g}-\dim \g{h}\cap\tilde{\g{k}}=\dim(\g{h}\cap\tilde{\g{k}})^\perp.
\end{equation}
At the same time, since $\g{h}^\perp$ and $\tilde{\g{k}}^\perp$ are subspaces of $(\g{h}\cap\tilde{\g{k}})^\perp$ we conclude that $\g{h}^\perp +\tilde{\g{k}}^\perp$ is a subspace of $(\g{h}\cap\tilde{\g{k}})^\perp$. Together with Grassmann's formula we get:
\begin{align*}
\dim (\g{h}^\perp\cap\tilde{\g{k}}^\perp)\geq \dim \g{h}^\perp+\dim \tilde{\g{k}}^\perp -\dim (\g{h}\cap\tilde{\g{k}})^\perp,
\end{align*}
whose right-hand side is positive by the inequality in \eqref{EQ:ineq}. Thus $\g{h}^\perp\cap\tilde{\g{k}}^\perp\neq 0$.

Now let then $x$ be a nonzero vector in $\g{h}^\perp\cap\tilde{\g{k}}^\perp$. 
	Taking into account that $Z_{\tilde{\g{k}}}(x)\oplus\R x\subset Z_{\g{g}}(x)$, we have	
	\begin{align}\label{eq:S-lemma}
		\nonumber b(\g{h}\subset\g{g})\geq \dim Z_{\g{h}^\perp}(x)&=\dim Z_{\g{g}}(x)\cap\g{h}^\perp\geq \dim Z_{\g{g}}(x)+\dim \g{h}^\perp-\dim\g{g}
		\\&\geq \dim Z_{\tilde{\g{k}}}(x)-\dim \g{h}+1.
	\end{align}
	Let $G$ be a compact Lie group with Lie algebra $\g{g}$, and let $\tilde{K}$ be the connected closed subgroup of $G$ with Lie algebra $\tilde{\g{k}}$. The cohomogeneity of the adjoint $\tilde{K}$-action on $\tilde{\g{k}}^\perp$ satisfies $\mathrm{cohom}(\tilde{K},\tilde{\g{k}}^\perp)=\min_{x\in\tilde{\g{k}}^\perp}(\dim \tilde{\g{k}}^\perp-\dim \tilde{K}/\tilde{K}_x)$, where $\tilde{K}_x$ is the isotropy subgroup of the $\tilde{K}$-action at $x$. Note that the Lie algebra of $\tilde{K}_x$ is $Z_{\tilde{\g{k}}}(x)$. Then, we obtain that $\dim Z_{\tilde{\g{k}}}(x)=\dim \tilde{K}_x\geq \mathrm{cohom}(K,\tilde{\g{k}}^\perp)-\dim\tilde{\g{k}}^\perp+\dim \tilde{K}$ for all $x\in\tilde{\g{k}}^\perp$. Inserting this into~\eqref{eq:S-lemma}, we get
	\begin{align*}
	b(\g{h}\subset\g{g})&\geq \mathrm{cohom}(\tilde{K},\tilde{\g{k}}^\perp)-\dim\tilde{\g{k}}^\perp+\dim \tilde{\g{k}}-\dim \g{h}+1
	\\
	&=\mathrm{cohom}(K,\g{k}^\perp)-\dim\g{g}+2\dim\g{k}-\dim\g{h}+1,
	\end{align*}
	where we have used that $\tilde{\g{k}}$ and $\g{k}$ are conjugate subalgebras of~$\g{g}$, and $\dim\g{k}^\perp=\dim\g{g}-\dim\g{k}$. Finally, since by hypothesis $\g{k}\subset\g{g}$ is a symmetric pair, the  cohomogeneity of its associated isotropy representation agrees with its rank, namely $\mathrm{cohom}(K,\g{k}^\perp)=\rank G/K=\rank (\g{k}\subset\g{g})$. Taking this into account, we conclude
	\[
	b(\g{h}\subset\g{g})\geq \rank (\g{k}\subset\g{g})-\dim\g{g}-\dim \g{h}+2\dim\g{k}+1.\qedhere
	\]
\end{proof}

\begin{remark}
	The proof of Proposition~\ref{lem:b_subalgebra_k} actually shows that if $\g{k}\subset\g{g}$ is any Lie subalgebra (not necessarily a symmetric pair) satisfying condition~\eqref{eq:hypothesis_subalgebra_k}, then $b(\g{h}\subset\g{g})\geq \mathrm{cohom}(K,\g{k}^\perp)-\dim\g{g}-\dim \g{h}+2\dim\g{k}+1$. However, we will not need this more general result in this paper.	
\end{remark}

\subsection{Some particular examples}\label{subsec:particular}\hfill

Here we compute or give lower bounds for $b(\g{h}\subset\g{g})$ for certain pairs. We start with those associated to the Wallach manifolds $W^6=\su{3}/\T^2$, $W^{12}=\sp{3}/\sp{1}^3$, and $W^{24}=\ff/\spin{8}$.

\begin{lemma}\label{lemma:flag}
	We have
	$$
	b(\g{t}^2\subset\g{su}_3)=2,\qquad 	b(\g{sp}_1^3\subset\g{sp}_3)=4,\qquad 	b(\g{spin}_8\subset\g{f}_4)=8.
	$$
\end{lemma}

\begin{proof}
We treat the three pairs simultaneously. We denote them by $\g{h}\subset\g{g}$, and let $\g{p}$ be the orthogonal complement of $\g{h}$ in $\g{g}$. For each one of the three cases, and taking $\mathbb{K}\in\{\C,\H,\mathbb{O}\}$ accordingly, the $\ad(\g{h})$-module $\g{p}$ has $3$ irreducible factors, each one of them isomorphic to $\mathbb{K}$, see~\cite[Section 3.2]{BettiolMendes}. Indeed, we can describe $\g{p}$ as the image of the map
	\begin{equation}\label{eq:Phi}
	\Phi\colon(a,b,c)\in\mathbb{K}\times \mathbb{K}\times\mathbb{K}\mapsto\Phi(a,b,c)= \begin{pmatrix}
		0 & c &-\overline{b}
		\\
		-\overline{c} & 0 & a
		\\
		b & -\overline{a} & 0
	\end{pmatrix}\in\g{p}.
	\end{equation}
	A direct computation shows that $[\Phi(a,b,c),\Phi(a',b',c')]=0$ if and only if
	\[
	ab'=a'b, \quad ca'=c'a, \quad bc'=b'c,\quad \Im(\overline{b'}b+c'\overline{c})=\Im(\overline{a'}a+b'\overline{b})=\Im(\overline{c'}c+a'\overline{a})=0.
	\]
Assume $a$, $b$, $c\in\mathbb{K}\setminus\{0\}$. Hence, if an element $\Phi(a',b',c')\in\g{p}$ commutes with $x=\Phi(a,b,c)$, then $\Phi(a',b',c')$ must satisfy $a'=c^{-1}(c'a)$ and $b'=(bc')c^{-1}$; notice the use of parentheses because of the non-associativity in case $\mathbb{K}=\mathbb{O}$. This implies that $\dim Z_\g{p}(x)\leq \dim\mathbb{K}$. If one or two of the elements $a$, $b$, $c$ vanish, a similar argument shows the same inequality. All in all, we have $\dim Z_\g{p}(x)\leq \dim\mathbb{K}$ for any $x\in\g{p}\setminus\{0\}$.
	
	Now note that, given $x=\Phi(1,1,1)\in\g{p}\setminus\{0\}$, each element of the subspace $\{\Phi(a,a,a):a\in\mathbb{K}\}$ of $\g{p}$ commutes with $x$. Hence, $\dim Z_\g{p}(x)\geq \dim \mathbb{K}$. This, along with the inequality in the previous paragraph, allows us to conclude $b(\g{h}\subset\g{g})=k$,  for each $k=\dim\mathbb{K}\in\{2,4,8\}$.
\end{proof}

Next we study all pairs of the form $\g{u}_1\subset\g{su}_3$, which correspond to Aloff-Wallach spaces.

\begin{lemma}\label{lemma:su3u1}
For any subalgebra $\g{u}_1$ of $\g{su}_3$ we have $b(\g{u}_1\subset\g{su}_3)\geq 3$. 
\end{lemma}
\begin{proof}
Any subalgebra $\g{u}_1\subset\g{su}_3$ is, up to conjugacy, spanned by the matrix $\diag(pi,qi,-(p+q)i)$ for some $p,q\in\R$ (note that $\g{u}_1\subset\g{su}_3$ corresponds to a circle subgroup of $\su{3}$ when $p,q$ are coprime integers). Thus, $\g{u}_1^\perp$ contains the image of the map $\Phi$ in \eqref{eq:Phi} for $\mathbb{K}=\C$. 
In particular, $y=\Phi(i,i,i)$ belongs to $\g{u}_1^\perp$. 
The eigenvalues of $y$ are $-i,-i,2i$, so $y$ is conjugate to $z=\diag(-i,-i,2i)$ in $\g{su}_3$, and thus $\dim Z_{\g{su}_3}(y)=\dim Z_{\g{su}_3}(z)$. Now note that $ Z_{\g{su}_3}(z)$ contains a subalgebra $\g{u}_2$ embedded via $X\mapsto \diag(X,-\tr(X))$, so $\dim Z_{\g{su}_3}(z)\geq 4$. It follows that $\dim Z_{\g{su}_3}(y)\geq 4$, and hence $Z_{\g{u}_1^\bot}(y) = \g{u}_1^\bot\cap Z_{\g{su}_3}(y)$ is at least $3$-dimensional.
\end{proof}

Finally we study pairs where the subalgebra is abelian.

\begin{lemma}\label{lemma:b_Habelian}
	Let $\g{t}\subset\g{g}$ be a reduced pair given by an abelian Lie subalgebra $\g{t}$ of a compact Lie algebra $\g{g}$ with $\rank \g{g}\geq 2$ and $\dim \g{g}-\dim\g{t}\geq 3$. Then $b(\g{t}\subset\g{g})\geq 3$ unless $\g{t}\subset\g{g}$ is pair isomorphic to  $\g{t}^2\subset\g{su}_3$ or to $\g{u}_1\subset\g{u}_2$.
\end{lemma}

\begin{proof}
We start with the case $\g{t}\subset\g{su}_3$. If $\dim\g{t}=2$, then $b=2$ by Lemma~\ref{lemma:flag}. If $\dim\g{t}=1$, by Lemma~\ref{lemma:su3u1} we have $b\geq 3$. If $\g{t}$ is trivial, then we know from \cite[Proposition~3.9 and Table~1]{DGM} that $b(\g{t}\subset\g{su}_3)=4$. 

Suppose next that $\g{g}$ is simple of rank $\geq 2$ and not isomorphic to $\g{su}_3$. Note that $\g{t}$ lies in a maximal abelian subalgebra $\g{t}_{\max}$ of $\g{g}$, and all such subalgebras are conjugate in $\g{g}$. Moreover, by inspection in the list of symmetric spaces, we can always choose a subalgebra $\g{h}\subset\g{g}$ with $\rank\g{h} =\rank\g{g}$ which is a symmetric pair and such that $b(\g{h}\subset\g{g})\geq 3$, see Table~\ref{table:extended2} or \cite[Theorem~D]{DGM}. Since we have nested inclusions $\g{t}\subset\g{t}_{\max}\subset\g{h}\subset\g{g}$, it follows from Lemma~\ref{lemma:nested} that $b(\g{t}\subset\g{g})\geq b(\g{h}\subset\g{g})\geq 3$.

Consider now the case $\g{t}\subset\g{g}$ with $\g{g}$  semisimple but not simple.  Then $\g{g}$ splits as a sum of simple Lie algebras $\g{g}=\bigoplus_{i=1}^n\g{g}_i$ for some $n\geq 2$, and a maximal abelian subalgebra $\g{t}_{\max}$ with $\g{t}\subset\g{t}_{\max}$ splits as $\g{t}=\bigoplus_{i=1}^n\g{t}_i$, where $\g{t}_i$ is a maximal abelian subalgebra of $\g{g}_i$.  Thus $\g{t}^\perp=\bigoplus_{i=1}^n(\g{t}_i^\perp\cap\g{g}_i)$. Take $x\in\g{t}_1^\perp\cap\g{g}_1$. Then $x$ commutes with $\bigoplus_{i= 2}^n\g{g}_i$. In particular
\[
b(\g{t}\subset\g{g})\geq \dim Z_{\g{t}^\perp}(x)\geq  \dim\left(\R x\oplus\bigoplus_{i= 2}^n (\g{t}_i^\perp\cap\g{g}_i)\right)=1+ \sum_{i= 2}^n (\dim\g{g}_i-\dim\g{t}_i)>2,
\]
where the last inequality follows from the fact that $\dim\g{g}_i-\dim\g{t}_i\geq 2$ for any simple $\g{g}_i$. 

Suppose finally that $\g{g}$ is not semisimple. Then $\g{g}=\g{g}_0\oplus\g{g}'$, where $\g{g}_0\neq 0$ is the center of $\g{g}$ and $\g{g}'$ is semisimple. First, observe that $\g{t}\subset\g{g}$ cannot be of maximal rank, since otherwise the pair would not be reduced. By the same reason, $\g{g}'$ cannot be trivial. Now note that if the projection of $\g{t}$ to $\g{g}_0$ is not surjective, then there is some nonzero $x\in\g{t}^\perp\cap\g{g}_0$ which commutes with any element in $\g{t}^\perp$, so $b(\g{t}\subset\g{g})=\dim\g{t}^\perp=\dim\g{g}-\dim\g{t}\geq 3$ by hypothesis. 

Thus, we are left with the case $\g{t}\subset\g{g}=\g{g}_0\oplus\g{g}'$  with $\g{g}'\neq 0$, $\rank\g{t}<\rank\g{g}$ and the projection of $\g{t}$ over $\g{g}_0$ is surjective. Then the projection of $\g{t}$ to $\g{g}'$ is nontrivial, since otherwise the pair would be non-reduced. Let $\g{t}'$ be a maximal torus of $\g{g}'$ containing the image of the projection of $\g{t}$ to $\g{g}'$. Clearly we have $b(\g{t}\subset\g{g})\geq b(\g{t}'\subset\g{g}')$. From the previous discussion of the simple and semisimple cases, we know that, if $\rank\g{g}'\geq 2$, then $b(\g{t}'\subset\g{g}')>2$ unless the pair is isomorphic to $\g{t}^2\subset\g{su}_3$. Additionally, it can happen that  $\rank\g{g}'=1$, and in this case $\g{t}'\subset\g{g}'$ is pair-isomorphic $\g{u}_1\subset\g{su}_2$, which has $b=1$. Hence we need to discuss the cases where $\g{g}'\in\{\g{su}_2,\g{su}_3\}$. Note that the only reduced pairs satisfying the conditions above are 
$$\g{u}_1\subset\g{u}_1\oplus\g{su}_2\cong\g{u}_2,\qquad \g{u}_1\subset\g{u}_1\oplus\g{su}_3,\qquad \g{t}^2\subset\g{t}^2\oplus\g{su}_3,\qquad \g{t}^2 < \g{u}_1 \oplus \g{su}_3\cong\g{u}_3.$$ 
In the first case $b=1$ because the pair corresponds to Type 14 in Table~\ref{TABLE:b1}. In the second case, it follows from \cite[Proposition~3.9(a)]{DGM} that $b(\g{u}_1\subset\g{u}_1\oplus\g{su}_3)\geq b(\g{u}_1\subset\g{su}_3)$, which is $\geq 3$ by Lemma~\ref{lemma:su3u1}. In the third case, we see from \cite[Proposition~3.9(b)]{DGM} that $b(\g{t}^2\subset\g{t}^2\oplus\g{su}_3)=b(\g{su}_3)=4$. In the last case, following the notation from the proofs of Lemmas~\ref{lemma:flag} and~\ref{lemma:su3u1} take $y = \Phi(i,i,i)$; then $b(\g{t}²\subset\g{u}_3)\geq \dim Z_{\g{u}_3}(y) = 5$ and $\dim Z_{\g{u}_3}(y)\cap(\g{t}^2)^\perp \geq \dim Z_{\g{u}_3}(y)+\dim(\g{t}^2)^\perp -\dim \g{u}_3\geq 3 $.
\end{proof}

\subsection{Kronecker sums}\label{subsec:Kronecker}\hfill

Some maximal subalgebras of compact simple Lie algebras arise as so-called Kronecker sums of certain classical Lie algebras. These are direct sums of classical Lie algebras embedded in a particular way in a larger classical Lie algebra. To denote such embedding, and distinguish it from block-diagonal direct sums (such as the standard embedding $\g{so}_p\oplus\g{so}_q\subset\g{so}_{p+q}$), we denote Kronecker sums by $\widehat{\oplus}$ instead of $\oplus$. In particular (see~Table~\ref{table:maximal_of_classical}), we have to consider the pairs $\g{so}_p\kro\g{so}_q\subset \g{so}_{pq}$, $\g{sp}_p\kro\g{sp}_q\subset \g{so}_{4pq}$, $\g{su}_p\kro\g{su}_q\subset \g{su}_{pq}$ and $\g{so}_p\kro\g{sp}_q\subset \g{sp}_{pq}$. We will not define here the actual embeddings, since we will not need them, and refer the reader to \cite[p.~588]{kollross} for their description. The aim of this section is to estimate $b$ for such Lie algebra embeddings.

\begin{lemma}\label{lemma:so_kro_so}
Let $p,q\geq 3$ be integers. Then $b(\g{so}_p\kro\g{so}_q\subset\g{so}_{pq})\geq 3$. 
\end{lemma}

\begin{proof}
If $p>3$ or $q>3$ then $\rank\g{so}_{pq}-\rank(\g{so}_p\kro\g{so}_q)>2 $, so $b>2$ by Lemma~\ref{lemma:corank}. For the pair $\g{so}_3\kro\g{so}_3\subset\g{so}_{9}$, we use Lemma~\ref{lem:b_subalgebra_k} with $\g{k}=\g{so}_8$ to show that $b\geq 16$.
\end{proof}

\begin{lemma}\label{lemma:sp_kro_sp}
Let $p,q\geq 1$ be integers with at least one of them $>1$. Then $b(\g{sp}_p\kro\g{sp}_q\subset\g{so}_{4pq})\geq 3$. 
\end{lemma}

\begin{proof}
If $p>1$ and $q>1$ then $\rank\g{so}_{4pq}-\rank(\g{sp}_p\kro\g{sp}_q)>2 $, so $b>2$ by Lemma~\ref{lemma:corank}. If $p=1$ (resp. $q=1$), then $\rank\g{so}_{4pq}-\rank(\g{sp}_p\kro\g{sp}_q)\leq 2$ if and only if $q\in\{2, 3\}$ (resp.\ $p\in\{2, 3\}$). By Lemma~\ref{lemma:corank}, we just have to consider such cases. By \cite[Proof of Proposition~3.3]{kollross}, the pairs $\g{sp}_2\kro\g{sp}_1\subset\g{so}_{8}$ or $\g{sp}_1\kro\g{sp}_2\subset\g{so}_{8}$ are pair-isomorphic to the symmetric pair $\g{so}_3\oplus\g{so}_5\subset\g{so}_8$ given by the standard block embedding, which has $b=9$ (see~\cite{DGM}). By considering the block inclusion $\g{so}_8\subset\g{so}_{12}$, we also deduce that $b(\g{sp}_3\kro\g{sp}_1\subset\g{so}_{12})\geq b(\g{sp}_2\kro\g{sp}_1\subset\g{so}_{8})=9$, and similarly for $\g{sp}_1\kro\g{sp}_3\subset\g{so}_{12}$ (cf.~\cite[p.~591]{kollross}).
\end{proof}

\begin{lemma}\label{lemma:su_kro_su}
Let $p\geq 3$ and $q\geq 2$ be integers. Then $b(\g{su}_p\kro\g{su}_q\subset\g{su}_{pq})\geq 3$. 
\end{lemma}

\begin{proof}
If $p>3$ or $q>2$ then $\rank\g{su}_{pq}-\rank(\g{su}_p\kro\g{su}_q)>2 $, so $b>2$ by Lemma~\ref{lemma:corank}. For the pair $\g{su}_3\kro\g{su}_2\subset\g{su}_{6}$, we use Lemma~\ref{lem:b_subalgebra_k} with $\g{k}=\g{u}_5$ to show that $b\geq 6$.
\end{proof}

\begin{lemma}\label{lemma:so_kro_sp}
Let $p\geq 3$ and $q\geq 1$ be integers. Then $b(\g{so}_p\kro\g{sp}_q\subset\g{sp}_{pq})\geq 3$. 
\end{lemma}

\begin{proof}
If $p>6$ or $q>1$ then $\rank\g{sp}_{pq}-\rank(\g{so}_p\kro\g{sp}_q)>2 $, so $b>2$ by Lemma~\ref{lemma:corank}. Thus we need to consider the case $q=1$ and $p\in\{3,4,5,6\}$.  
Let us consider the pair $\g{so}_3\kro\g{sp}_1\subset\g{sp}_3$. The subspace $\g{p}:=(\g{so}_3\kro\g{sp}_1)^\perp$ is explicitly described in \cite[p.~588~(c)]{kollross}:
\[
\g{p}=
\left\{
\left(\begin{array}{ccc}
	x_{11} & x_{12} & x_{13}
	\\
	-\overline{x_{12}} & x_{22} & x_{23}
	\\
	-\overline{x_{13}} & -\overline{x_{23}} & -x_{11}-x_{22}
\end{array}\right)
\right\},
\]
where $x_{ij}\in\Im(\mathbb H)$, i.e.\ they are imaginary quaternions. Consider the block diagonal matrix $X=\diag(i,-i,0)\in\g{p}$. Clearly, $X$ commutes with the matrices in $\g{p}$ with $x_{12}\in\spann\{j,k\}$ and $x_{ij}=0$ otherwise, 
which constitute a $2$-dimensional subspace $V$ of $\g{p}$. Thus $V\oplus\R X\subset Z_\g{p}(X)$, and hence $b(\g{so}_3\kro\g{sp}_1\subset\g{sp}_3)\geq 3$. Finally, for the pairs $\g{so}_p\kro\g{sp}_1\subset\g{sp}_p$, with $p\in\{4,5,6\}$, one can consider the top left block inclusion $\g{sp}_3\subset \g{sp}_p$, and hence the argument for the pair $\g{so}_3\kro\g{sp}_1\subset\g{sp}_3$ also yields $b(\g{so}_p\kro \g{sp}_1\subset \g{sp}_p )\geq b(\g{so}_3\kro \g{sp}_1\subset \g{sp}_3)\geq 3$ for all $p\geq 3$.
\end{proof}


\section{Compact versus complex semisimple Lie algebras. Root systems and maximal subalgebras}\label{sec:complex}

In this section we gather some known facts about compact semisimple Lie algebras and their root space decompositions (Section \ref{subsec:root_space}), and the theory of their maximal subalgebras, both of maximal rank (Section \ref{subsec:maximal_rank}) and of arbitrary rank (Section \ref{subsec:maximal}). These tools will be fundamental for the rest of the paper. In this section, we already use them to establish some general estimates for $b$ of certain pairs $\g{h}\subset\g{g}$, and show that if $\g{h}$ is maximal of maximal rank, then $b(\g{h}\subset\g{g})$ cannot equal $2$.%

\subsection{Root space decompositions}\label{subsec:root_space}
We briefly summarize the theory of root space decompositions associated with compact semisimple Lie algebras. There are many standard references for this topic, such as~\cite[Chapter~II]{knapp}, \cite[Chapter~2]{Samelson} or~\cite[Chapter~6]{Sepanski}.

Let $\g{g}$ be a compact semisimple Lie algebra. Its complexification $\g{g}^\C$ is a complex semisimple Lie algebra. Actually, the correspondence $\g{g}\mapsto\g{g}^\C$ yields a bijection between compact semisimple Lie algebras and complex semisimple Lie algebras. The complexification $\g{t}^\C$ of a maximal abelian subalgebra $\g{t}$ of $\g{g}$ is a Cartan subalgebra of $\g{g}^\C$. We can consider the root space decomposition of $\g{g}^\C$ associated with $\g{t}^\C$:
\begin{equation}\label{eq:root_space_decomposition}
\g{g}^\C=\g{t}^\C\oplus\bigoplus_{\alpha\in\Delta}\g{g}_\alpha,
\end{equation}
where $\Delta\subset(\g{t}^\C)^*$ denotes the set of roots, and 
\[
\g{g}_{\alpha}=\{X\in\g{g}^\C:[H,X]=\alpha(H)X \text{ for all } H\in\g{t}^\C\}
\]
is the root space corresponding to $\alpha\in \Delta\cup\{0\}$, which is a one-dimensional complex vector subspace of $\g{g}^\C$ if $\alpha\neq 0$, whereas $\g{g}_0=\g{t}^\C$. The root spaces of $\g{g}^\C$ satisfy the following property involving the Lie bracket. If $\alpha,\beta\in\Delta\cup\{0\}$, then 
\begin{equation}\label{eq:bracket_root_spaces}
[\g{g}_\alpha,\g{g}_\beta]\subset
\begin{cases}
\g{g}_{\alpha+\beta}, &\text{if }\alpha+\beta\in\Delta\cup\{0\},\\
0, &\text{if }\alpha+\beta\not\in\Delta\cup\{0\}.
\end{cases}
\end{equation}

The Killing form $\cal{B}$ of $\g{g}^\C$ satisfies $\cal{B}(\g{g}_\alpha,\g{g}_\beta)=0$ whenever $\beta\neq -\alpha$, for $\alpha,\beta\in\Delta\cup\{0\}$. Moreover, $\cal{B}$ restricts to the Killing form of $\g{g}$, which is negative definite, and hence it induces a positive definite inner product when restricted to $i\g{t}$.
The same is true for any bilinear form $Q$ obtained from $\cal{B}$ by rescaling the Killing form of each simple ideal of $\g{g}^\C$ by a positive factor. From now on we fix any such a bilinear form $Q$ on $\g{g}^\C$. Unless otherwise stated we can assume $Q=\cal{B}$, but later we will need to take a different rescaling, see Section \ref{subsec:Dynkin_index} and Section~\ref{SEC:certain_pairs}. Thus, we may associate a vector $H_{\alpha}\in i\g{t}$ to each element $\alpha\in(\g{t}^\C)^*$ in such a way that $\alpha(H)=Q(H,H_\alpha)$ for every $H\in\g{t}^\C$. This allows us to define a Euclidean inner product $\langle\cdot,\cdot\rangle$ on the dual space $(i\g{t})^*$ by
\[
\langle\alpha, \beta\rangle:=Q(H_{\alpha},H_{\beta}), \quad \text{for every $\alpha,\beta\in(i\g{t})^*$}.  
\]
By restricting roots from $\g{t}^\C$ to $i\g{t}$, we can regard $\Delta$ as a subset of $(i\g{t})^*$. Then $\Delta$ is a root system on the Euclidean space $((i\g{t})^*,\langle\cdot,\cdot\rangle)$.
Let us fix a notion of positivity in $\Delta$, and denote by $\Delta^+$  the corresponding set of positive roots, and by $\Pi=\{\alpha_1,\ldots,\alpha_l\}$ the associated basis of simple roots, where $l=\rank\g{g}$. One can associate to $\g{g}$ (or to $\g{g}^\C$) its Dynkin diagram by drawing a node for each element of $\Pi$, and joining each pair of nodes by $0, 1, 2$ or  $3$ edges whenever the associated roots form an angle of $\pi/2$, $2\pi/3$, $3\pi/4$ or $5\pi/6$, respectively; and whenever we have a double or triple edge between two nodes, we attach a symbol $<$ to indicate which of the two associated roots is longer.

Finally, we note that the root space decomposition of the complex Lie algebra $\g{g}^\C$ induces the following decomposition of the original compact Lie algebra $\g{g}$:
\begin{equation}\label{eq:real_root_space}
\g{g}=\g{t}\oplus\bigoplus_{\alpha\in\Delta^+}\widetilde{\g{g}_\alpha},
\end{equation}
where $\widetilde{\g{g}_\alpha}=\widetilde{\g{g}_{-\alpha}}=(\g{g}_\alpha\oplus\g{g}_{-\alpha})\cap\g{g}$, which is a $2$-dimensional subspace of $\g{g}$ for each positive root $\alpha\in\Delta^+$. Moreover, from~\eqref{eq:bracket_root_spaces}	for every $\alpha$, $\beta\in\Delta^+$, we get 
\begin{equation}\label{eq:bracket_root_spaces_real}
	[\widetilde{\g{g}_\alpha}, \widetilde{\g{g}_\beta} ]\subset
	\begin{cases}
		\widetilde{\g{g}_{\alpha+\beta}}\oplus\widetilde{\g{g}_{\alpha-\beta}}, &\text{if }\alpha+\beta\in\Delta\text{ or }\alpha-\beta\in\Delta\cup\{0\}, \\
		0, &\text{if }\alpha+\beta\not\in\Delta\text{ and }\alpha-\beta\not\in\Delta\cup\{0\}.
	\end{cases}
\end{equation}

\subsection{Maximal subalgebras of maximal rank}\label{subsec:maximal_rank} 

A Lie subalgebra $\g{h}$ of a compact Lie algebra $\g{g}$ is said to be of maximal rank if $\rank\g{h}=\rank\g{g}$, or equivalently, if $\g{h}$ contains a maximal abelian subalgebra of $\g{g}$.
The subalgebras of maximal rank admit a nice description in terms of root subsystems. The goal of this subsection is two-fold. First, we will briefly sketch such description in the case where $\g{g}$ is semisimple. We will explain how this particularizes when, additionally, we assume that $\g{g}$ is simple and the subalgebra is maximal; we refer to \cite[Chapter~1, Section 3.11]{On:topology} for details (see also~\cite{BdS} and~\cite[Section 5, p.~142]{Dynkin:ss}). We will also recall that maximal subalgebras of maximal rank of a non-simple $\g{g}$ yield non-reduced pairs $\g{h}\subset\g{g}$. Second, we will use these descriptions to give lower bounds for $b(\g{h}\subset\g{g})$, and prove that $b(\g{h}\subset\g{g})\neq 2$ if $\g{h}$ is maximal and of maximal~rank.

Assume $\g{g}$ is a compact semisimple Lie algebra. Let $\g{t}$ be a maximal abelian subalgebra of $\g{g}$, and consider the root space decomposition of $\g{g}^\C$ associated with $\g{t}^\C$ as given in \eqref{eq:root_space_decomposition}, with root system $\Delta$. A subset $\Gamma\subset\Delta$ is called closed if for any $\alpha,\beta\in \Gamma$ with $\alpha+\beta\in \Delta$, then $\alpha+\beta\in\Gamma$; and it is called symmetric if whenever $\alpha\in\Gamma$ then $-\alpha\in\Gamma$.
Let $\Gamma$ be a closed and symmetric subset of $\Delta$. Then
\begin{equation}\label{eq:h_regular}
\g{s}_{\Gamma}:=\g{t}^\C\oplus\bigoplus_{\alpha\in\Gamma}\g{g}_\alpha, \qquad\qquad\g{h}_{\Gamma}:=\g{s}_{\Gamma}\cap\g{g}=\g{t}\oplus\bigoplus_{\alpha\in\Gamma\cap\Delta^+}\widetilde{\g{g}_\alpha}
\end{equation}
are a complex Lie subalgebra of $\g{g}^\C$ and
a compact Lie subalgebra of $\g{g}$, respectively. Moreover, $\g{h}_{\Gamma}$ is of maximal rank, satisfies $\g{h}_{\Gamma}^\C=\g{s}_{\Gamma}$, and the root system of its semisimple part is~$\Gamma$. Conversely, any subalgebra of $\g{g}$ containing $\g{t}$ is of the form $\g{h}_\Gamma$. Since, up to conjugation, any subalgebra of $\g{g}$ of maximal rank contains $\g{t}$, this gives the description of all subalgebras of $\g{g}$ of maximal rank. In this setting, we can deduce the following bound for $b$ of the pairs $\g{h}_{\Gamma}\subset\g{g}$ of maximal rank. 

\begin{lemma}\label{lemma:bound_b_roots_general}
Assume there are mutually distinct positive roots $\gamma_0,\gamma_1,\dots, \gamma_k\in \Delta^+\setminus\Gamma$ such that $\gamma_0+\gamma_j\notin\Delta$ and $\gamma_0-\gamma_j\notin\Delta$, for each $j\in\{1,\dots, k\}$. Then $b(\g{h}_{\Gamma}\subset\g{g})\geq 2k+1$.
\end{lemma}

\begin{proof}
	Let $\g{g}=\g{h}_\Gamma\oplus\g{p}$ be the orthogonal decomposition induced by $-\cal{B}$. By~\eqref{eq:h_regular}, together with \eqref{eq:real_root_space}, we have 
$$
\g{p}=\bigoplus_{\alpha\in\Delta^+\setminus\Gamma}\widetilde{\g{g}_\alpha}.
$$
Since $\gamma_0,\gamma_1,\dots, \gamma_k\in \Delta^+\setminus\Gamma$ are mutually distinct, we have $\widetilde{\g{g}_{\gamma_0}}\oplus\dots\oplus\widetilde{\g{g}_{\gamma_k}}\subset\g{p}$. Now, the assumptions $\gamma_0+\gamma_j\notin\Delta$ and $\gamma_0-\gamma_j\notin\Delta$ for each $j\in\{1,\dots, k\}$, along with \eqref{eq:bracket_root_spaces_real}, imply that $[\widetilde{\g{g}_{\gamma_0}},\widetilde{\g{g}_{\gamma_j}}]=0$, for every $j\in\{1,\dots, k\}$.  Then, any $x\in\widetilde{\g{g}_{\gamma_0}}$ commutes with the elements of the $2k$-dimensional subspace $\widetilde{\g{g}_{\gamma_1}}\oplus\dots\oplus\widetilde{\g{g}_{\gamma_k}}$ of $\g{p}$. Thus $\R x\oplus\widetilde{\g{g}_{\gamma_1}}\oplus\dots\oplus\widetilde{\g{g}_{\gamma_k}}\subset Z_{\g{p}}(x)$, which implies $b(\g{h}_\Gamma\subset\g{g})\geq 2k+1$.
\end{proof}

\begin{remark}
As one of the steps in his 1961 classification of normal homogeneous spaces of positive curvature, Berger proves a weaker version of the $k=1$ case of Lemma~\ref{lemma:bound_b_roots_general}. Namely, he shows that if there are mutually distinct positive roots $\gamma_0,\gamma_1\in \Delta^+\setminus\Gamma$ such that $\gamma_0+\gamma_1\notin\Delta$ and $\gamma_0-\gamma_1\notin\Delta$, then $b>1$, see~\cite[(10.1),~p.~199]{Berger:normal}. Using this result, he shows in~\cite[Deuxième Partie]{Berger:normal} that the only pairs $\g{h}_{\Gamma}\subset\g{g}$ for which there are no mutually distinct positive roots $\gamma_0,\gamma_1\in \Delta^+\setminus\Gamma$ such that $\gamma_0+\gamma_1\notin\Delta$ and $\gamma_0-\gamma_1\notin\Delta$ are those which have $b=1$ (see Table~\ref{TABLE:b1} for his classification) together with $\g{t}^2\subset\g{su}_3$ (for which he shows $b>1$ in ~\cite[p.~227]{Berger:normal}). Thus, we can conclude from Berger's work together with our Lemma~\ref{lemma:bound_b_roots_general} for $k=1$ that $\g{h}_{\Gamma}\subset\g{g}$ satisfies either $b=1$ or $b>2$, except if $\g{h}_{\Gamma}\subset\g{g}$ is pair-isomorphic to $\g{t}^2\subset\g{su}_3$ (in which case we know that $b=2$ by Lemma~\ref{lemma:flag}). We will give a self-contained and short proof of this statement in Proposition~\ref{PROP:maximal_rank_b_neq_2} in the case where $\g{h}_{\Gamma}$ is maximal in $\g{g}$.
\end{remark}

Now we restrict our attention to maximal subalgebras of maximal rank; in this case, we will suppose that $\g{g}$ is a compact simple Lie algebra. We will do this by describing which $\Gamma\subset\Delta$ give rise to maximal subalgebras.

As in Section \ref{subsec:root_space}, we choose a set $\Pi=\{\alpha_1,\dots,\alpha_l\}\subset\Delta^+\subset\Delta$ of simple roots. Let $\mu\in\Delta^+$ be the highest root of $\Delta$, that is, the only positive root $\mu$ such that $\mu+\alpha_i\notin\Delta$, for every $\alpha_i\in\Pi$; the uniqueness of $\mu$ is consequence of the assumption that $\g{g}$ is simple. Then, $\mu=\sum_{i=1}^l n_i\alpha_i$ with $n_i\in\mathbb{Z}$, $n_i>0$, for all $i\in\{1,\dots,l\}$.

Let $\alpha_0:=-\mu$ be the lowest root of $\Delta$, and consider the extended system of simple roots given by the set $\tilde{\Pi}=\{\alpha_0\}\cup\Pi$, i.e. $\tilde{\Pi}=\{\alpha_0,\alpha_1,\dots,\alpha_l\}$. Using the same rules as for the construction of a Dynkin diagram in terms of $\Pi$, one can depict the so-called extended Dynkin diagram of $\g{g}$ in terms of $\tilde{\Pi}$. Table~\ref{table:extended2} contains the extended Dynkin diagrams of the simple Lie algebras, along with the coefficients $n_i$ attached to each simple root~$\alpha_i$. 

For each subset $\Sigma\subset\Delta$, we denote by $[\Sigma]$ the subset of $\Delta$ given by all integral combinations of elements in $\Sigma$. Such a $[\Sigma]$ is a closed and symmetric subset of $\Delta$. For each $i\in\{1,\dots,l\}$ such that  $n_i$ is prime or $n_i=1$, consider the following subsets $\Sigma_i$ of~$\Delta$:
\begin{enumerate}[\rm(I)]
	\item $\Sigma_i=\tilde{\Pi}\setminus\{\alpha_i\}$, if $n_i$ prime,
	\item $\Sigma_i=\tilde{\Pi}\setminus\{\alpha_0,\alpha_i\}=\Pi\setminus\{\alpha_i\}$, if $n_i=1$.
\end{enumerate}
Denote $\Delta_i=[\Sigma_i]$, for each one of the subsets $\Sigma_i$ under consideration. Then  $\g{h}_{\Delta_i}$ is semisimple if $n_i$ is prime (case (I)), or has $1$-dimensional center if $n_i=1$ (case (II)). Taking this into account, it is easy to determine the isomorphism class of $\g{h}_{\Delta_i}$ by using the extended Dynkin diagram. Indeed, the Dynkin diagram of the semisimple part of $\g{h}_{\Delta_i}$ is obtained from the extended Dynkin diagram of $\g{g}$ by deleting the node $\alpha_i$, and also the node $\alpha_0$ in case (II), and the adjacent edges to the removed nodes. 
The fundamental result (see for example \cite[p.~63]{On:topology}) states that any maximal Lie subalgebra of $\g{g}$ of maximal rank is conjugate (under an inner automorphism of $\g{g}$) to one of the subalgebras $\g{h}_{\Delta_i}$. Table~\ref{table:extended2} contains the list of such subalgebras (in this case, up to conjugation by $\mathrm{Aut}(\g{g})$) of each simple Lie algebra $\g{g}$, along with the corresponding subsystem $\Delta_i$ (cf.~\cite[p.~64]{On:topology} and~\cite[p.~219]{BdS}). We note that the numbering of the roots we use agrees with the one by Dynkin in~\cite{Dynkin:ss}, but not with that of \cite{On:transitive} or \cite{BdS}.

\begin{table}
	\begin{tabular}{|c|c|ll|l|l|}\hline
$\g{g}$ &	Extended Dynkin diagram & $\Delta_i$ & Subalgebra & Symmetric  & $b(\g{h}_{\Delta_i}\subset\g{g})$
	\\ \hline
	\multirow{2}{*}{$\g{su}_{l+1}$} &
		\multirow{3}{*}{
	\begin{tikzpicture}[node distance=\nodedistance,g/.style={circle,inner sep=\circleinnersep,draw},a0/.style={rectangle,inner sep=\rectangleinnersep,draw}]
		\node[g] (a1) [label=below:$\alpha_1$,label=above:\tiny$\mathbf{1}$] {};
		\node[g] (a2) [right=of a1,label=below:$\alpha_2$,label=above:\tiny$\mathbf{1}$] {}
		edge [] (a1);
		\node[] (a3) [right=of a2] {};
		\node[g] (ap) [right=of a3,label=below:$\alpha_i$,label=above:\tiny$\mathbf{1}$] {};
		\node[] (an2) [right=of ap] {};
		\node[g] (an1) [right=of an2, label=below:$\alpha_{l-1}$,label=above:\tiny$\mathbf{1}$] {};
		\node[g] (an) [right=of an1, label=below:$\alpha_l$,label=above:\tiny$\mathbf{1}$] {}
		edge [] (an1);
		\node[g] (a0) [above=of ap, label=north:$\alpha_0$] {}
		edge [] (a1)
		edge [] (an);
		\draw ($(a3)!.5!(ap)$) -- (ap);
		\draw ($(an2)!.5!(ap)$) -- (ap);
		\draw ($(a3)!.5!(a2)$) -- (a2);
		\draw ($(an2)!.5!(an1)$) -- (an1);
		\draw [dashed] ($(a3)!.5!(a2)$) -- ($(a3)!.5!(ap)$);
		\draw [dashed] ($(an2)!.5!(ap)$) -- ($(an1)!.5!(an2)$);
	\end{tikzpicture}}
	 & \multirow{2}{*}{$\Delta_i$} & \multirow{2}{*}{$\g{s}(\g{u}_i\oplus\g{u}_{l-i+1})$} & \multirow{3}{*}{Yes} & \multirow{2}{*}{$\geq 3$ if $i\neq 1$}
	 \\ \multirow{2}{*}{\scriptsize$l\geq 1$} &&&\multirow{2}{*}{\footnotesize$1\leq i\leq [\frac{l+1}{2}]$}& &\multirow{2.5}{*}{$1$ if $i= 1$}
		 \\ &&& &&
	\\ \hline
		\multirow{2}{*}{$\g{so}_{2l+1}$} &
		\multirow{3.5}{*}{\begin{tikzpicture}[node distance=\nodedistance,g/.style={circle,inner sep=\circleinnersep,draw},a0/.style={rectangle,inner sep=\rectangleinnersep,draw}]
			\node[g] (a2) [label=below:$\alpha_2$,label=above:\tiny$\mathbf{2}$] {};
			\node[] (a3) [right=of a2] {};
			\node[g] (ap) [right=of a3, label=below:$\alpha_i$] {};
			\node[] (an3) [right=of ap] {};
			\node[g] (an1) [right=of an3, label=below:$\alpha_{l-1}$,label=above:\tiny$\mathbf{2}$] {}
			edge [] (an3);
			\node[g] (an) [right=of an1, label=below:$\alpha_l$,label=above:\tiny$\mathbf{2}$] {};
			\draw ($(an1)!.65!(an)$) -- ($(an1)!.65!(an)+(-0.3,0.2)$);
			\draw ($(an1)!.65!(an)$) -- ($(an1)!.65!(an)+(-0.3,-0.2)$);
			\draw [] (an1.north east) to (an.north west);
			\draw [] (an1.south east) to (an.south west);
			\node[g] (a0) at (150:1) [label=below:$\alpha_0$] {}
			edge [] (a2);
			\node[g] (a1) at (-150:1) [label=below:$\alpha_1$,label=above:\tiny$\mathbf{1}$] {}
			edge [] (a2);
			\draw ($(a3)!.5!(ap)$) -- (ap);
			\draw ($(an3)!.5!(ap)$) -- (ap);
			\draw ($(a3)!.5!(a2)$) -- (a2);
			\draw ($(an3)!.5!(an2)$) -- (an2);
			\draw [dashed] ($(a3)!.5!(a2)$) -- ($(a3)!.5!(ap)$);
			\draw [dashed] ($(an3)!.5!(ap)$) -- ($(an2)!.5!(an3)$);
		\end{tikzpicture}}	
	& \multirow{3}{*}{$\Delta_i$} & \multirow{3}{*}{$\g{so}_{2i}\oplus\g{so}_{2l-2i+1}$} & \multirow{3}{*}{Yes} & \multirow{2}{*}{$\geq 3$ if $i\neq l$}
	\\		\multirow{2}{*}{\scriptsize$l\geq 2$}& &&& & \multirow{2.5}{*}{$1$ if $i= l$}
	\\	& &&& &
	\\ \hline
	\multirow{2}{*}{$\g{sp}_{l}$} &
	\multirow{3}{*}{\begin{tikzpicture}[node distance=\nodedistance,g/.style={circle,inner sep=\circleinnersep,draw},a0/.style={rectangle,inner sep=\rectangleinnersep,draw}]
			\node[g] (a1) [label=below:$\alpha_1$,label=above:\tiny$\mathbf{2}$] {};
			\node[g] (a2) [right=of a1,label=below:$\alpha_2$,label=above:\tiny$\mathbf{2}$] {}
			edge [] (a1);
			\node[] (a3) [right=of a2] {};
			\node[g] (ap) [right=of a3, label=below:$\alpha_i$] {};
			\node[] (an2) [right=of ap] {};
			\node[g] (an1) [right=of an2, label=below:$\alpha_{l-1}$,label=above:\tiny$\mathbf{2}$] {};
			\node[g] (an) [right=of an1, label=below:$\alpha_l$,label=above:\tiny$\mathbf{1}$] {};
			\draw ($(an1)!.35!(an)$) -- ($(an1)!.35!(an)+(0.3,0.2)$);
			\draw ($(an1)!.35!(an)$) -- ($(an1)!.35!(an)+(0.3,-0.2)$);
			\draw [] (an1.north east) to (an.north west);
			\draw [] (an1.south east) to (an.south west);
			\node[g] (a0) [left=of a1, label=below:$\alpha_0$] {};
			\draw ($(a0)!.65!(a1)$) -- ($(a0)!.65!(a1)+(-0.3,0.2)$);
			\draw ($(a0)!.65!(a1)$) -- ($(a0)!.65!(a1)+(-0.3,-0.2)$);
			\draw [] (a0.north east) to (a1.north west);
			\draw [] (a0.south east) to (a1.south west);
			\draw ($(a3)!.5!(ap)$) -- (ap);
			\draw ($(an2)!.5!(ap)$) -- (ap);
			\draw ($(a3)!.5!(a2)$) -- (a2);
			\draw ($(an2)!.5!(an1)$) -- (an1);
			\draw [dashed] ($(a3)!.5!(a2)$) -- ($(a3)!.5!(ap)$);
			\draw [dashed] ($(an2)!.5!(ap)$) -- ($(an1)!.5!(an2)$);
		\end{tikzpicture}}
	& $\Delta_i$ & $\g{sp}_i\oplus\g{sp}_{l-i}$& \multirow{2}{*}{Yes} & $\geq 3$ if $i\neq 1$
	\\  \multirow{2}{*}{\scriptsize$l\geq 3$} & & & {\footnotesize $1\leq i\leq [\frac{l}{2}]$} & & $1$ if $i=1$
	\\
		& & $\Delta_l$ & $\g{u}_l$ & Yes & $l^2-l+1$
	\\
	\hline
	\multirow{2}{*}{$\g{so}_{2l}$} &
	\multirow{3.5}{*}{\begin{tikzpicture}[node distance=\nodedistance, g/.style={circle,inner sep=\circleinnersep,draw},a0/.style={rectangle,inner sep=\rectangleinnersep,draw}]
		\node[g] (a2) [label=below:$\alpha_2$,label=above:\tiny$\mathbf{2}$] {}
		edge [] (a1);
		\node[] (a3) [right=of a2] {};
		\node[g] (ap) [right=of a3, label=below:$\alpha_i$] {};
		\node[] (an3) [right=of ap] {};
		\node[g] (an2) [right=of an3, label=below:$\alpha_{l-2}$,label=above:\tiny$\mathbf{2}$] {};
		\node[g] (an1) at ($(an2)+(-30:1)$) [label=below:$\alpha_{l-1}$,label=right:\tiny$\mathbf{1}$] {}
		edge [] (an2);
		\node[g] (an) at ($(an2)+(30:1)$) [label=below:$\alpha_l$,label=right:\tiny$\mathbf{1}$] {}
		edge [] (an2);
		\node[g] (a1) at (150:1) [label=below:$\alpha_0$] {}
		edge [] (a2);
		\node[g] (a1) at (-150:1) [label=below:$\alpha_1$,label=above:\tiny$\mathbf{1}$] {}
		edge [] (a2);
		\draw ($(a3)!.5!(ap)$) -- (ap);
		\draw ($(an3)!.5!(ap)$) -- (ap);
		\draw ($(a3)!.5!(a2)$) -- (a2);
		\draw ($(an3)!.5!(an2)$) -- (an2);
		\draw [dashed] ($(a3)!.5!(a2)$) -- ($(a3)!.5!(ap)$);
		\draw [dashed] ($(an3)!.5!(ap)$) -- ($(an3)!.5!(an2)$);
	\end{tikzpicture}}
	& $\Delta_i$ & $\g{so}_{2i}\oplus\g{so}_{2l-2i}$& \multirow{2}{*}{Yes} & \multirow{2}{*}{$\geq 3$}
\\ 
\multirow{2}{*}{\scriptsize$l\geq 4$}& & & {\footnotesize $1\leq i\leq [\frac{l+1}{2}]$} &  &
\\
	& &$\Delta_l$ & $\g{u}_l$& Yes & $l^2-5l+7$
	\\ \hline
	\multirow{2}{*}{$\g{g}_2$} &
	\multirow{2}{*}{
		\begin{tikzpicture}[node distance=\nodedistance, g/.style={circle,inner sep=\circleinnersep,draw}]
		\node[g] (a1) [label=below:$\alpha_1$, label=above:\tiny$\mathbf{2}$] {};
		\node[g] (a2) [right=of a1, label=below:$\alpha_2$, label=above:\tiny$\mathbf{3}$] {}
		edge []  (a1);
		\node[g] (a0) [left=of a1, label=below:$\alpha_0$] {}
		edge [] (a1);
		\draw [double, double distance=1.5*\circleinnersep, arrows={-Implies}] (a1.east) to (a2.west);
		\draw [] (a1.east) to (a2.west);
	\end{tikzpicture}
}
	& $\Delta_1$ & $\g{su}_2\oplus\g{su}_2$ & Yes & 3
	\\
	& & $\Delta_2$ & $\g{su}_3$ & No & 1
	\\  \hline
	\multirow{3}{*}{$\g{f}_4$} & \multirow{3}{*}{
	\begin{tikzpicture}[node distance=\nodedistance, g/.style={circle,inner sep=\circleinnersep,draw}]
		\node[g] (a1) [label=below:$\alpha_1$, label=above:\tiny$\mathbf{2}$] {};
		\node[g] (a2) [right=of a1, label=below:$\alpha_2$, label=above:\tiny$\mathbf{3}$] {}
		edge [] (a1);
		\node[g] (a3) [right=of a2, label=below:$\alpha_3$, label=above:\tiny$\mathbf{4}$] {};
		\node[g] (a4) [right=of a3, label=below:$\alpha_4$, label=above:\tiny$\mathbf{2}$] {}
		edge [] (a3);
		\node[g] (a0) [left=of a1, label=below:$\alpha_0$] {}
		edge [] (a1);
		\draw [double, double distance=1.5*\circleinnersep, arrows={-Implies}] (a2.east) to (a3.west);
	\end{tikzpicture}
}
	& $\Delta_1$ & $\g{su}_2\oplus\g{sp}_3$ & Yes & 13 
	\\
	& & $\Delta_2$ & $\g{su}_3\oplus\g{su}_3$ & No & $\geq 6$ 
	\\
	& & $\Delta_4$ & $\g{so}_9$ & Yes & 1
	\\ \hline
		\multirow{3}{*}{$\g{e}_6$} &
	\multirow{3}{*}{\begin{tikzpicture}[node distance=\nodedistance, g/.style={circle,inner sep=\circleinnersep,draw}]
	\node[g] (a1) [label=below:$\alpha_5$, label=above:\tiny\textbf{1}] {};
	\node[g] (a3) [left=of a1, label=below:$\alpha_4$, label=above:\tiny\textbf{2}] {}
	edge [] (a1);
	\node[g] (a4) [left=of a3, label=below:$\alpha_3$, label=north:\tiny\textbf{\quad 3}] {}
	edge [] (a3);
	\node[g] (a2) [above=of a4, label=left:$\alpha_6$, label=right:\tiny\textbf{2}] {}
	edge [] (a4);
	\node[g] (a0) [above=of a2, label=left:$\alpha_0$] {}
	edge [] (a2);
	\node[g] (a5) [left=of a4, label=below:$\alpha_2$, label=above:\tiny\textbf{2}] {}
	edge [] (a4);
	\node[g] (a6) [left=of a5, label=below:$\alpha_1$, label=above:\tiny\textbf{1}] {}
	edge [] (a5);
\end{tikzpicture}}
	& $\Delta_1$ & $\g{so}_{10}\oplus\R$ & Yes & 11
	\\ 
	&& $\Delta_2$ & $\g{su}_6\oplus\g{su}_2$ & Yes & 19
	\\
	&& $\Delta_3$ &  $\g{su}_3\oplus\g{su}_3\oplus\g{su}_3$ & No & $\geq 5$
	\\[1.5ex]  \hline
		\multirow{4}{*}{$\g{e}_7$} & 
		\multirow{4}{*}{\begin{tikzpicture}[node distance=\nodedistance, g/.style={circle,inner sep=\circleinnersep,draw}]
		\node[g] (a1) [label=below:$\alpha_5$, label=above:\tiny$\mathbf{2}$] {};
		\node[g] (a3) [left=of a1, label=below:$\alpha_4$, label=above:\tiny$\mathbf{3}$] {}
		edge [] (a1);
		\node[g] (a4) [left=of a3, label=below:$\alpha_3$, label=north east:\tiny$\mathbf{4}$] {}
		edge [] (a3);
		\node[g] (a2) [above=of a4, label=left:$\alpha_7$, label=above:\tiny$\mathbf{2}$] {}
		edge [] (a4);
		\node[g] (a5) [left=of a4, label=below:$\alpha_2$, label=above:\tiny$\mathbf{3}$] {}
		edge [] (a4);
		\node[g] (a6) [left=of a5, label=below:$\alpha_1$, label=above:\tiny$\mathbf{2}$] {}
		edge [] (a5);
		\node[g] (a7) [left=of a6, label=below:$\alpha_0$] {}
		edge [] (a6);
		\node[g] (a0) [right=of a1, label=below:$\alpha_6$, label=above:\tiny$\mathbf{1}$] {}
		edge [] (a1);
	\end{tikzpicture}}
	& $\Delta_1$ & $\g{su}_2\oplus\g{so}_{12}$ &
	Yes & 31
	\\
	&& $\Delta_2$ & $\g{su}_3\oplus\g{su}_6$ & No & $\geq 3$
	\\
	&& $\Delta_6$ & $\g{e}_6\oplus\R$ & Yes & 27
	\\
	&& $\Delta_7$ & $\g{su}_8$ & Yes & 43
	\\  \hline
		\multirow{5}{*}{$\g{e}_8$} &
		\multirow{5}{*}{\begin{tikzpicture}[node distance=\nodedistance, g/.style={circle,inner sep=\circleinnersep,draw}]
		\node[g] (a1) [label=below:$\alpha_7$, label=above:\tiny$\mathbf{2}$] {};
		\node[g] (a3) [left=of a1, label=below:$\alpha_6$, label=above:\tiny$\mathbf{4}$] {}
		edge [] (a1);
		\node[g] (a4) [left=of a3, label=below:$\alpha_5$, label=north east:\tiny$\mathbf{6}$] {}
		edge [] (a3);
		\node[g] (a2) [above=of a4, label=left:$\alpha_8$, label=above:\tiny$\mathbf{3}$] {}
		edge [] (a4);
		\node[g] (a5) [left=of a4, label=below:$\alpha_4$, label=above:\tiny$\mathbf{5}$] {}
		edge [] (a4);
		\node[g] (a6) [left=of a5, label=below:$\alpha_3$, label=above:\tiny$\mathbf{4}$] {}
		edge [] (a5);
		\node[g] (a7) [left=of a6, label=below:$\alpha_2$, label=above:\tiny$\mathbf{3}$] {}
		edge [] (a6);
		\node[g] (a8) [left=of a7, label=below:$\alpha_1$, label=above:\tiny$\mathbf{2}$] {}
		edge [] (a7);
		\node[g] (a0) [left=of a8, label=below:$\alpha_0$] {}
		edge [] (a8);
	\end{tikzpicture}}
	& $\Delta_1$ & $\g{e}_7\oplus\g{su}_2$ &
	Yes & 55
	\\
	&& $\Delta_2$ & $\g{e}_6\oplus\g{su}_3$ &
	No & $\geq 3$
	\\
	&& $\Delta_4$ & $\g{su}_5\oplus\g{su}_5$ &
	No & $\geq 3$
	\\
	&& $\Delta_7$ & $\g{so}_{16}$ & 	Yes & 71
	\\
	&& $\Delta_8$ & $\g{su}_9$ & No & $\geq 3$
	\\ \hline
\end{tabular}
\bigskip
\caption{Extended Dynkin diagrams and maximal subalgebras of maximal rank of simple compact Lie algebras. The coefficients $n_i$ of the highest root in terms of the simple roots $\alpha_i$ are attached in bold. The fourth column indicates if $\g{h}_{\Delta_i}\subset\g{g}$ is a symmetric pair.}\label{table:extended2}
\end{table}

For later reference, we state the following direct consequence of Lemma~\ref{lemma:bound_b_roots_general}, which provides a lower bound for $b(\g{h}\subset\g{g})$ when $\g{h}$ is maximal and of maximal rank in a simple $\g{g}$.

\begin{lemma}\label{lemma:roots}
	Let $\Pi=\{\alpha_1,\dots,\alpha_l\}$ a basis of simple roots of the root system $\Delta$ of a compact simple Lie algebra $\g{g}$, and $\alpha_0$ the lowest root of $\Delta$ with respect to $\Pi$. Let $\g{h}=\g{h}_{\Delta_i}$ be the subalgebra of $\g{g}$ determined by the root subsystem $\Delta_i$, for some $i\in\{1,\dots,l\}$ with $n_i=1$ or $n_i$ prime. Assume there are mutually distinct positive roots $\gamma_0,\gamma_1,\dots, \gamma_k\in \Delta^+\setminus\Delta_i$ such that $\gamma_0+\gamma_j\notin\Delta$ and $\gamma_0-\gamma_j\notin\Delta$, for each $j\in\{1,\dots, k\}$. Then $b(\g{h}\subset\g{g})\geq 2k+1$.
\end{lemma}

We will now consider non-simple compact Lie algebras~\g{g} and show that their maximal subalgebras of maximal rank are necessarily non-reduced. We will not need here Dynkin's classification of maximal subalgebras of not necessarily simple compact Lie algebras; this will be recalled in the proof of Lemma~\ref{LEM:g_non_simple}. 

Any compact Lie algebra $\g{g}$ is of the form $\g{g}=\g{g}_0\oplus\g{g}_1\oplus\dots\oplus\g{g}_s$, where each $\g{g}_i$, $i\in\{0,\dots, s\}$, is an ideal of $\g{g}$,  $\g{g}_0=Z(\g{g})$ is abelian, and each $\g{g}_i$, $i\in\{1,\dots, s\}$, is simple. 
Any subalgebra $\g{h}$ of $\g{g}$ of maximal rank must be a direct sum $\g{g}_0\oplus(\bigoplus_{i=1}^s\g{h}_i)$, where $\g{h}_i$ is a Lie subalgebra of maximal rank of $\g{g}_i$, for each $i=1,\dots, s$. 

If we additionally assume that $\g{h}$ is maximal in $\g{g}$, then 
$\g{h}=\g{g}_0\oplus\bigl(\bigoplus_{\substack{i=1\\ i\neq j}} \g{g}_i\bigr)\oplus\g{h}_j$,
where $\g{h}_j$ is a maximal subalgebra of $\g{g}_j$, for some $j\in\{1,\dots, s\}$. Note however that in this case the pair $\g{h}\subset\g{g}$ is not reduced if $\g{g}$ has an abelian ideal or more than one simple ideal. For later reference we state this in the following remark.

\begin{remark}\label{REM:h_maximal_g_simple}
If $\g{h}\subset\g{g}$ is a reduced pair of compact Lie algebras, and $\g{h}$ is maximal and of maximal rank in $\g{g}$, then $\g{g}$ is simple.
\end{remark}

We conclude with the main result of this section, stating that the $b$ associated with a maximal subalgebra of maximal rank is either $1$ or $\geq 3$.

\begin{proposition}\label{PROP:maximal_rank_b_neq_2}
Let $\g{h}\subset\g{g}$ be a reduced pair such that $\g{h}$ is maximal and of maximal rank in $\g{g}$. Then $b(\g{h}\subset\g{g})\neq 2$.
\end{proposition}

\begin{proof}
By Remark~\ref{REM:h_maximal_g_simple} we know that $\g{g}$ must be simple. The list of all maximal subalgebras $\g{h}\subset\g{g}$ of maximal rank of a simple $\g{g}$, up to automorphism of $\g{g}$, is given in Table~\ref{table:extended2}. In many cases $\g{h}\subset\g{g}$ is a symmetric pair and the exact value of $b$ is known \cite{DGM}; this information is included in Table~\ref{table:extended2}, except for some cases where the expression for $b$ is too long, where we just state that $b\geq 3$. In particular, symmetric pairs have $b\neq 2$. This is what happens for all classical Lie algebras $\g{g}$, and for several exceptional $\g{g}$. There is one further pair which is not symmetric but whose value of $b$ is known, namely $\g{su}_{3}\subset\g{g}_2$, which corresponds to Type 6 in Table~\ref{TABLE:b1}, hence $b=1$. Thus, it remains to estimate $b$ for one pair $\g{h}\subset\g{g}$ in each of the cases $\g{g}\in\{\g{f}_4,\g{e}_6,\g{e}_7\}$ and three pairs for $\g{g}=\g{e}_8$.

We start with $\g{su}_3\oplus\g{su}_3\subset\g{f}_4$. By considering the subalgebra $\g{k}=\g{so}_9$ of $\g{g}=\g{f}_4$ and using Lemma~\ref{lem:b_subalgebra_k}, we get $b\geq 6$. The pair $\g{su}_3\oplus\g{su}_3\oplus\g{su}_3\subset\g{e}_6$ is handled similarly: taking the subalgebra $\g{k}=\g{f}_4$ of $\g{g}=\g{e}_6$, Lemma~\ref{lem:b_subalgebra_k} yields $b\geq 5$.
 
We move to the pair $\g{su}_3\oplus\g{su}_6\subset\g{e}_7$, corresponding to $\Delta_2=\{\sum_{j=1}^7 n_j\alpha_j\in\Delta:n_2\equiv 0\mod 3\}$. Observe that $\gamma_0:=\alpha_2$, $\gamma_1:=\alpha_1+\alpha_2+\alpha_3\in \Delta^+\setminus\Delta_2^+$, and $\gamma_0\pm\gamma_1\notin\Delta$ (cf.~\cite[p.~687, regarding $\ee{6}\subset\ee{7}$]{knapp}, but note that Knapp's labeling does not agree with ours). By Lemma~\ref{lemma:roots}, we get $b\geq 3$.

We consider the case of $\g{e}_8$. First, the subalgebra $\g{h}=\g{e}_6\oplus\g{su}_3$ corresponds to $\Delta_2=\{\sum_{j=1}^8 n_j\alpha_j\in\Delta:n_2\equiv 0\mod 3\}$; observe that $\gamma_0:=\alpha_2$, $\gamma_1:=\alpha_1+\alpha_2+\alpha_3\in \Delta^+\setminus\Delta_2^+$, and $\gamma_0\pm\gamma_1\notin\Delta$ (cf.~\cite[p.~689]{knapp}). Second, the subalgebra $\g{su}_5\oplus\g{su}_5$ corresponds to the root subsystem $\Delta_4=\{\sum_{j=1}^8 n_j\alpha_j\in\Delta:n_4\equiv 0\mod 5\}$; note that $\gamma_0:=\alpha_4$, $\gamma_1:=\alpha_3+\alpha_4+\alpha_5\in \Delta^+\setminus\Delta_4^+$, and $\gamma_0\pm\gamma_1\notin\Delta$. Third, the subalgebra $\g{su}_9$ corresponds to the root subsystem $\Delta_8=\{\sum_{j=1}^8 n_j\alpha_j\in\Delta:n_8\equiv 0\mod 3\}$, and we see that $\gamma_0:=\alpha_5+\alpha_6+\alpha_8$, $\gamma_1:=\alpha_4+\alpha_5+\alpha_8\in \Delta^+\setminus\Delta_8^+$, and $\gamma_0\pm\gamma_1\notin\Delta$. In all three cases, Lemma~\ref{lemma:roots} implies that $b\geq 3$.
\end{proof}

\subsection{Maximal subalgebras of compact Lie algebras}\label{subsec:maximal}\hfill

The main goal of this subsection is to recall Dynkin's theory of maximal subalgebras of complex semisimple Lie algebras~\cite{Dynkin:max}, and argue how to obtain from it the corresponding classification of maximal subalgebras of compact simple Lie algebras. The discussion of maximal subalgebras of non-simple compact Lie algebras is postponed to Lemma~\ref{LEM:g_non_simple}. We will also recall the concept of Dynkin index of a Lie subalgebra, necessary to identify certain subalgebras.

\subsubsection{R-subalgebras and S-subalgebras of complex semisimple Lie algebras}\label{subsubsec:RS}
Let $\g{u}$ be a complex semisimple Lie algebra. A complex Lie subalgebra $\g{s}$ of $\g{u}$ is called \emph{regular} if there exists a Cartan subalgebra $\g{a}$ of $\g{u}$ such that $\g{s}=\g{a}_\Sigma\oplus\bigoplus_{\alpha\in\Sigma}\g{u}_\alpha$, where $\g{u}=\g{a}\oplus\bigoplus_{\alpha\in\Delta}\g{u}_\alpha$ is the root space decomposition of $\g{u}$ with respect to $\g{a}$, $\Sigma\subset\Delta$ and $\g{a}_\Sigma$ is a vector subspace of $\g{a}$. In other words, regular subalgebras are those that admit a basis made of elements of a Cartan subalgebra $\g{a}$ and elements of root spaces with respect to $\g{a}$. Equivalently, $\g{s}$ is regular in $\g{u}$ if $[\g{a},\g{s}]\subset\g{s}$ for some Cartan subalgebra $\g{a}$ of $\g{u}$. 
A regular subalgebra $\g{s}$ of $\g{u}$, determined by a Cartan subalgebra $\g{a}$ and a subset $\Sigma\subset\Delta$, is reductive if and only if $\Sigma=-\Sigma$; we recall that a Lie algebra is called reductive if it is a direct sum of a semisimple Lie algebra and an abelian Lie algebra. Moreover, a maximal subalgebra of $\g{u}$ that is regular must have maximal rank. 

Let $\g{s}$ be a Lie subalgebra of a complex Lie algebra $\g{u}$. Then $\g{s}$ is an \emph{$R$-subalgebra} if it is contained in a proper regular subalgebra of $\g{u}$. Otherwise, $\g{s}$ is called an \emph{$S$-subalgebra}. Dynkin proved that $S$-subalgebras are always semisimple. Moreover, by definition, a maximal subalgebra of $\g{u}$ is either a maximal regular subalgebra (i.e.\ maximal among regular proper subalgebras) or a maximal $S$-subalgebra (i.e.\ maximal among $S$-subalgebras). 

\subsubsection{Dynkin index}\label{subsec:Dynkin_index} In order to identify certain maximal subalgebras of compact simple Lie algebras in~Section \ref{subsubsec:classification_maximal}, it will be helpful to introduce the so-called Dynkin index of a complex Lie subalgebra. For the moment, we just work in the setting of complex Lie algebras.

Let $\g{u}$ be a simple complex Lie algebra. Let $Q_\g{u}$ be the positive multiple $\lambda\mathcal{B}_\g{u}$ of the Killing form of $\g{u}$ such that the induced inner product $\langle\cdot,\cdot\rangle_\g{u}$ on the dual of a Cartan subalgebra of $\g{u}$ satisfies that the squared length of a longest root equals~$2$. In other words, we take $Q_\g{u}$ so that $Q_\g{u}(H_\alpha,H_\alpha)=\langle\alpha,\alpha\rangle_\g{u}=2$, for each long root $\alpha\in \Delta$ of $\g{u}$. We recall that $H_\alpha$ is related to $\alpha$ by $Q_\g{u}(H,H_\alpha)=\alpha(H)$ for all $H$ in the Cartan subalgebra of $\g{u}$, and that $\langle\alpha,\beta\rangle_\g{u}=Q_\g{u}(H_\alpha,H_\beta)$, for all $\alpha,\beta\in\Delta$.

Let $\g{s}$ and $\g{u}$ be simple complex Lie algebras and let $\varphi \colon \g{s} \to \g{u}$ be a Lie algebra monomorphism.
By Schur's Lemma, the number~$\ind_D(\varphi)\in\C$, given by
\begin{equation}
	\ind_D(\varphi) \cdot Q_{\g{s}}(X,Y)
	=Q_{\g{u}}(\varphi(X),\varphi(Y))\quad\hbox{for~all~$X,Y \in \g{s}$},
\end{equation}
is well defined. This invariant is called the  \emph{Dynkin index} of $\varphi$, or of the subalgebra~$\varphi(\g{s})$ of~$\g{u}$. If $\g{s}$ is a subalgebra of $\g{u}$, we will write $\ind_D(\g{s})$, when the embedding is clear from the context, for the Dynkin index of the inclusion map.
Furthermore, Dynkin proved in~\cite[Theorem~2.2]{Dynkin:ss} that $\ind_D(\g{s})\in\mathbb{N}\setminus\{0\}$. 
A convenient way to compute $\ind_D(\g{s})$ is the following. Let $\tau_{\alpha}=\frac{2}{\langle\alpha,\alpha\rangle_\g{s}}H_{\alpha}\in\g{s}$ be a so-called coroot of $\g{s}$ with minimum length. Then, $Q_{\g{s}}(\tau_\alpha,\tau_\alpha)=2$, and therefore $\ind_D(\g{s})=\frac{Q_{\g{u}}(\tau_\alpha,\tau_\alpha)}{2}$.

\subsubsection{Real forms of complex semisimple Lie algebras}
Here we briefly recall well-known concepts and results that are needed to pass from complex semisimple Lie algebras to compact Lie algebras, as well as to work with their subalgebras in both settings. 

Given a complex semisimple Lie algebra $\g{u}$, let us denote by $i$ the imaginary unit of $\g{u}$, and by $\g{u}_\R$ the realification of $\g{u}$ (that is, $\g{u}$ regarded as a real Lie algebra). 
A \emph{real structure} on a complex semisimple Lie algebra $\g{u}$ is an involutive anti-automorphism $\sigma$ of $\g{u}$, that is, a $\C$-antilinear involutive Lie algebra automorphism of $\g{u}_\R$; here, by $\C$-antilinear we mean $\sigma(\lambda X)=\bar{\lambda}\sigma(X)$ for every $\lambda\in\C$ and $X\in \g{u}$. A \emph{real form} of $\g{u}$ is a real subalgebra $\g{u}_0$ of $\g{u}_\R$ such that its complexification $\g{u}_0\otimes\C:=\g{u}_0\oplus i\g{u}_0$ is equal to $\g{u}$. It turns out that $\mathrm{Fix}(\sigma)$, the set of fixed points by a real structure $\sigma$, is a real form of $\g{u}$. Conversely, if $\g{u}_0$ is a real form of $\g{u}$, the Lie algebra automorphism of $\g{u}_\R$ defined by $\sigma(X+i Y)=X- i Y$, where $X,Y\in\g{u}_0$, is a real structure of $\g{u}$ such that $\mathrm{Fix}(\sigma)=\g{u}_0$. Thus, there exists a one-to-one correspondence between real structures and real forms of $\g{u}$.

It turns out that every real form of a complex semisimple Lie algebra is a real semisimple Lie algebra, and conversely the complexification of a real semisimple Lie algebra is a complex semisimple Lie algebra. We say that a real structure is compact if the associated real form is a compact Lie subalgebra. In this case the associated compact Lie subalgebra is called a compact real form. For a complex semisimple Lie algebra there always exists a compact real form and it is unique up to conjugacy.

At the level of Lie subalgebras, the previous facts also imply a one-to-one correspondence, when restricting to a convenient class of subalgebras, see~\cite[p.~22]{Antoneli}. More precisely, let $\g{g}$ be a compact semisimple Lie algebra, and denote by $\sigma$ the compact real structure associated with the compact real form $\g{g}$ of $\g{g}^\C$. Then, the complexification functor defines a one-to-one correspondence between the set of (conjugacy classes of) Lie subalgebras of $\g{g}$ and the set of (conjugacy classes of) $\sigma$-invariant Lie subalgebras of $\g{g}^\C$. Moreover, a $\sigma$-invariant subalgebra is necessarily reductive, namely, a direct sum of a semisimple Lie algebra and an abelian Lie algebra. The converse is not true in general, but holds for semisimple subalgebras~\cite[Section 6, Proposition~3(i)]{Onisbook}. It is important to remark that $\g{g}^\C$ admits  subalgebras (even maximal ones, such as parabolic subalgebras) that cannot be obtained as complexifications of subalgebras of $\g{g}$.

\subsubsection{The classification of maximal subalgebras of a compact simple Lie algebra} \label{subsubsec:classification_maximal}
In this final part of the section we will present the classification of maximal subalgebras of compact simple Lie algebras, explaining how to get it from Dynkin's results for complex semisimple Lie algebras, following~\cite{Mann}.

Clearly, a maximal subalgebra of a compact simple Lie algebra is either of maximal rank or not of maximal rank. The construction of all those of maximal rank is explained in~Section \ref{subsec:maximal_rank}. So, let us focus on the second ones. Let $\g{h}$ be a maximal Lie subalgebra of a compact simple Lie algebra $\g{g}$, with $\rank \g{h}<\rank\g{g}$. Then $\g{h}$ is semisimple; for if $\g{h}$ had a nontrivial center, its normalizer would be a proper subalgebra of~ $\g{g}$ containing $\g{h}$ and with the same rank as $\g{g}$, thus contradicting the maximality of $\g{h}$. Hence, $\g{h}^\C$ is a semisimple complex subalgebra of~$\g{g}^\C$. Actually, $\g{h}^\C$ is a maximal semisimple subalgebra of $\g{g}^\C$ (i.e., maximal among semisimple proper subalgebras). Indeed, if there were an intermediate semisimple $\g{u}$ between $\g{h}^\C$ and $\g{g}^\C$, by~\cite[Section 6, Proposition~3]{Onisbook} there would exist respective compact real forms $\g{u}_0$, $\g{g}_0$ of $\g{u}$, $\g{g}^\C$, with $\g{h}\subsetneq\g{u}_0\subsetneq\g{g}_0$, and an inner automorphism $\beta$ of $\g{g}^\C$ with $\beta(\g{g}_0)=\g{g}$ and $\beta\vert_{\g{h}^\C}=\id_{\g{h}^\C}$. Hence, $\g{h}=\beta(\g{h})\subsetneq\beta(\g{u}_0)\subsetneq\beta(\g{g}_0)=\g{g}$, which contradicts the maximality of $\g{h}$ in $\g{g}$. Thus, using Dynkin's terminology, $\g{h}^\C$ is either an $R$-subalgebra or an $S$-subalgebra of $\g{g}^\C$.

If $\g{h}^\C$ is an $R$-subalgebra, then it is a regular subalgebra of $\g{g}^\C$ because of~\cite[Theorem~7.7]{Dynkin:ss}. Maximal semisimple regular subalgebras of simple complex Lie algebras were determined by Dynkin in~\cite[Tables~12-12a, pp.~150-151]{Dynkin:ss}. The ones in~\cite[Table~12]{Dynkin:ss} are of maximal rank, so $\g{h}^\C$ cannot be of this type by our assumption that $\rank \g{h}<\rank\g{g}$. The ones in~\cite[Table~12a]{Dynkin:ss} satisfy $\rank\g{g}-\rank\g{h}=1$, and coincide with the complexifications of the semisimple parts of the non-semisimple maximal subalgebras of maximal rank in~Table~\ref{table:extended2}; again, $\g{h}^\C$ cannot be one of these, because of the maximality of $\g{h}$ in $\g{g}$.

Hence, $\g{h}^\C$ is an $S$-subalgebra of $\g{g}^\C$. The maximal $S$-subalgebras of complex  simple exceptional Lie algebras have been classified by Dynkin; one can find their list in~\cite[Theorem~14.1, p.~231]{Dynkin:ss}, and their explicit embeddings in~\cite[Tables~24 and 35, pp.~193-194, 224-227]{Dynkin:ss}. The maximal $S$-subalgebras of classical Lie algebras appear in the classification of maximal subalgebras of classical Lie algebras obtained by Dynkin in his previous paper~\cite{Dynkin:max}; see also the discussion in~\cite[pp.~237-238]{Dynkin:ss}. We also note that these classifications are given up to conjugation in $\g{g}^\C$, and this translates well to the compact setting. More precisely, if $\g{h}$, $\g{h}'$ are semisimple subalgebras of $\g{g}$, then $\g{h}$ and $\g{h}'$ are conjugate in $\g{g}$ if and only if $\g{h}^\C$ and $(\g{h}')^\C$ are conjugate in $\g{g}^\C$. The nontrivial implication can be shown using~\cite[Section 6, Proposition~3]{Onisbook}.

All in all, a maximal subalgebra $\g{h}$ of a compact simple Lie algebra $\g{g}$ is either of maximal rank or the compact real form of a maximal $S$-subalgebra of $\g{h}^\C$. The first ones were listed in Table~\ref{table:extended2}. The second ones are listed in Table~\ref{table:S-sub_exceptional} for an exceptional $\g{g}$, and in Table~\ref{table:maximal_of_classical} for a classical $\g{g}$ (cf.~\cite[Theorem~2.2]{kollross}); however, for convenience, in Table~\ref{table:maximal_of_classical}, we actually list all maximal subalgebras, including also those of maximal rank. 

Two important remarks are in order. On the one hand, there are subalgebras listed in Table~\ref{table:maximal_of_classical} that are not maximal, appear repeated or are not proper; see for example Remark~\ref{rem:rankf_rankg}. But, for our purposes, the information provided will be enough. On the other hand,  the lists in Tables~\ref{table:S-sub_exceptional} and~\ref{table:maximal_of_classical} are given up to conjugation for all simple Lie algebras $\g{g}$ except for $\g{g}\cong\g{so}_{2k}$, $k\in\mathbb{N}$, in which case the list is given up to conjugation by an element of $\oo{2k}$. This will  not be a problem either, see Remarks~\ref{rem:iterated_conjugacy} and~\ref{rem:pair-isomorphism_versus_conjugacy}.

\begin{table}[h!]
\begin{tabular}{l|l|l|}
				\hline
				\multirow{2}{*}{$\g{g}$} & \multicolumn{2}{c|}{Maximal S-subalgebras $\g{h}$}
				\\ \cline{2-3}
				& $\rank{\g{g}}-\rank{\g{h}}\in\{1,2\}$ & $\rank{\g{g}}-\rank{\g{h}}> 2$\\\hline
		$\g{g}_2$ & $\g{su}_2^{28}$ &\\\hline
		$\g{f}_4$  & $\g{g}_2^1\oplus\g{su}_2^8$ & $\g{su}_2^{156}$ \\\hline
		$\g{e}_6$  & $\g{sp}_4^1$,\;\; $\g{f}_4^1$,\;\; $\g{g}_2^1\oplus\g{su}_3^2$\;\; & $\g{su}_2^9$,\;\;  $\g{g}_2^3$\\	\hline
		$\g{e}_7$ & $\g{g}_2^1\oplus\g{sp}_3^1$,\;\;  $\g{f}_4^1\oplus\g{sp}_1^3$ & $\g{su}_2^{399}$,\;\;  $\g{su}_2^{231}$,\;\;   	$\g{su}_3^{21}$,\;\;  $\g{su}_2^{24}\oplus\g{su}_2^{15}$,\;\;  $\g{g}_2^2\oplus\g{su}_2^7$\;\;   \\	\hline
		$\g{e}_8$&	$\g{f}_4^1 \oplus \g{g}_2^1$ & $\g{su}_2^{1240}$,\;\;  $\g{su}_2^{760}$, \;\;$\g{su}_2^{520}$, \;\;  $\g{sp}_2^{12}$,\;\;  $\g{su}_3^6\oplus\g{su}_2^{16}$ \;\; 
				\\ \hline
			\end{tabular}
	\bigskip\caption{Maximal subalgebras, not of maximal rank, of exceptional compact Lie algebras, up to conjugacy. The superscript denotes the Dynkin index of the complexification.}\label{table:S-sub_exceptional}
\end{table}


\begin{table}[h!]
	\begin{tabular}{cc}
		\begin{tabular}{lll}
			\hline
			$\g{g}$ & Subalgebra & Conditions
			\\ \hline
			\multirow{5}{*}{$\g{so}_n$} & $\g{so}_k\oplus\g{so}_{n-k}$ & $k\in\{1,\dots, n-1\}$
			\\
			& $\g{u}_k$ & $2k=n$
			\\
			& $\g{so}_p\kro\g{so}_q$ & $pq=n$, $3\leq p\leq q$
			\\
			& $\g{sp}_p\kro\g{sp}_q$ & $4pq=n$
			\\
			& $\varrho(\g{f})$ & $\g{f}$ simple,  $\varrho\in\mathrm{Irr}^n_\R(\g{f})$
			\\ \hline
		\end{tabular}
		&
		\begin{tabular}{lll}
			\hline
			$\g{g}$ & Subalgebra & Conditions
			\\ \hline
			\multirow{5}{*}{$\g{su}_n$}  & $\g{s}(\g{u}_k\oplus\g{u}_{n-k})$ & $k\in\{1,\dots, n-1\}$
			\\
			& $\g{so}_n$
			\\
			& $\g{sp}_k$ & $2k=n$ 
			\\
			& $\g{su}_p\kro\g{su}_q$ & $pq=n$, $p\geq 3$, $q\geq 2$
			\\
			& $\varrho(\g{f})$ & $\g{f}$ simple,  $\varrho\in\mathrm{Irr}^n_\C(\g{f})$
			\\ \hline		
		\end{tabular}
		\\
		\\
		\multicolumn{2}{c}{
			\begin{tabular}{lll}
				\hline
				$\g{g}$ & Subalgebra & Conditions
				\\ \hline
				\multirow{4}{*}{$\g{sp}_n$} &
				$\g{sp}_k\oplus\g{sp}_{n-k}$ & $k\in\{1,\dots, n-1\}$
				\\
				&$\g{u}_n$ 
				\\
				&$\g{so}_p\kro\g{sp}_q$ & $pq=n$, $p\geq 3$, $q\geq 1$
				\\
				& $\varrho(\g{f})$ & $\g{f}$ simple,  $\varrho\in\mathrm{Irr}^n_\H(\g{f})$
				\\ \hline
			\end{tabular}
		}
	\end{tabular}
	\bigskip\caption{List that includes all maximal subalgebras of classical compact Lie algebras.}\label{table:maximal_of_classical}
\end{table}

We will now comment on some of the subalgebras appearing in Table~\ref{table:maximal_of_classical}. First, we recall that the notation $\widehat{\oplus}$ stands for the Kronecker sum of two Lie algebras; see~Section \ref{subsec:Kronecker}. The last row of each one of the three tables represents maximal subalgebras induced by irreducible representations $\varrho$ of compact simple Lie algebras. Below we explain the notation and gather some well-known facts about representations of compact Lie algebras that we will use.

First recall that complex representations of a compact semisimple Lie algebra $\g{f}$ are in one-to-one correspondence with complex representations of its complexification $\g{f}^\C$. Irreducible representations (irreps, in what follows) are preserved under this correspondence. By the highest weight theorem, every complex (finite-dimensional) irrep of a compact semisimple Lie algebra $\g{f}$ is determined by its highest weight, which is a covector of a Cartan subalgebra $\g{t}^\C$ of $\g{f}^\C$. A highest weight $\lambda$ is uniquely determined by the nonnegative integers
\[
c_i=\frac{2\langle\lambda,\alpha_i\rangle}{\langle\alpha_i,\alpha_i\rangle}, \qquad i=1,\dots, n,
\]
where $\Pi=\{\alpha_1,\dots,\alpha_l\}$ is a basis of simple roots of the root system $\Delta$ of $\g{f}$. 
We can identify $\lambda$ with its defining vector $(c_1,\dots, c_l)\in \mathbb{Z}_{\geq 0}^l$. We will denote the corresponding irrep of $\g{f}$ by $\varrho_{(c_1,\dots, c_l)}$. The Dynkin diagram of $\g{f}$ where the coefficient $c_i$ (if nonzero) is attached to the node $\alpha_i$ is a common way of representing $\varrho_{(c_1,\dots, c_l)}$. The irreps with $c_i=0$ for all $i\neq j$ and $c_j=1$ are called fundamental representations.

The dimension (or degree) of a representation $\varrho$ will be denoted by $\deg\varrho$. The Weyl's Dimension Formula provides the value of such degree in terms of the highest weight, see for example~\cite[Appendix~A]{kollross:thesis} or~\cite[Section 3.8, Theorem~A]{Samelson}. A useful fact that follows from Weyl's Dimension Formula (see~\cite[Section 3, pp.~19--20]{On:transitive} or~\cite[Appendix~A]{kollross:thesis}) is the following monotonicity property. If $c_i'\geq c_i$ for each $i\in\{1,\dots,l\}$, then
\[
\deg \varrho_{(c_1',\dots, c_l')}\geq \frac{\prod_{i=1}^l(1+c'_i)}{\prod_{i=1}^l(1+c_i)}\deg\varrho_{(c_1,\dots, c_l)}, 
\]
whence $\deg\varrho_{(c_1',\dots, c_l')}\geq \deg\varrho_{(c_1,\dots, c_l)}$, with strict inequality if for some $i$ we have $c_i'>c_i$. Also, if $c_i=\delta_{ij}$ for some $j$, $c_i'\geq c_i$ for all $i$ and $c_k'>c_k$ for some $k$, then $\deg\varrho_{(c_1',\dots, c_l')}\geq\frac{3}{2}\varrho_{(c_1,\dots, c_l)}$.

When discussing maximal subalgebras (induced by representations) of classical Lie algebras in Section~\ref{sec:maximal}, we will make implicit use of the previous monotonicity property of irreps, along with the dimensions of the fundamental representations of simple Lie algebras~\cite[Table~30, p.~378]{Dynkin:max}. A determination of all irreps with low degree can be found in~\cite[Lemma~3.2]{On:transitive}. See also~\cite[Table~26, pp.~206-208]{Dynkin:ss} and~\cite[Appendix~B]{kollross:thesis}.

An irreducible complex representation $\varrho\colon\g{f}\to\g{gl}(V)$ of a compact semisimple Lie algebra $\g{f}$ can be of three mutually exclusive types: real (if $V$ admits an invariant nondegenerate symmetric bilinear form), quaternionic (if $V$ admits an invariant nondegenerate skew-symmetric bilinear form), and complex (otherwise). The first two cases correspond precisely to self-dual representations. We will denote by $\mathrm{Irr}_\R(\g{f})$, $\mathrm{Irr}_\H(\g{f})$, and $\mathrm{Irr}_\C(\g{f})$ the sets of irreducible complex representations of $\g{f}$ of real, quaternionic or complex types, respectively. The notation $\mathrm{Irr}^n_\mathbb{K}(\g{f})$ represents the subset of elements in $\mathrm{Irr}_\mathbb{K}(\g{f})$ of degree $n$, $\mathbb{K}\in\{\R,\C,\H\}$. It is also common to denote the type of a representation $\varrho$ by its Frobenius-Schur indicator $\varepsilon(\varrho)$, which equals $1$, $0$ or $-1$ depending on whether $\varrho\in\mathrm{Irr}_\R(\g{f})$, $\varrho\in\mathrm{Irr}_\C(\g{f})$ or $\varrho\in\mathrm{Irr}_\H(\g{f})$. The type of a complex irrep can be read from the integer vector associated with its highest weight. See for example~\cite[Theorem~E, p.~140]{Samelson} for the case of $\g{f}$ simple, which is the one we are interested in.

\begin{remark}\label{rem:rankf_rankg}
	When considering a maximal subalgebra $\varrho(\g{f})$ of a classical Lie algebra $\g{g}$ induced by a representation $\varrho\in\mathrm{Irr}_\mathbb{K}^n(\g{f})$, we can assume $\rank \g{f}<\rank\g{g}$, since otherwise $\varrho(\g{f})$ would be a maximal subalgebra of $\g{g}$ of maximal rank, and such subalgebras are considered in other rows in Table~\ref{table:maximal_of_classical},  specifically, in the first two rows  for $\g{g}\in\{\g{so}_n,\g{sp}_n\}$, and in the first row for $\g{g}=\g{su}_n$.
\end{remark}


\section{Study of certain pairs}\label{SEC:certain_pairs}

The purpose of this section is to show that the following pairs $\g{h}\subset\g{g}$, such that $\g{h}^\C$ is an $S$-subalgebra of $\g{g}^\C$, have $b>2$:
$$
\g{su}_2\subset\g{g}_2,\quad \g{g}_2\oplus\g{sp}_3\subset\g{e}_7,\quad \g{f}_4\oplus\g{sp}_1\subset\g{e}_7,\quad \g{f}_4\oplus\g{g}_2\subset\g{e}_8,\quad \g{su}_3\subset\g{so}_8.
$$
The first four pairs appear in Table~\ref{table:S-sub_exceptional}, whereas the last one is given by the adjoint representation of $\g{su}_3$.

\subsection{Preliminary facts on canonical generators and $3$-dimensional simple Lie subalgebras}

We start by reviewing· some known necessary tools about canonical generators of complex semisimple Lie algebras and their compact real forms, and of $\g{sl}_2(\C)$-subalgebras of complex semisimple Lie algebras. 

\subsubsection{Canonical generators of a complex semisimple Lie algebra and of its compact real form}\label{subsubsec:canonical}

Let us recall that the root space decomposition of a complex semisimple Lie algebra $\g{u}$ with respect to a Cartan subalgebra $\g{a}$ is given by
\[
\g{u}=\g{a}\oplus\bigoplus_{\alpha\in\Delta}\g{u}_\alpha,
\]
where $\Delta$ is the set of roots. We endow $\g{u}$ with the $\ad(\g{u})$-invariant bilinear form $Q_\g{u}$ obtained from the Killing form of $\g{u}$ by rescaling it on each simple factor in such a way that $Q_\g{u}(H_\alpha,H_\alpha)=\langle\alpha,\alpha\rangle_\g{u}=2$, for each long root $\alpha\in \Delta$ associated with each simple factor of $\g{u}$ (as we did in Section \ref{subsec:Dynkin_index}).

Given a positive root $\alpha\in \Delta^+$, we can construct a $3$-dimensional complex subalgebra of $\g{u}$ isomorphic to $\g{sl}_2(\C)$ as the one spanned by vectors $e_{\alpha}\in\g{u}_{\alpha}$, $f_{\alpha}\in\g{u}_{-\alpha}$ and $\tau_{\alpha}=\frac{2}{\langle\alpha,\alpha\rangle_\g{u}}H_{\alpha}\in\g{a}$ in such a way that
\[ [\tau_\alpha, e_{\alpha}]=2e_{\alpha}, \quad [\tau_\alpha, f_{\alpha}]=-2f_{\alpha},\quad [e_{\alpha},f_{\alpha}]=\tau_{\alpha}.\]
The elements in  $\{\tau_{\alpha}\}_{\alpha\in\Delta}$ are called coroots. Note that ${Q}_{\g{u}}(e_\alpha,f_\alpha)=Q_\g{u}(\frac{1}{2}[\tau_\alpha,e_\alpha],f_\alpha)=\frac{1}{2}Q_\g{u}(\tau_\alpha,[e_\alpha,f_\alpha])=\frac{1}{2}Q_\g{u}(\tau_\alpha,\tau_\alpha)$, which equals $1$ if $\alpha$ is a long root by the definition of $Q_\g{u}$ in~Section \ref{subsec:Dynkin_index}.
Repeating this process for each simple root in $\Pi=\{\alpha_1,\ldots,\alpha_l\}$ it is possible to build a system of generators for $\g{u}$ as a complex Lie algebra. For the sake of brevity, let us denote $\tau_i=\tau_{\alpha_i}$, $e_i=e_{\alpha_i}$, and $f_i=f_{\alpha_i}$. The set $\{\tau_{i},  e_{i},  f_{i}\}^l_{i=1}$ generates $\g{u}$ as a complex Lie algebra. Note that $Q_\g{u}$ vanishes on any two of the elements of $\{\tau_{i},  e_{i},  f_{i}\}^l_{i=1}$, except for $Q_\g{u}(e_i,f_i)=\frac{1}{2}Q_\g{u}(\tau_i,\tau_i)\neq 0$, $i\in\{1,\dots, l\}$,  and for $Q_{\g{u}}(\tau_i,\tau_j)$ when the nodes $i$ and $j$ of the Dynkin diagram are connected.
Moreover, the elements in $\{\tau_{i},  e_{i},  f_{i}\}^l_{i=1}$ satisfy the bracket relations
\begin{equation}
	\label{eq:cansys}
	\begin{aligned}
		[\tau_{i},\tau_{j}] &=0,\qquad\qquad &[\tau_{i},e_{j}]&=a_{ji}e_{j}, \qquad\qquad\qquad & [\tau_{i},f_{j}]&=-a_{ji}f_{j},\\ 
		[e_{i},f_{i}]&=\tau_i,    &[e_{i},f_{j}]&=0 \;\; \text{for }i\neq j,
	\end{aligned}
\end{equation}
where 
\[
a_{ij}=\frac{2\langle\alpha_i,\alpha_j\rangle_\g{u}}{\langle\alpha_j,  \alpha_j\rangle_\g{u}},\quad \text{for $i,j\in\{1,\ldots,l\}$},
\] 
are the integer numbers that constitute the Cartan matrix $A=(a_{ij})$ of $\g{u}$ associated with~$\Pi$.
The set $\{\tau_{i}, e_i, f_i\}^l_{i=1}$ is called a \emph{canonical system of generators} of $\g{u}$ associated with $\g{a}$ and~$\Pi$.  Moreover, if we have two complex semisimple Lie algebras $\g{u}$ and $\widetilde{\g{u}}$ with canonical systems of generators $\{\tau_{i}, e_i, f_i\}^l_{i=1}$ and $\{\widetilde{\tau}_{i}, \widetilde{e}_i, \widetilde{f}_i\}^l_{i=1}$, respectively, and the same Cartan matrices, then there exists a unique isomorphism $\varphi \colon \g{u}\rightarrow \widetilde{\g{u}}$ such that $\varphi(\tau_i)=\widetilde{\tau}_i$, $\varphi(e_i)=\widetilde{e}_i$ and $\varphi(f_i)=\widetilde{f_i}$ for every $i\in\{1,\ldots,l\}$.

The Cartan matrix $A$ also provides   a convenient formula to calculate the image of an arbitrary element in $\g{a}$ under all simple roots:
\begin{equation}\label{EQ:Cartan_matrix}
\begin{pmatrix} \alpha_1 \\ \vdots \\ \alpha_l \end{pmatrix} \left( \sum_{i=1}^l a_i\tau_i  \right) = A\begin{pmatrix} a_1 \\ \vdots \\ a_l \end{pmatrix}.
\end{equation}

Given a complex semisimple Lie algebra $\g{u}$ as above, with canonical generators $\{\tau_{j}, e_j, f_j\}^l_{j=1}$, we can build a compact real form $\g{u}_0$ of $\g{u}$ in a canonical way. Denote by $\g{u}_\R$ the realification of $\g{u}$, that is, $\g{u}$ regarded as a real Lie algebra. We define $\g{u}_0$ as the real Lie subalgebra of $\g{u}_\R$ generated (as a Lie algebra) by $\{i\tau_j, i(e_j+f_j), e_j-f_j  \}^l_{j=1}$.
The compact real structure associated with $\g{u}_0$ is the $\C$-anti-automorphism $\sigma$ of $\g{u}_\R$ given~by 
\begin{equation}\label{eq:real_structure_canonical}
	\sigma(\tau_j)=-\tau_j,\quad \sigma(e_j)=-f_j,\quad \sigma(f_j)=-e_j.
\end{equation}
It can be checked that $\g{u}_0$ is a real Lie subalgebra of $\g{u}_\R$ such that $\g{u}_0\otimes\C=\g{u}$. Then, the Killing form of $\g{u}_0$ coincides with $\mathcal{B}_{\g{u}}\vert_{\g{u}_0\times\g{u}_0}$, and turns out to be negative definite. 

In what follows, we will also need to deal with vectors in root spaces associated with non-simple roots. Thus, given a semisimple complex Lie algebra $\g{u}$ and a set of canonical generators $\{\tau_j,e_j,f_j\}^l_{j=1}$ as above, for each $i_{1},\ldots, i_k\in\{1,\ldots, l\}$, we define
\begin{equation*}
e_{i_1,\cdots,i_k}:=[[[\cdots[[e_{i_1},e_{i_2}],e_{i_3}],]\cdots],e_{i_k}],\quad
f_{i_1,\cdots,i_k}:=[[[\cdots[[f_{i_1},f_{i_2}],f_{i_3}],]\cdots],f_{i_k}].
\end{equation*}

\subsubsection{Three-dimensional simple subalgebras}

In what follows, we will review the theory of $3$-dimensional simple complex subalgebras of complex semisimple Lie algebras, or equivalently, subalgebras isomorphic to $\g{sl}_{2}(\C)$.

Let $\g{u}$ be a complex semisimple Lie algebra, and let $\g{s}$ be a Lie subalgebra of $\g{u}$ isomorphic to $\g{sl}_2(\C)$.  An element $\tau$ of $\g{s}$  is called a \textit{defining vector} of $\g{s}$ if  $\tau$ can be supplemented with two elements $e$ and $f$ of $\g{s}$ such that
\begin{equation}
	[\tau,e]=2e,\quad [\tau,f]=-2f,\quad [e,f]=\tau.
\end{equation}
Hence, the set $\{\tau,e,f\}$ is a canonical system of generators for $\g{s}$. Moreover, since $\g{sl}_2(\C)$ has no outer automorphisms, one can prove that two  subalgebras $\g{s}$ and $\g{s'}$ of $\g{u}$  isomorphic to $\g{sl}_{2}(\C)$ are conjugate if and only if  there are defining vectors $\tau$ of $\g{s}$ and $\tau'$ of $\g{s}'$ which are conjugate in $\g{u}$.

Let $\tau$ be a defining vector of $\g{s}$.  As in~Section \ref{subsubsec:canonical}, we fix a Cartan subalgebra $\g{a}$ of $\g{u}$, consider the corresponding set $\Delta$ of roots and fix a subset $\Pi=\{\alpha_1,\dots,\alpha_l\}$ of simple roots of $\Delta$. Thus, we may assume without loss of generality that $\tau$ belongs to the Cartan subalgebra $\g{a}$ of $\g{u}$ and that $\alpha(\tau)\ge0$ for every simple root $\alpha\in\Pi$. It can be proved that $\alpha(\tau)\in\{0,1,2\}$ for each $\alpha\in\Pi$, see \cite[Theorem 8.3]{Dynkin:ss}. The vector  $(\alpha_1(\tau),\ldots,\alpha_l(\tau))\in\{0,1,2\}^l$ is called the \textit{characteristic} of $\g{s}$. The characteristic of $\g{s}$ is represented by attaching the number $\alpha_{i}(\tau)\in\{0,1,2\}$ to the node corresponding to $\alpha_i$ in the Dynkin diagram of $\g{u}$.

The characteristic of a $3$-dimensional simple complex subalgebra $\g{s}$ characterizes this subalgebra completely (up to automorphism of $\g{u}$). In other words, given two $3$-dimensional simple subalgebras $\g{s}$ and $\g{s}'$, there exists an automorphism $\varphi$ of $\g{u}$ such that $\varphi(\g{s})=\g{s}'$ if and only if $\g{s}$ and $\g{s}'$ have the same characteristic.  Moreover, the number of conjugacy classes of $3$-dimensional simple subalgebras with the same characteristic is equal to the quotient of the number symmetries of the Dynkin diagram of $\g{u}$ divided by the number of symmetries of the Dynkin diagram of $\g{u}$ preserving the characteristic (see \cite[Theorem 8.2]{Dynkin:ss}). 

\subsection{Analysis of the pairs} With the previous setup, we can now proceed to bound $b$ from below for the pairs stated at the beginning of this section. We recall that a superscript denotes the Dynkin index of the associated complexification of the Lie algebra embedding.

\begin{proposition}\label{prop:su2_g2}
We have $b(\g{su}_2^{28}\subset\g{g}_2)\geq 3$.
\end{proposition}
\begin{proof} We need to find a description of the embedding $\g{su}_2^{28}\subset\g{g}_2$. To do that, we will work on the complexification $\g{u}=\g{g}_2(\C)$. Recall that the positive roots of $\g{g}_2(\C)$ are  
\[\Delta^+=\{\alpha_1,\alpha_2,\alpha_1+\alpha_2,\alpha_1+2\alpha_2, \alpha_1 + 3\alpha_2, 2\alpha_1+3\alpha_2  \},
\]
where $\alpha_1$ and $\alpha_2$ are the simple roots, being $\alpha_1$ the longest simple root. Let $\{\tau_i,e_i,f_i\}^2_{i=1}$ be a canonical set of generators for $\g{g}_2(\C)$ and let $\sigma$ be the compact real structure associated with this canonical set of generators, see~\eqref{eq:real_structure_canonical}.

By looking at \cite[Table~16]{Dynkin:ss} we see that there is a subalgebra $\g{s}\subset\g{g}_2(\C)$ isomorphic to $\g{sl}_2(\C)$ with $\ind_D(\g{s})=28$ whose characteristic is given by
\begin{center}
	\vspace{-1.4em}
\begin{tikzpicture}[node distance=2*\nodedistance, g/.style={circle,inner sep=1.5*\circleinnersep,draw}]
	\node[g] (a1) [label=below:$\alpha_1$, label=above:\tiny$\mathbf{2}$] {};
	\node[g] (a2) [right=of a1, label=below:$\alpha_2$, label=above:\tiny$\mathbf{2}$] {}
	edge []  (a1);
	\draw [double, double distance=1.5*\circleinnersep, arrows={-Implies}] (a1.east) to (a2.west);
	\draw [] (a1.east) to (a2.west);
\end{tikzpicture}
\vspace{-1.5em}
\end{center}
Now we will find a defining vector $\tau$ for this subalgebra. On the one hand, it must satisfy $\alpha_1(\tau)=\alpha_2(\tau)=2$. On the other hand, we know that $\tau$ must be of the form $\tau=a_1 \tau_1 + a_2\tau_2$ for some $a_1,a_2\in\C$. Since $\alpha_1$, $\alpha_2$ applied to $a_1 \tau_1 + a_2\tau_2$ can be computed using $\eqref{EQ:Cartan_matrix}$, and taking into account the explicit expression of the Cartan matrix of $\g{g}_2(\C)$, given by $\big(\begin{smallmatrix}
  2 & -3\\
  -1 & 2
\end{smallmatrix}\big)$, altogether we arrive at the system
\begin{equation*}
\begin{aligned}
2&=\alpha_1(\tau)=2 a_1 -3 a_2,\\
2&=\alpha_2(\tau)=-a_1 +2 a_2.
\end{aligned}
\end{equation*} 
Hence, $a_1=10$ and $a_2=6$, which implies that the defining vector is $\tau=10\tau_1 + 6 \tau_2$. 

Now define $e:= e_{1} + e_2$ and $f:=10f_1 + 6f_2$ and note that $\tau,e,f$ satisfy the relations in~\eqref{eq:cansys}. Then $\{\tau,e,f\}$ is a canonical set of generators for the subalgebra $\g{s}$; in particular $\g{s}=\spann_\C\{\tau,e,f\}$. Let us check that the subalgebra spanned by $\{\tau,e,f\}$ indeed has Dynkin index $28$. Since $\alpha_1$ is the longest root of $\g{g}_2(\C)$, we have $\langle\alpha_1,\alpha_1\rangle_\g{u}=2$, $\langle\alpha_1,\alpha_2\rangle_\g{u}=-1$ and $\langle\alpha_2,\alpha_2\rangle_\g{u} =2/3$. Then we can write $\tau=10H_{\alpha_1} + 18 H_{\alpha_2}$ and we obtain
\begin{align*}
\ind_D(\g{s})=\frac{Q_{\g{u}}(\tau,\tau)}{2}&=\frac{Q_{\g{u}}(10 H_{\alpha_1} + 18 H_{\alpha_2},10 H_{\alpha_1} + 18 H_{\alpha_2})}{2}\\
&=\frac{1}{2}\left({100}{\langle\alpha_1,\alpha_1\rangle_\g{u}} +{360\langle\alpha_1,\alpha_2\rangle_\g{u}} +{324}{\langle\alpha_2,\alpha_2\rangle_\g{u}}\right)\\
&=\frac{1}{2}\left( 200 -360 + 216   \right)=28.
\end{align*}
Therefore, it follows from \cite[Table~16 and Theorem~8.2]{Dynkin:ss} that $\g{s}$ is the only subalgebra of $\g{g}_2(\C)$ isomorphic to $\g{sl}_2(\C)$ with index $28$, up to automorphism or conjugacy. 
Unfortunately, $\g{s}$ is not invariant under $\sigma$, the compact real structure associated with the canonical system of generators $\{\tau_i,e_i,f_i\}_{i=1}^2$ for $\g{g}_2(\C)$. Thus we need to find a conjugate subalgebra that is invariant under $\sigma$. Consider the Lie algebra automorphism $\phi$ of $\g{g}_2(\C)$ defined by
\[\phi(\tau_i)=\tau_i,\quad \phi(e_1)={\sqrt{10}} e_1,\quad \phi(e_2)={\sqrt{6}} e_2,\quad \phi(f_1)=\frac{1}{\sqrt{10}} f_1,\quad \phi(f_2)=\frac{1}{\sqrt{6}} f_2,  \]
where $i\in\{1,2\}$. Then $\phi$ sends $\g{s}$ to $\g{s}':=\spann_\C\{\tau, \sqrt{10} e_1 + \sqrt{6} e_2,\sqrt{10} f_1 + \sqrt{6} f_2 \}$. Observe that $\g{s}$ and $\g{s}'$ are conjugate in $\g{g}_2(\C)$ because $\g{g}_2(\C)$ has no outer automorphisms. Moreover, using~\eqref{eq:real_structure_canonical} one checks that $\g{s}'$ is invariant under $\sigma$. It follows that
\[
\g{h}:=\g{s}'\cap\mathrm{Fix}(\sigma)=\spann_\C\{10\tau_1 +6\tau_2,\sqrt{10}e_1+\sqrt{6}e_2,\sqrt{10}f_1+\sqrt{6}f_2 \}\cap \mathrm{Fix}(\sigma)
\] 
is a real Lie subalgebra of $\mathrm{Fix}(\sigma)=\g{g}_2$ with $\g{h}^\C=\g{s}'$ and $\ind_D(\g{h}^\C)=28$. Hence $\g{h}$ is conjugate to~$\g{su}_2^{28}$. Computing the intersection $\g{s}'\cap\mathrm{Fix}(\sigma)$ explicitly we find that
\[
\g{h}=\spann_\R\{i(10H_{\alpha_1}+18H_{\alpha_2}),i(\sqrt{10}(e_1+f_1) +\sqrt{6}(e_2+f_2)),\sqrt{10}(e_1-f_1) +\sqrt{6}(e_2-f_2)  \}.  
\]

Now we are ready to estimate $b(\g{su}_2^{28}\subset\g{g}_2)$. From the description of the generators of $\g{h}$ it follows that $\g{h}\subset\g{t}\oplus\widetilde{\g{g}_{\alpha_1}}\oplus\widetilde{\g{g}_{\alpha_2}}$, in the notation of \eqref{eq:real_root_space}. It follows that $\widetilde{\g{g}_{\alpha_1+3\alpha_2}}$ and $\widetilde{\g{g}_{\alpha_1+\alpha_2}}$ are contained in $\g{p}:=\g{h}^\perp$, and moreover they commute because $(\alpha_1+3\alpha_2)\pm(\alpha_1+\alpha_2)\neq 0$ are not roots of $\g{g}_2$, see~\eqref{eq:bracket_root_spaces_real}. Then, any nonzero element $x\in\widetilde{\g{g}_{\alpha_1+3\alpha_2}}$ satisfies $\R x\oplus \widetilde{\g{g}_{\alpha_1+\alpha_2}}\subset Z_{\g{p}}(x)$. It follows that $b\geq \dim Z_{\g{p}}(x)\geq 3$.
\end{proof}

\begin{proposition}\label{prop:sp1f4_e7}
For the pair $\g{f}_4^1\oplus\g{sp}_1^3\subset\g{e}_7$ we have $b\geq 3$.
\end{proposition}

\begin{proof}
Let $\g{s}\subset\g{e}_7(\C)$ be the complexification of the pair $\g{f}_4^1\oplus\g{sp}_1^3\subset\g{e}_7$. A description of the subalgebra $\g{s}=\g{f}_4(\C)\oplus\g{sl}_2(\C)$, up to conjugation, is given in~\cite[Table~35, p.~225]{Dynkin:ss}. To describe it, let $\{\tau_j,e_j,f_j\}^7_{j=1}$ be a canonical set of generators of $\g{e}_7(\C)$. Then, a set of generators for $\g{f}_4(\C)$ is given by:
\begin{equation}
\label{eq:genf4}
\{ \tau_1,e_1,f_1, \tau_2,e_2,f_2,z,e_z ,\sigma(e_z) ,u, e_u,\sigma(e_u)   \},
\end{equation}
where $z=2\tau_3 + \tau_4 +\tau_7$, $e_z=e_{37}-e_{34}$, $u=\tau_4 + 2\tau_5 +\tau_6$ and $e_u=e_{45} + e_{56}$. A set of generators for $\g{sl}_2(\C)$ is given by
\begin{equation}
\label{eq:gensl2}
\{\tau_{7} +\tau_{4} +\tau_{6}, e_{7}+e_4+e_6, f_7 +f_4+f_6\}.
\end{equation}

Observe that $\g{s}$ is invariant under $\sigma$, the compact real structure associated with the canonical system of generators $\{\tau_i,e_i,f_i\}_{i=1}^7$ for $\g{e}_7(\C)$. Thus $\g{h}:=\g{s}\cap \mathrm{Fix}(\sigma)$ is a real Lie subalgebra of $\mathrm{Fix}(\sigma)\simeq\g{e}_7$ whose complexification is $\g{s}\subset\g{e}_7(\C)$, hence $\g{h}$ is conjugate to $\g{f}_4^1\oplus\g{sp}_1^3$ in $\g{e}_7$.

Now we estimate $b(\g{h}\subset\g{e}_7)$. From the description of the generators of $\g{s}$, we see that $\widetilde{\g{g}_{\alpha_3}}$ and $\widetilde{\g{g}_{\alpha_3+\alpha_4 +\alpha_7}}$ are contained in $\g{p}:=\g{h}^\perp$. Moreover, the two subspaces commute since $\alpha_3\pm(\alpha_3+\alpha_4 +\alpha_7)\neq 0$ are not roots of $\g{e}_7$, see~\eqref{eq:bracket_root_spaces_real}. Then any nonzero $x\in\widetilde{\g{g}_{\alpha_3}}$ satisfies $\R x\oplus \widetilde{\g{g}_{\alpha_3+\alpha_4 +\alpha_7}}\subset Z_{\g{p}}(x)$. Consequently $b\geq \dim Z_{\g{p}}(x)\geq 3$.
\end{proof}

\begin{proposition}\label{prop:g2sp3_e7}
For the pair $\g{g}_2^1\oplus\g{sp}_3^1\subset\g{e}_7$ we have $b\geq 6$.
\end{proposition}

\begin{proof}

Let $\g{s}\subset\g{e}_7(\C)$ be the complexification of the pair $\g{g}_2^1\oplus\g{sp}_3^1\subset\g{e}_7$. A description of $\g{s}=\g{g}_2(\C)\oplus\g{sp}_3(\C)$, up to conjugation, is given in~\cite[Table~35, p.~224]{Dynkin:ss}. To describe it, let $\{\tau_j,e_j,f_j\}^7_{j=1}$ be a canonical set of generators of $\g{e}_7(\C)$. A set of generators for $\g{g}_2(\C)$ is given by
$$
\{\tau_1,e_1,f_1,y,e_y,\sigma(e_y)\},
$$
where $y=3\tau_2 + 4\tau_3 + 3\tau_4 +2\tau_5 +\tau_6 +2\tau_7$ and $e_y=e_{23456} - e_{23457} +e_{23473}$.

For the $\g{sp}_3(\C)$ factor, a set of generators is given by 
$$
\{u,e_u,\sigma(e_u),v,e_v,\sigma(e_v),\tau_4,e_4,f_4\},
$$
where $u=\tau_6 +\tau_7$, $e_u=e_{6}+ e_{7}$, $v=\tau_3 +\tau_5$ and $e_v=e_{3} + e_{5}$.

Additionally, there is a subalgebra $\g{sl}_6(\C)$ of $\g{e}_7(\C)$ given by the following set of generators:
\[
\{\tau_i,  e_{i}, f_{i}\},\qquad \text{with } i\in\{3,4,5,6,7\}.
\]
Hence, $\g{sl}_6(\C)$ contains $\g{sp}_3(\C)$. Moreover, $\g{sl}_6(\C)$ is orthogonal to $\g{g}_2(\C)$ with respect to the Killing form of $\g{e}_7(\C)$. Indeed, clearly $\tau_1$ is orthogonal to $\g{sl}_6(\C)$, and  $y$ is also orthogonal to $\g{sl}_6(\C)$, since
\[
Q_{\g{e}_7(\C)}(y,\tau_j)=(3a_{2j}+4a_{3j}+3a_{4j} +2 a_{5j} +a_{6j} +2a_{7j}  )=0 \quad \text{for every $j\in\{3,4,5,6,7\}$},  
\]
where $(a_{ij})$ is the Cartan matrix of $\g{e}_7(\C)$, which satisfies $a_{ii}=2$, $a_{ij}=-1$ whenever $\alpha_i$ and $\alpha_j$ are joined by an edge in the Dynkin diagram of $\g{e}_7(\C)$, and $\alpha_{ij}=0$ otherwise. The orthogonal complement of $\text{span}_\C\{\tau_1,y\}$ in $\g{g}_2(\C)$ lies in a direct sum of root spaces of $\g{e}_7(\C)$ associated with roots with an $\alpha_1$ or $\alpha_2$ summand so, by the splitting given in~\eqref{eq:root_space_decomposition}, it is orthogonal to $\g{sl}_6(\C)$ as well. Altogether we conclude that $\g{g}_2(\C)$ is orthogonal to $\g{sl}_6(\C)$.

Now, we observe that the subalgebras $\g{s}=\g{g}_2(\C)\oplus\g{sp}_3(\C)$ and $\g{sl}_6(\C)$ are invariant by the compact real structure $\sigma$ of $\g{e}_7(\C)$ associated to $\{\tau_j,e_j,f_j\}^7_{j=1}$. Thus $\g{h}:=\g{s}\cap \mathrm{Fix}(\sigma)$ is conjugate to $\g{g}_2^1\oplus\g{sp}_3^1$ in $\g{e}_7$, and $\g{k}:=\g{sl}_6(\C)\cap \mathrm{Fix}(\sigma)$ is a subalgebra isomorphic to $\g{su}_6$. By the discussion above $\g{sp}_3^1$ is contained in $\g{k}$, in fact $\g{sp}_3^1\subset\g{k}$ is a symmetric pair, as it is fixed by the involutive automorphism of $\g{su}_6$ induced by the symmetry of the $\g{su}_6$-Dynkin subdiagram that fixes $\alpha_4$, and switches $\alpha_3$ with $\alpha_5$, and $\alpha_6$ with $\alpha_7$. Since this symmetric pair has $b=6$~\cite{DGM}, and $\g{g}_2^1$ is orthogonal to $\g{k}$, Lemma~\ref{lemma:S-sub_orthogonal} yields $b(\g{g}_2^1\oplus\g{sp}_3^1\subset\g{e}_7)\geq b(\g{sp}_3^1\subset\g{su}_{6})=6$.
\end{proof}

\begin{proposition}\label{prop:f4g2_e8}
For the pair $\g{f}_4^1\oplus\g{g}_2^1\subset\g{e}_8$ we have $b\geq 10$.
\end{proposition}

\begin{proof}
Let $\g{s}\subset\g{e}_8(\C)$ be the complexification of the pair $\g{f}_4^1\oplus\g{g}_2^1\subset\g{e}_8$. A description of $\g{s}=\g{f}_4(\C)\oplus\g{g}_2(\C)$, up to conjugation, is given in~\cite[Table~35, p.~226]{Dynkin:ss}. To describe it, let $\{\tau_j,e_j,f_j\}^8_{j=1}$ be a canonical set of generators of $\g{e}_8(\C)$. We can choose the following set of generators for $\g{f}_4(\C)$:
\begin{equation}
\label{eq:genf4e8}
\{ \tau_5,e_5,f_5, \tau_8,e_8,f_8,v,e_v,\sigma(e_v), w,e_w,\sigma(e_w) \},
\end{equation}
where
$$
v=\tau_4 + \tau_6,\qquad e_v=e_{4}+e_{6},\qquad w=\tau_3 + \tau_7,\qquad e_{w}=e_{3} + e_{7}.
$$
Also we have the following generators for $\g{g}_2(\C)$:
$$
\{  \tau_1,e_1,f_1,y,e_y,\sigma(e_y) \},
$$
where
\[
y=3\tau_2 +4\tau_3 +5\tau_4 +6\tau_5 + 4\tau_6 + 2\tau_7 + 3\tau_8,\qquad e_y=e_{234568543} - e_{234567854} + e_{234567856}.
\]

We also consider a subalgebra, isomorphic to $\g{e}_6(\C)$, which is generated by:
\[
\{\tau_i,  e_{i}, f_{i}\}\qquad \text{with } i\in\{3,4,5,6,7,8\}.
\]
Clearly $\g{e}_6(\C)$ contains $\g{f}_4(\C)$.  Moreover, $\g{e}_6(\C)$ is orthogonal to $\g{g}_2(\C)$ with respect to the Killing form of $\g{e}_8(\C)$. Indeed, clearly $\tau_1$ is orthogonal to $\g{e}_6(\C)$, and  $y$ is also orthogonal to $\g{e}_6(\C)$ because
\[
Q_{\g{g}}(y,\tau_j)=( 3a_{2j} + 4 a_{3j} + 5 a_{4j}  +6 a_{5j} + 4 a_{6j} +2 a_{7j} + 3 a_{8j} )=0, 
\]
for every $j\in\{3,4,5,6,7,8\}$, where $(a_{ij})$ is the Cartan matrix of $\g{e}_8(\C)$, given by $a_{ii}=2$, $a_{ij}=-1$ if $\alpha_i$ is joined to $\alpha_j$ in the Dynkin diagram, and $a_{ij}=0$ otherwise. The orthogonal complement of $\text{span}_\C\{\tau_1,y\}$ in $\g{g}_2(\C)$ lies in a direct sum of root spaces of $\g{e}_8(\C)$ associated with roots with an $\alpha_1$ or $\alpha_2$ summand so, by the splitting given in~\eqref{eq:root_space_decomposition}, it is orthogonal to $\g{e}_6(\C)$. Thus, $\g{e}_6(\C)$ is orthogonal to $\g{g}_2(\C)$. 

Finally note that the subalgebras $\g{s}=\g{f}_4(\C)\oplus\g{g}_2(\C)$ and $\g{e}_6(\C)$ are invariant by the compact real structure $\sigma$ of $\g{e}_8(\C)$ associated to $\{\tau_j,e_j,f_j\}^8_{j=1}$. Then $\g{h}:=\g{s}\cap \mathrm{Fix}(\sigma)$ is conjugate to $\g{f}_4^1\oplus\g{g}_2^1$ in $\g{e}_8$, and $\g{k}:=\g{e}_6(\C)\cap \mathrm{Fix}(\sigma)$ is a subalgebra isomorphic to $\g{e}_6$. By the discussion above $\g{f}_4^1$ is contained in $\g{k}$, and indeed $\g{f}_4^1\subset\g{k}$ is a symmetric pair (as there is a unique $\g{f}_4$ in $\g{e}_6$ up to conjugacy, see e.g.\ \cite[Theorem 11.1 and Table 25, p.~ 203]{Dynkin:ss}). Since this pair has $b=10$~\cite{DGM}, and $\g{g}_2^1$ is orthogonal to $\g{k}$, by Lemma~\ref{lemma:S-sub_orthogonal} we conclude that $b(\g{f}_4^1\oplus\g{g}_2^1\subset\g{e}_8)\geq b(\g{f}_4\subset\g{e}_{6})=10$.
\end{proof}

\begin{proposition}\label{prop:su3_so8}
The pair $\g{su}_3\subset\g{so}_8$ induced by the adjoint representation of $\g{su}_3$ satisfies $b\geq 3$.
\end{proposition}

\begin{proof}
We start by giving an explicit description of the embedding. Let $E_{jk}$, $F_{jk}$ be the $3\times 3$ matrices given by
$$
E_{jk}=\begin{cases}
1 & \text{in the position } (j,k),\\
-1 & \text{in the position } (k,j),\\
0 & \text{otherwise},\\
\end{cases}\qquad
F_{jk}=\begin{cases}
i &\text{in the position } (j,k),\\
i & \text{in the position } (k,j),\\
0 & \text{otherwise}.\\
\end{cases}
$$
Define the vectors
\begin{align*}
&e_1=\tfrac{1}{2\sqrt{3}}\diag(i,0,-i),& &e_2=\tfrac{1}{6}\diag(i,-2i,i),& &e_3=\tfrac{1}{2\sqrt{3}}E_{12},& &e_4=\tfrac{1}{2\sqrt{3}}F_{12}, \\
&e_5=\tfrac{1}{2\sqrt{3}}E_{13},& &e_6=\tfrac{1}{2\sqrt{3}}F_{13}, & &e_7=\tfrac{1}{2\sqrt{3}}E_{23},& &e_8=\tfrac{1}{2\sqrt{3}}F_{23}.
\end{align*}
It follows that $\{e_1,e_2,\dots,e_8 \}$ is an orthonormal basis of $\g{su}_3$ with respect to the Killing form~$\mathcal{B}(X,Y)=-6\tr(XY)$ of $\g{su}_3$. Now, each $e_k$ induces a matrix $\tilde e_k\in\g{so}_8$ with entries given by $(\tilde e_k)_{ij}=\mathcal{B}([e_k,e_i],e_j)$, and by construction $\{\tilde e_1,\tilde e_2,\dots,\tilde e_8 \}$ is a basis of the subalgebra $\g{su}_3\subset\g{so}_8$. Then the subalgebra $\g{su}_3\subset\g{so}_8$ consists of the matrices $\sum_{k=1}^8 x_k\tilde e_k$ with $x_1,\dots,x_8\in\R$, which can be computed to be
$$
\begin{pmatrix}
 0 & 0 & \frac{x_4}{2 \sqrt{3}} & -\frac{x_3}{2 \sqrt{3}} & \frac{x_6}{\sqrt{3}} & -\frac{x_5}{\sqrt{3}} & \frac{x_8}{2 \sqrt{3}} & -\frac{x_7}{2 \sqrt{3}} \\
 0 & 0 & \frac{x_4}{2} & -\frac{x_3}{2} & 0 & 0 & -\frac{x_8}{2} & \frac{x_7}{2} \\
 -\frac{x_4}{2 \sqrt{3}} & -\frac{x_4}{2} & 0 & \frac{x_1}{2 \sqrt{3}}+\frac{x_2}{2} & -\frac{x_7}{2 \sqrt{3}} & -\frac{x_8}{2 \sqrt{3}} & \frac{x_5}{2 \sqrt{3}} & \frac{x_6}{2 \sqrt{3}} \\
 \frac{x_3}{2 \sqrt{3}} & \frac{x_3}{2} & -\frac{x_1}{2 \sqrt{3}}-\frac{x_2}{2} & 0 & \frac{x_8}{2 \sqrt{3}} & -\frac{x_7}{2 \sqrt{3}} & \frac{x_6}{2 \sqrt{3}} & -\frac{x_5}{2 \sqrt{3}} \\
 -\frac{x_6}{\sqrt{3}} & 0 & \frac{x_7}{2 \sqrt{3}} & -\frac{x_8}{2 \sqrt{3}} & 0 & \frac{x_1}{\sqrt{3}} & -\frac{x_3}{2 \sqrt{3}} & \frac{x_4}{2 \sqrt{3}} \\
 \frac{x_5}{\sqrt{3}} & 0 & \frac{x_8}{2 \sqrt{3}} & \frac{x_7}{2 \sqrt{3}} & -\frac{x_1}{\sqrt{3}} & 0 & -\frac{x_4}{2 \sqrt{3}} & -\frac{x_3}{2 \sqrt{3}} \\
 -\frac{x_8}{2 \sqrt{3}} & \frac{x_8}{2} & -\frac{x_5}{2 \sqrt{3}} & -\frac{x_6}{2 \sqrt{3}} & \frac{x_3}{2 \sqrt{3}} & \frac{x_4}{2 \sqrt{3}} & 0 & \frac{x_1}{2 \sqrt{3}}-\frac{x_2}{2} \\
 \frac{x_7}{2 \sqrt{3}} & -\frac{x_7}{2} & -\frac{x_6}{2 \sqrt{3}} & \frac{x_5}{2 \sqrt{3}} & -\frac{x_4}{2 \sqrt{3}} & \frac{x_3}{2 \sqrt{3}} & \frac{x_2}{2}-\frac{x_1}{2 \sqrt{3}} & 0 \\
\end{pmatrix}.
$$
Consider the matrices $X:=E_{12}$, $Y:=E_{36}+E_{45}$ and $Z:=E_{58}+E_{67}$, where $E_{jk}$ is now the $8\times 8$ matrix whose entries equal $1$ in the position $(j,k)$, $-1$ in the position $(k,j)$ and $0$ otherwise. We observe that $X,Y,Z$ belong to $\g{su}_3^\perp$, and moreover $[X,Y]=[X,Z]=0$. Thus, $b(\g{su}_3\subset\g{so}_8)\geq 3$.
\end{proof}


\section{Maximal subalgebras}\label{sec:maximal}

This section contains the proof of the following result.

\begin{theorem}\label{thm:maximal_b_neq_2}
Let $\g{h}$ be a maximal Lie subalgebra of a compact Lie algebra $\g{g}$. Then the pair $\g{h}\subset\g{g}$ satisfies $b\neq 2$.
\end{theorem}

We split the proof into two cases. The case where $\g{g}$ is simple is the content of Theorem~\ref{thm:g_simple}, and the non-simple case is given in Lemma~\ref{LEM:g_non_simple} below.

\begin{theorem}\label{thm:g_simple}
Let $\g{g}$ be a compact simple Lie algebra and $\g{h}\subset\g{g}$ a maximal Lie subalgebra. Then the pair $\g{h}\subset\g{g}$ satisfies $b\neq 2$.
\end{theorem}

\begin{proof}
The proof will go as follows. For each simple $\g{g}$ we consider all its maximal subalgebras $\g{h}$ and prove that $b(\g{h}\subset\g{g})\neq 2$. By Lemma~\ref{lemma:corank} we have $b>\rank\g{g}-\rank\g{h}$, so we can restrict to subalgebras with $\rank\g{g}-\rank\g{h}\leq 2$. The case $\rank\g{g}-\rank\g{h}=0$ has been treated in Proposition~\ref{PROP:maximal_rank_b_neq_2}. Thus we need to consider maximal subalgebras with $\rank\g{g}-\rank\g{h}\in\{1, 2\}$. Recall throughout the proof that for all symmetric pairs the exact value of $b$ is known and is never equal to 2, see \cite{DGM}.

We start with the exceptional Lie algebras $\g{g}\in\{\g{g}_2,\g{f}_4,\g{e}_6,\g{e}_7,\g{e}_8\}$. The maximal subalgebras with $\rank\g{g}-\rank\g{h}\in\{1, 2\}$ up to conjugacy can be found in Table~\ref{table:S-sub_exceptional}. For $\g{g}=\g{g}_2$, the only subalgebra is $\g{su}_{2}$, and $b\geq 3$ by Proposition~\ref{prop:su2_g2}. For $\g{g}=\g{f}_4$ the only subalgebra is $\g{g}_2\oplus\g{su}_2$, and we can use Lemma~\ref{lem:b_subalgebra_k} with $\g{k}=\g{so}_{9}$ to obtain that $b\geq 5$. For $\g{g}=\g{e}_6$ there are three subalgebras: $\g{sp}_4$, $\g{f}_4$ and $\g{g}_2\oplus\g{su}_3$. The first two subalgebras induce symmetric pairs and $b$ is 26 and 10, respectively. For $\g{g}_2\oplus\g{su}_3$ we can use Lemma~\ref{lem:b_subalgebra_k} with $\g{k}=\g{f}_4\subset\g{g}=\g{e}_6$ to obtain $b\geq 7$. For $\g{g}=\g{e}_{7}$ there are two subalgebras $\g{g}_2\oplus\g{sp}_3$ and $\g{f}_4\oplus\g{sp}_1$, and the corresponding pairs have $b\geq 6$ and $b\geq 3$ by Propositions~\ref{prop:g2sp3_e7} and \ref{prop:sp1f4_e7}, respectively. Finally, for $\g{g}=\g{e}_{8}$ we have $\g{f}_4\oplus\g{g}_2$, which satisfies $b\geq 6$ by virtue of Proposition~\ref{prop:f4g2_e8}.

Now we discuss the classical Lie algebras $\g{g}\in\{\g{sp}_n,\g{so}_n,\g{su}_n\}$. Their maximal Lie subalgebras are listed in Table~\ref{table:maximal_of_classical}. We will make use of standard facts about irreducible representations of compact Lie algebras, see the end of Section \ref{subsubsec:classification_maximal} for the main facts and references.

\emph{Case $\g{g} = \g{sp}_n$.}

We start with the case $\g{g}=\g{sp}_{n}$, $n\geq 2$. The subalgebras $\g{sp}_k\oplus\g{sp}_{n-k}$ and $\g{u}_n$ yield symmetric pairs in all cases, so $b\neq 2$. For the subalgebra $\g{so}_p\kro\g{sp}_q$ with $pq=n$, $p\geq 3$ and $q\geq 1$, we have $b\geq 3$ by Lemma~\ref{lemma:so_kro_sp}. We are left with subalgebras of the form $\varrho(\g{f})$, where $\g{f}$ is a compact simple Lie algebra, $\varrho\in\mathrm{Irr}_\H(\g{f})$, and $\deg \varrho=2n$. By Lemma~\ref{lemma:corank} and Proposition~\ref{PROP:maximal_rank_b_neq_2}, we can restrict to compact Lie algebras $\g{f}$ with $m:=\rank\g{f}\in\{n-2,n-1\}$. We discuss each possible $\g{f}$ and its representations (recall that we use irrep to refer to irreducible representation).
	\begin{enumerate}[\rm(a)]
		\item If $\g{f}\in\{\g{g}_2,\g{f}_4,\g{e}_6,\g{e}_8\}$, then $\mathrm{Irr}_\H(\g{f})=\emptyset$, and if $\g{f}=\g{e}_7$ the lowest dimensional nontrivial representation has $\deg\varrho=56=2\cdot 28$, but $\rank\g{e}_7\notin\{26,27\}$. 
		
		\item $\g{f}=\g{su}_{m+1}$, $m\geq 1$. The only irreps of quaternionic type arise when $m\equiv 1\mod 4$, and they correspond precisely to the ones with highest weight $(c_1,\dots,c_m)$, where $c_{2k+1}$ is odd and $m=4k+1$. The dimension of the fundamental representation with $c_{2k+1}=1$ is $\binom{4k+1}{2k+1}\neq 2n\in\{m+1,m+2\}$ whenever $m\geq 5$. Hence, we are left with the case $m=1$. Then $n\in\{2,3\}$ and we are led to the $4$- and $6$-dimensional irreps of $\g{su}_2$ of quaternionic type. If $n=2$, $\varrho(\g{su}_2)$ yields the embedding of $\g{su}_2$ as a maximal subalgebra in $\g{sp}_2$, this corresponds to Type 11 in Table~\ref{TABLE:b1} so $b=1$. If $n=3$, then $\g{h}\cong\g{su}_2$ and $\g{g}\cong\g{sp}_3$, and taking $\g{k}=\g{sp}_2\oplus\g{sp}_1$ in Lemma~\ref{lem:b_subalgebra_k} shows that $b(\g{su}_2\subset\g{sp}_3)\geq 4$.
		
		\item $\g{f}=\g{sp}_m$, $m\geq 2$. The lowest dimensional irrep of $\g{sp}_m$ is the standard representation, with highest weight $(1,0,\dots, 0)$ and $\deg \varrho=2m$, but since we have to restrict to $\deg \varrho=2n$, then we would have $n=m$, which we have discarded. The second lowest dimensional fundamental representation of $\g{sp}_m$  has $\deg \varrho=\binom{2m}{2}-\binom{2m}{0}=2m^2-m-1$, which is $>2n$ if $m\geq 3$ and $n\in\{m+1,m+2\}$. This also implies that the dimension of any other possible irrep $\varrho$ of $\g{sp}_m$, $m\geq 3$, is higher than $2n$, unless maybe if its highest weight is of the form $(c_1,0,\dots, 0)$.  Since the representation must be quaternionic, $c_1$ must be odd, hence at least $3$.  But the dimension of the irrep with highest weight $(3,0,...,0)$ is $\frac{m(2m+1)(2m+2)}{3} > 2n$ for all $m\geq 2$.
        We are left with the case $m=2$, but the lowest dimensional irrep of $\g{sp}_2$ of quaternionic type (apart from the standard one) is $\varrho_{(1,1)}$, which has dimension $16>2n$, for $n\in\{3,4\}$. All in all, we conclude that there are no quaternionic irreps of $\g{sp}_m$ in $\g{sp}_n$ when $m\geq 2$ and $m\in \{n-2,n-1\}$.
		
		\item $\g{f}=\g{so}_{2m+1}$, $m\geq 3$. The only irreps of quaternionic type appear when $m\equiv 1$ or $2\mod 4$ and correspond to the highest weights of the form $(c_1,\dots,c_m)$ with $c_m$ odd. We have $\deg \varrho_{(0,\dots, 0,1)}=2^m> 2n$, for every $m\geq 5$ and $n\in\{m+1,m+2\}$. Thus, every $\varrho\in\mathrm{Irr}_\H(\g{so}_{2m+1})$ has $\deg\varrho>2n$, for $m\in\{n-2,n-1\}$, and we get no examples.
		
	\item $\g{f}=\g{so}_{2m}$, $m\geq 4$. The only irreps of quaternionic type appear when $m\equiv 2\mod 4$ and correspond to the highest weights $(c_1,\dots, c_m)$ with $c_{m-1}+c_m$ odd. The two fundamental irreps with $c_{m-1}=1$ or $c_m=1$ have dimension $2^{m-1}> 2n$, for every $m\geq 6$ and $n\in \{m+1,m+2\}$. Thus, every $\varrho\in\mathrm{Irr}_\H(\g{so}_{2m})$, $m\geq 4$, has $\deg\varrho>2n$, for $m\in\{n-2,n-1\}$, and we do not get any examples.
	\end{enumerate}

\emph{Case $\g{g} = \g{su}_n$.}

Now we consider the case $\g{g}=\g{su}_{n}$, $n\geq 2$. The maximal subalgebras $\g{s}(\g{u}_k\oplus\g{u}_{n-k})\cong\R\oplus\g{su}_k\oplus\g{su}_{n-k}$ with $k\in\{1,\dots, n-1\}$, $\g{so}_n$ and $\g{sp}_k$ with $k=2n$ yield symmetric pairs, so $b\neq 2$. For the Kronecker sum $\g{su}_p\kro\g{su}_q$ with $pq=n$, $p\geq 3$, $q\geq 2$, Lemma~\ref{lemma:su_kro_su} shows that $b\geq 3$. It remain to consider subalgebras of the form $\varrho(\g{f})$, where $\g{f}$ is a compact simple Lie algebra, $\varrho\in\mathrm{Irr}_\C(\g{f})$, and $\deg\varrho=n$. We can assume that $m:=\rank\g{f}\in\{\rank\g{su}_n-2,\rank\g{su}_n-1\}=\{n-3,n-2\}$. In other words, $m+2\leq \deg\varrho\leq m+3$.
	\begin{enumerate}[\rm(a)]
		\item If $\g{f}\in\{\g{so}_{2m+1},\g{sp}_m,\g{g}_2,\g{f}_4,\g{e}_7,\g{e}_8\}$, then any irrep of $\g{f}$ is self-dual, and hence $\mathrm{Irr}_\C(\g{f})=\emptyset$. The lowest dimensional irrep of $\g{f}=\g{e}_6$ has $\deg\varrho=27>9=m+3$. Thus, we do not get examples with $b\leq 2$ in these cases.
		\item $\g{so}_{2m}$, $m\geq 4$. Any irrep of complex type satisfies $\deg \varrho>m+3$, and hence we do not get examples.
		\item $\g{su}_{m+1}$, $m\geq 1$. There are no irreps of complex type such that $m+2\leq \deg\varrho\leq m+3$, so we do not get examples.
	\end{enumerate}

\emph{Case $\g{g} = \g{so}_n$.}

Finally we consider the case $\g{g}=\g{so}_{n}$, $n\geq 7$. In this case, the maximal subalgebras, listed in Table~\ref{table:maximal_of_classical}, are given up to conjugation by an element in $\oo{n}$. The subalgebras $\g{u}_{k}$ with $2k=n$ and $\g{so}_k\oplus\g{so}_{n-k}$ with $k\in\{1,\dots, n-1\}$ yield symmetric pairs, so $b\neq 2$. For the Kronecker sum $\g{so}_p\kro\g{so}_q$, with $q\geq p\geq 3$, $n=pq$, we know that $b\geq 3$ by Lemma~\ref{lemma:so_kro_so}. Similarly, for $\g{sp}_p\kro\g{sp}_q$, with $n=4pq$, we have $b\geq 3$ by Lemma~\ref{lemma:sp_kro_sp}. Finally we consider subalgebras of the form $\varrho(\g{f})$, where $\g{f}$ is a compact simple Lie algebra, $\varrho\in\mathrm{Irr}_\R(\g{f})$, and $\deg \varrho=n$. Let $k\in\mathbb{Z}$ such that $n=2k$ or $n=2k+1$, so that $\rank\g{g}=k$. We can assume that $m:=\rank\g{f}\in\{k-2,k-1\}$ or, in other words, $m+1\leq k=\rank\g{so}_n \leq m+2$. In particular, we can assume $\deg\varrho\leq 2(m+2)+1$.
	\begin{enumerate}[\rm(a)]
		\item If $\g{f}=\g{g}_2$, the only irrep with $\deg\varrho\leq 2(m+2)+1=9$ is the orthogonal irrep with $\deg\varrho=7$. This gives rise to the pair $\g{g}_2\subset\g{so}_7$, which is Type 5 in Table~\ref{TABLE:b1} so $b=1$. 

		\item If $\g{f}\in\{\g{f}_4,\g{e}_6,\g{e}_7,\g{e}_8\}$, the lowest dimensional irreps have, respectively, $\deg\varrho=26> 13=2(m+2)+1$, $\deg\varrho =27>17=2(m+2)+1$, $\deg\varrho=56>19=2(m+2)+1$, and $\deg\varrho=248>21=2(m+2)+1$, so in none of these cases we get examples.
        
		\item $\g{f}=\g{su}_{m+1}$, $m\geq 1$. The only orthogonal irreps with $\deg\varrho\leq 2(m+2)+1$ correspond to the triples $(m,\varrho,\deg\varrho)\in\{(1,\varrho_{(2)},3), (1,\varrho_{(4)},5),(1,\varrho_{(6)},7),(2,\varrho_{(1,1)}, 8), (3,\varrho_{(0,1,0)},6)\}$. The only admissible ones correspond to the pairs $\{\g{so}_3\subset\g{so}_5, \g{so}_3\subset\g{so}_7,\g{su}_3\subset\g{so}_8\}$. The first one is pair-isomorphic to Type 11 in Table~\ref{TABLE:b1} so $b=1$. The second one satisfies $b(\g{so}_3\subset\g{so}_7)\geq 8$ by taking $\g{k}=\g{so}_{6}$ in Lemma~\ref{lem:b_subalgebra_k}. The last case satisfies $b(\g{su}_3\subset\g{so}_8)\geq 3$, in view of Proposition~\ref{prop:su3_so8}.
        
		\item $\g{f}=\g{sp}_m$, $m\geq 2$. The only orthogonal irrep with $\deg\varrho\leq 2(m+2)+1$ appears when $m=2$, and corresponds to the irrep $\varrho_{(0,1)}$ of $\g{sp}_2$, with $\deg\varrho_{(0,1)}=5$. But $m=2=\rank\g{so}_5$, so we do not get any example. 
        
		\item $\g{f}=\g{so}_{2m}$, $m\geq 4$. The only orthogonal irreps with $\deg\varrho\leq 2(m+2)+1$ are the fundamental representations $\varrho_{(1,0,\dots,0)}$, for each $m\geq 4$, but these satisy $\deg\varrho=2m$, so they do not provide new examples.
        
		\item $\g{f}=\g{so}_{2m+1}$, $m\geq 3$. The only orthogonal irreps with $\deg\varrho\leq 2(m+2)+1$ arise with $m=3$, and satisfy $\deg\varrho_{(1,0,0)}=7$ and $\deg\varrho_{(0,0,1)}=8$. The former is not admissible since $m=3=\rank\g{so}_7$, whereas the latter is the spin representation, which yields the pair $\g{so}_7\subset\g{so}_8$, this is Type 1 in Table~\ref{TABLE:b1} so $b=1$. \qedhere
	\end{enumerate}
\end{proof}

Now we consider the non-simple case.

\begin{lemma}\label{LEM:g_non_simple}
Let $\g{g}$ be a non-simple compact Lie algebra and $\g{h}\subset\g{g}$ a maximal Lie subalgebra such that the pair $\g{h}\subset\g{g}$ is reduced and $\dim\g{g}-\dim\g{h}>2$. Then the pair $\g{h}\subset\g{g}$ satisfies $b\neq 2$.
\end{lemma}

\begin{proof}
First we need to recall the classification of maximal subalgebras of non-simple Lie algebras. Dynkin derived a result that describes the maximal subalgebras of complex semisimple Lie algebras which are not necessarily simple, see~\cite[Theorem~15.1, p.~235]{Dynkin:max}. As observed in~\cite[Theorem~2.1]{kollross}, a direct adaptation of his proof yields an analogous result for (not necessarily simple) compact Lie algebras, which we explain now.

A non-simple compact Lie algebra $\g{g}$ is of the form $\g{g}=\g{g}_0\oplus\g{g}_1\oplus\dots\oplus\g{g}_s$, where each $\g{g}_i$, $i\in\{0,\dots, s\}$, is an ideal of $\g{g}$,  $\g{g}_0=Z(\g{g})$ is abelian, and each $\g{g}_i$, $i\in\{1,\dots, s\}$, is simple. Let $\g{h}$ be a maximal subalgebra of $\g{g}$. Then either $\g{h}$ is equal to
\begin{equation}\label{EQ:abelian}
\biggl(\bigoplus_{\substack{i=0\\ i\neq j}} \g{g}_i\biggr)\oplus\g{h}_j,
\end{equation}
where $\g{h}_j$ is a maximal subalgebra of $\g{g}_j$, for some $j\in\{0,\dots, s\}$, or $\g{h}$ is equal to
\begin{equation}\label{EQ:non_reduced}
\biggl(\bigoplus_{\substack{i=0\\ i\neq j,k}}\g{g}_i\biggr)\oplus\Delta_\sigma(\g{g}_j,\g{g}_k),
\end{equation}
where $j,k\in\{1,\dots, s\}$, $j\neq k$, $\sigma\colon\g{g}_j\to\g{g}_k$ is a Lie algebra isomorphism, and 
\[
\Delta_\sigma(\g{g}_j,\g{g}_k)=\{(x,\sigma(x))\in\g{g}_j\oplus\g{g}_k: x\in\g{g}_j\}
\]
is a maximal diagonal subalgebra of $\g{g}_j\oplus\g{g}_k$.

Now we prove the claim in the statement. As we observed in Remark~\ref{REM:h_maximal_g_simple}, the subalgebras of the form~\eqref{EQ:abelian} are not reduced for a non-simple $\g{g}$. Similarly, the subalgebras of the form~\eqref{EQ:non_reduced} are also not reduced when $\g{g}$ has more than two summands. Since the pair $\g{h}\subset\g{g}$ is assumed to be reduced, we must have that $\g{g}$ only has two ideals, which are simple, and $\g{h}\subset\g{g}$ equals $\Delta_\sigma(\g{g}_1,\g{g}_2)\subset\g{g}_1\oplus\g{g}_2$, for some Lie algebra isomorphism $\sigma\colon\g{g}_1\to\g{g}_2$. This is a particular case of \eqref{EQ:non_reduced}.  The automorphism $(\id,\sigma^{-1})$ of $\g{g}_1\oplus \g{g}_1$ induces a pair isomorphism between $\g{h}\subset \g{g}=\g{g}_1\oplus \g{g}_2$ and the pair $\Delta \g{g}_1 \subset \g{g}_1\oplus \g{g}_1$.  This pair is symmetric and hence it has $b\neq 2$ by~\cite{DGM}.
\end{proof}


\section{Non-maximal subalgebras}\label{sec:triples}

In this section we deal with non-maximal subalgebras $\g{h}\subset\g{g}$. Our main goal is to prove Propositions~\ref{prop:fiber_1_base_maximal} and~\ref{prop:fiber_b_1}, which provide the necessary information for the $b$ of a non-maximal $\g{h}\subset \g{g}$. In combination with Theorem~\ref{thm:maximal_b_neq_2}, this will allow us to prove Theorem~\ref{thm_classification_b_2}. 

Note that if $\g{h}$ is a non-maximal subalgebra of $\g{g}$, we can find an intermediate subalgebra yielding a so-called triple $\g{h}\subsetneq\g{k}\subsetneq\g{g}$.
Triples of Lie algebras $\g{h}\subset\g{k}\subset\g{g}$ are naturally associated with triples of compact Lie groups $H<K<G$, which in turn induce a so-called homogeneous fibrations $K/H\to G/H\to G/K$. For this reason we may call $\g{h}\subset\g{g}$, $\g{k}\subset\g{g}$ and $\g{h}\subset\g{k}$ the total space pair, the base space pair and the fiber space pair, respectively.

We need to recall the notion of fatness coindex of a triple, which was recently introduced in \cite{DDGR24}, and some of its properties. Throughout this section, given a triple $\g{h}\subset\g{k}\subset\g{g}$ of compact Lie algebras and an $\ad(\g{g})$-invariant metric on $\g{g}$ we denote
\[
\mathfrak{m}:=\mathfrak{h}^\perp \cap\mathfrak{k}, \qquad \mathfrak{p}:= \mathfrak{k}^\perp.
\]

\begin{definition}\label{DEF:F_triple}
Given a nested triple of Lie algebras $\g{h}\subsetneq\g{k}\subsetneq\g{g}$, we define the fatness coindex $f(\g{h}\subset\g{k}\subset\g{g})$ of the triple as:
$$
f(\g{h}\subset\g{k}\subset\g{g})=\max\{ \max_{x\in\g{p}\setminus\{0\}}\dim Z_{\g{m}}(x) , \max_{y\in\g{m}\setminus\{0\}}\dim Z_{\g{p}}(y)\}.
$$
We may  simply write $f$ when there is no risk of confusion.
\end{definition}

We emphasize that the fatness coindex $f$ of a triple does not depend on the chosen $\ad(\g{g})$-invariant \cite[Lemma~2.4]{DDGR24}. 

Among triples we have the following relation, see~\cite{KerrTapp}. We say that $\g{h}\subset\g{k}\subset\g{g}$ and $\g{h}'\subset\g{k}'\subset\g{g}'$ are \emph{triple-isomorphic} if there is a Lie algebra isomorphism $\varphi\colon \g{g}\to\g{g}'$ such that $\varphi(\g{k})=\g{k}'$ and $\varphi(\g{h})=\g{h}'$. Throughout this section all triples will be consider up to triple-isomorphism. We will also only consider \emph{reduced} triples, i.e.\ those where the three Lie algebras do not share a common nontrivial ideal. Note however that reduced triples might have
non-reduced base or fiber pairs. For this reason, throughout this section we will say that a (possibly non-reduced) pair $\g{h}'\subset\g{g}'$ is of Type~$X$ (with $1\leq X\leq 16$) if $\g{h}'\subset\g{g}'$ is pair-isomorphic to $\g{h}\oplus\g{a}\subset\g{g}\oplus\g{a}$ where $\g{h}\subset\g{g}$ is the pair of Type $X$ in Table~\ref{TABLE:b1} and $\g{a}$ is some (possibly trivial) Lie algebra.

We will use the following observations.

\begin{lemma}[Lemma~2.3 in \cite{DDGR24}]\label{LEM:f_and_b}
For any triple $\g{h}\subset\g{k}\subset\g{g}$ the following holds:
$$
b(\g{h}\subset\g{g})\geq f(\g{h}\subset\g{k}\subset\g{g}) +1.
$$
\end{lemma}

\begin{lemma}[Lemma~2.5 in \cite{DDGR24}]\label{LEM:f_1_dimensions}
Let $\g{h}\subset\g{k}\subset\g{g}$ be a triple.
\begin{enumerate}[\rm(1)]
\item If $f=0$, then $\dim\g{p}$ is even and $\dim\g{m}\leq\dim\g{p}-1$.
\item If $f=1$, then $\dim\g{p}$ is odd and $\dim\g{m}\leq\dim\g{p}$.
\end{enumerate}
\end{lemma}

The goal of this section is to prove the following two results.

\begin{proposition}\label{prop:fiber_1_base_maximal}
Let $\g{h}\subset\g{k}\subset\g{g}$ be a reduced triple with $b(\g{k}\subset\g{g})=b(\g{h}\subset\g{k})=1$, $\dim \g{g} - \dim\g{h} > 2$, and with $\g{k}$ maximal in $\g{g}$. Then the total space pair satisfies $b(\g{h}\subset\g{g})=2$ if and only if it is pair-isomorphic to one of the following:
\begin{enumerate}[\rm(1)]
\item $\Delta \g{so}_3 \subset\g{so}_3\oplus\g{so}_3\oplus\g{so}_3$,
\item $\g{t}^2 \subset\g{su}_{3} $, or
\item $\g{g}_2\subset\g{so}_{8}$.
\end{enumerate}
\end{proposition}

\begin{proposition}\label{prop:fiber_b_1}
Let $\g{h}\subset\g{k}\subset\g{g}$ be a triple whose total space pair has $b(\g{h}\subset\g{g})=2$. Then the fiber pair has $b(\g{h}\subset\g{k})=1$. 
\end{proposition}

With these two propositions and Theorem~\ref{thm:maximal_b_neq_2} we can prove Theorem~\ref{thm_classification_b_2}.

\begin{proof}[Proof of Theorem~\ref{thm_classification_b_2}] 
Let $\g{h}\subset\g{g}$ be a reduced pair with $b= 2$. By Theorem~\ref{thm:maximal_b_neq_2}, the inclusion is not maximal. Thus, we can choose $\g{k}$ to be some intermediate algebra $\g{h}\subset\g{k}\subset\g{g}$ which is maximal in $\g{g}$. Note also that by Lemma~\ref{lemma:nested} we have $b(\g{k}\subset\g{g})\leq b(\g{h}\subset\g{g})=2$, and since the inclusion $\g{k}\subset\g{g}$ is maximal we deduce from Theorem~\ref{thm:maximal_b_neq_2} that $b(\g{k}\subset\g{g})=1$. By Proposition~\ref{prop:fiber_b_1} the fiber has $b(\g{h}\subset\g{k})=1$. Note that the triple is reduced since the total space pair is reduced by assumption. Summarizing, the triple $\g{h}\subset\g{k}\subset\g{g}$ satisfies the conditions of Proposition~\ref{prop:fiber_1_base_maximal}, hence the total space pair $\g{h}\subset\g{g}$ must be one of $\Delta \g{so}_3 \subset\g{so}_3\oplus\g{so}_3\oplus\g{so}_3$, $\g{t}^2 \subset\g{su}_{3} $, or $\g{g}_2\subset\g{so}_{8}$, as claimed.
\end{proof}

Now we give the proofs of Propositions~\ref{prop:fiber_1_base_maximal} and \ref{prop:fiber_b_1}.

\begin{proof}[Proof of Proposition~\ref{prop:fiber_1_base_maximal}]
If $\g{h}\subset\g{g}$ satisfies $b=2$, then by Lemma~\ref{LEM:f_and_b} we know that the triple $\g{h}\subset\g{k}\subset\g{g}$ has $f\in\{0,1\}$. We will examine all such triples and determine whether the total space pair has $b=2$. We treat each case $f\in\{0,1\}$ separately.

Suppose first that $f=0$. These triples have been classified by Berard-Bergery in \cite[Théorèmes~1 and~2]{B75}. The ones with $b(\g{h}\subset\g{k})=b(\g{k}\subset\g{g})=1$, $\g{k}$ maximal in $\g{g}$, and $b(\g{h}\subset\g{g})>1$ can be extracted from there, but also via the following alternative argument. If $\dim\g{k}-\dim\g{h}=1$, then by~\cite[Théorème~1]{B75}, $\g{k}=Z_\g{g}(T)=\g{h}\oplus\R T$, for some nonzero $T\in\g{k}$. Taking into account that $\g{k}$ is maximal in $\g{g}$ and $b(\g{k}\subset\g{g})=1$, and assuming $\g{k}\subset\g{g}$ to be reduced, Table~\ref{TABLE:b1} only gives the pair $\g{k}=\g{u}_n\subset\g{su}_{n+1}=\g{g}$, but then $\g{h}=\g{su}_{n}\subset\g{su}_{n+1}=\g{g}$ has $b=1$, which contradicts the assumption $b(\g{h}\subset\g{g})=2$. If $\g{k}\subset\g{g}$ is non-reduced, but the triple $\g{k}\subset\g{h}\subset\g{g}$ is reduced, the latter must be of the form $\g{h}\subset \g{h}\oplus\R T\subset \widehat{\g{g}}\oplus\R T$, with $\g{h}$ maximal in the ideal $\widehat{\g{g}}$ of $\g{g}$; however, $T$ commutes with $\g{h}^\perp\subset\widehat{\g{g}}$, and hence $b(\g{h}\subset\g{g})=\dim\g{g}-\dim\g{h}>2$, which again contradicts $b(\g{h}\subset\g{g})=2$. If $\dim \g{k} -\dim \g{h}>1$ then the base space pair $\g{k}\subset\g{g}$ is symmetric by \cite[Lemme~16]{B75}. By \cite[Theorem~F]{DGM}, the homogeneous space $G/H$ associated to the total space pair $\g{h}\subset\g{g}$ has a homogeneous metric of $\sec>0$. Looking up the classification of these spaces~\cite{WZ:crelle}, and discarding those with a normal metric of $\sec>0$ (i.e.\ those with $b(\g{h}\subset\g{g})=1$), we get the following list of possible triples $\g{h}\subset\g{k}\subset\g{g}$:

\begin{enumerate}
\item $\g{t}^2\subset\g{u}_2\subset\g{su}_{3}$,
\item $\g{u}_{p,q}^1\subset\g{u}_2\subset\g{su}_{3}$, $pq>0$, where the inclusion $\g{u}_{p,q}^1\subset\g{u}_2$ is given by $x\mapsto \diag(px,qx)$,
\item $\g{u}_1\oplus\g{u}_{p,q}^1\subset\g{u}_1\oplus\g{u}_2\subset\g{u}_{3}$,  $pq>0$, where 
$\g{u}_{p,q}^1\subset\g{u}_2$ is given by $x\mapsto \diag(px,qx)$,
\item $\g{sp}_{1}^3\subset\g{sp}_2\oplus\g{sp}_1\subset\g{sp}_{3}$,
\item $\g{spin}_{8}\subset\g{spin}_9\subset\g{f}_4$.
\end{enumerate}
In case (1) the total space pair $\g{t}^2\subset\g{su}_{3}$ has $b=2$ by Lemma~\ref{lemma:flag}. In cases (2) and (3) the total space has $b>2$ by Lemma~\ref{lemma:b_Habelian}. In cases (4) and (5) the total space has $b=4$ and $8$, respectively, by Lemma~\ref{lemma:flag}. Thus, if $f=0$ we only get the pair $\g{t}^2\subset\g{su}_{3}$ with $b=2$.

Suppose now that $f=1$. Then by Lemma~\ref{LEM:f_1_dimensions} the dimension of $\g{p}$ is odd, and so is $\dim \g{g}-\dim\g{k}$. Since $b(\g{k}\subset\g{g})=1$ and $\g{k}\subset \g{g}$ is maximal, the (possibly non-reduced) pair $\g{k}\subset\g{g}$ must belong to one of the following Types from Table~\ref{TABLE:b1}: 1 (with $n\geq 1$ odd), 5, or 11.
For Types 1 and 5 a classification of the allowed triples has been given in \cite[Theorem~5.1]{DDGR24}; for convenience we recall the possibilities for the total space pair $\g{h}\subset\g{g}$, which by assumption satisfies $\dim\g{g}-\dim\g{h}>2$:
\begin{enumerate}
\item $\g{so}_{2}\subset\g{so}_{4}$,
\item $\{0\}\subset\g{so}_{4}$,
\item $\g{u}_{1} \subset\g{u}_1\oplus\g{so}_4$, where $\g{u}_1$ has nontrivial projection into all factors of $\g{u}_1\oplus\g{so}_4$,
\item $\Delta\g{so}_3\subset\g{so}_3\oplus\g{so}_3\oplus\g{so}_3$,
\item $\g{su}_{3} \subset \g{so}_{7}$, or
\item $\g{g}_2\subset\g{so}_{8}$.
\end{enumerate}
In cases (1), (2) and (3) the subalgebra $\g{h}$ is abelian so $b(\g{h}\subset\g{g})>2$ by Lemma~\ref{lemma:b_Habelian}. The pair (5) has $b>2$ by \cite[Lemma~4.4]{DDGR24}. Finally, pairs (4) and (6) have $b=2$ by \cite[Remark~1.2]{DGM} and \cite[Lemma~4.3]{DDGR24}, respectively. 

It remains to consider the case where the (possibly non-reduced) pair $\g{k}\subset\g{g}$ is of Type~11.  
Then the triple is of the form $\g{h}\subset\g{a}\oplus\g{so}_3^{\max}\subset\g{a}\oplus\g{so}_{5}$ for some Lie algebra $\g{a}$, where $\g{h}$ does not share the ideal $\g{a}$ with $\g{a}\oplus\g{so}_3^{\max}$. There are various possibilities for the fiber pair $\g{h}\subset\g{a}\oplus\g{so}_3^{\max}$ with $b=1$.

If $\g{a}$ is trivial, then the only possibilities are $\g{h}\in\{0,\g{u}_{1}\}$, so $b(\g{h}\subset\g{g})>2$ by Lemma~\ref{lemma:b_Habelian}. If $\g{a}$ is nontrivial, then we get the following possibilities:
\begin{enumerate}
\item $\Delta\g{u}_1\subset\g{u}_1\oplus\g{so}_3^{\max}\subset\g{u}_1\oplus\g{so}_{5}$, i.e.\ the fiber pair is of Type 14,
\item $\Delta\g{so}_3\subset\g{so}_3\oplus\g{so}_3^{\max}\subset\g{so}_3\oplus\g{so}_{5}$, i.e.\ the fiber pair is of Type 1 ($n=3$),
\item $\Delta\g{u}_2\subset\g{su}_3\oplus\g{so}_3^{\max}\subset\g{su}_3\oplus\g{so}_{5}$, i.e.\ the fiber pair is of Type 13,
\item $\Delta\g{sp}_1\oplus\g{sp}_n\subset\g{sp}_{n+1}\oplus\g{so}_3^{\max}\subset\g{sp}_{n+1}\oplus\g{so}_{5}$, for $n\geq 1$, i.e.\ the fiber pair is of Type~16. Note that $\dim\g{m}=4n+3$ and $\dim\g{p}=7$, so by Lemma~\ref{LEM:f_1_dimensions} we have $f>1$ for $n>1$; thus we only need to consider the triple $\Delta\g{sp}_1\oplus\g{sp}_1\subset\g{sp}_{2}\oplus\g{so}_3^{\max}\subset\g{sp}_{2}\oplus\g{so}_{5}$.
\end{enumerate}
We claim that all of the total space pairs have $b>2$. In case (1) $\g{h}$ is abelian, so $b>2$ by Lemma~\ref{lemma:b_Habelian}. For the rest of cases we use Lemma~\ref{lem:b_subalgebra_k}. In case (2)  we take $\g{k}$ subalgebra $\g{k}=\g{so}_3\oplus\g{so}_4\subset\g{so}_3\oplus\g{so_5}$, which is a symmetric pair of rank one; hence by Lemma~\ref{lem:b_subalgebra_k} we have $b\geq 4$. In case (3) we take $\g{k}=\g{su}_3\oplus\g{so}_4\subset\g{su}_3\oplus\g{so_5}$, which is again a symmetric pair of rank one; in this case Lemma~\ref{lem:b_subalgebra_k} yields $b\geq 8$. For case (4) take $\g{k}=\g{sp}_2\oplus(\g{so}_3\oplus\g{so}_2)\subset\g{sp}_2\oplus\g{so}_5$, which is a symmetric pair of rank two; here Lemma~\ref{lem:b_subalgebra_k} tells us that $b\geq 5$.
\end{proof}

\begin{proof}[Proof of Proposition~\ref{prop:fiber_b_1}]
Let $\g{h}\subset\g{k}\subset\g{g}$ be a triple with $b(\g{h}\subset\g{g})=2$. Assume by contradiction that $b(\g{h}\subset\g{k})\geq 2$. By~\cite[Lemme~6]{B75} we have $f\neq 0$, and hence Lemma~\ref{LEM:f_and_b} implies $f=1$. Since $b(\g{h}\subset\g{k})\geq 2$, there exist linearly independent vectors $X$, $Y\in\g{m}$ with $[X,Y]=0$. Consider the map $\varphi\colon \g{p}\to\g{p}$, $\varphi(Z)=[X,Z]$. It must have trivial kernel, for otherwise there would exist $Z\in\g{p}$ such that $[X,Z]=0$, but one also has $[X,X]=[X,Y]=0$, and hence $\dim Z_{\g{m}\oplus\g{p}}(X)\geq 3$, contradicting $b(\g{h}\subset\g{g})=2$. Let $\mathbb{S}^k$ denote the unit sphere of $\g{p}$. By Lemma~\ref{LEM:f_1_dimensions}, since $f=1$, then $\dim\g{p}$ is odd and hence $k$ is even. Noting that $\langle \varphi(Z),Z\rangle=0$ for all $Z\in\g{p}\setminus\{0\}$, we have that $\varphi\vert_{\mathbb{S}^k}\colon\mathbb{S}^k\to\g{p}$ is a nonvanishing vector field on an even-dimensional sphere, which is impossible. Therefore, we must have $b(\g{h}\subset\g{k})=1$.
\end{proof}


\section{From pairs of Lie algebras to homogeneous spaces}\label{sec:algebras_groups}

Having completed the proof of Theorem~\ref{thm_classification_b_2}, we now promote this to a proof of our main theorem, Theorem~\ref{thm:main}. 

\begin{proof}[Proof of Theorem~\ref{thm:main}] Suppose $\bar G$ is a compact connected Lie group and $\bar H<\bar G$ is a closed subgroup for which $\bar G$ acts effectively on $\bar G/\bar H$, a simply connected $n$-manifold with $n\geq 3$. Assume in addition that $\bar G/\bar H$ admits a normal metric of $\operatorname{Ric}_2 > 0$, but that it does not admit a metric with $\sec > 0$.  Then the corresponding Lie algebras $\g{h}\subset \g{g}$ must be pair-isomorphic to one of the three pairs of  Theorem~\ref{thm_classification_b_2}. It follows that the universal cover $G$ of $\bar G$ is one of $\su{3}$, $\su{2}^3$, or $\spin{8}$.  Letting $H$ be the connected subgroup of $G$ with Lie algebra $\g{h}$, we conclude that $H$ is given by $\mathsf{T}^2$, $\Delta \su{2}$,  or $ \gg$, respectively, as given in the statement of Theorem \ref{thm:main}. The third column of Table~\ref{table:main} now follows easily.

It remains to determine the fourth column of Table~\ref{table:main}. Since by assumption $\bar{G}$ acts effectively on $\bar{G}/\bar{H}$, and $G$ is the universal cover of $\bar{G}$, it follows that $\bar{G}$ is isomorphic to $G/C$, where $C$ is the ineffective kernel of the $G$-action on $G/H$, i.e.\ the subgroup of $G$ consisting of elements acting trivially on $G/H$. As is well known, $C$ is equal to the largest common normal subgroup of $H$ and $G$.  We conclude the proof by determining this normal subgroup in each of the three cases.

First, when $G=\su{3}$, we note that $\su{3}$ is simple so all proper normal subgroups must be finite and contained in the center $Z(\su{3})\cong \mathbb{Z}_3$.  As the center is contained in all maximal tori, then $\mathbb{Z}_3\subset \mathsf{T}^2=H$, so $C = \mathbb{Z}_3$ in this case, see also \cite[Table~1]{WZ:crelle}.

Second, when $G = \su{2}^3$, the group $H=\Delta\su{2}$ is simple, so all proper normal subgroups are contained in the center $Z(\Delta \su{2})= \{\pm (\id,\id,\id)\}\cong \mathbb{Z}_2$.  Since $\{\pm (\id,\id,\id)\}\in Z(\su{2}^3)$, it is a common normal subgroup.  The only larger normal subgroup of $\Delta\su{2}$ is $\Delta\su{2}$ itself, but $H$ is not normal in $G$.  Thus, $C = \mathbb{Z}_2$.

Finally, when $G= \spin{8}$, we note that $H=\gg$ is simple, so all proper normal subgroups are contained in the center $Z(\gg) = \{1\}$.  As $H$ itself is not normal in $G$, we conclude $C = \{1\}$ in this case.
\end{proof}

We conclude by proving Corollary \ref{cor:main}.  As explained in the introduction, all that remains is computing the normalizers for each of the three pairs $(G,H)$ in Table \ref{table:main}.

\begin{proof}[Proof of Corollary \ref{cor:main}] 

To complete the proof of Corollary~\ref{cor:main} we need to compute the fifth column in Table~\ref{table:main}.  In the notation of the previous proof, we determine the possibilities for $N_{G}(H)/H$ in each of the three cases.

In the first case, when $G/H = \su{3}/\mathsf{T}^2$, we find that $N_{G}(H)/H$ is the Weyl group of $\su{3}$, so is isomorphic to $S_3$, see also \cite[Table~1]{WZ:crelle}. 

In the second case, when $G/H = \su{2}^3/\Delta\su{2}$, we first note that the centralizer $Z_{\su{2}^3}(\Delta \su{2}) = Z(\su{2}^3) = \mathbb{Z}_2^3.$  Now, given any $n\in N_{G}(H)$, conjugation by $n$ is an automorphism of $H\cong \su{2}$.  As all automorphisms of $\su{2}$ are inner, there is an element $h\in H$ for which conjugation by $n$ and conjugation by $h$ induce the same automorphism of $H$.  Then the element $nh^{-1}$ commutes with $H$, that is, $nh^{-1}\in Z_{G}(H)$.  It follows that $N_{G}(H)/H \cong Z_{G}(H)/Z(H) \cong \mathbb{Z}_2^2$.  

Finally, in the last case, when $G/H = \spin{8}/\gg$, the only automorphisms of $H = \gg$ are inner.  Thus, $N_{G}(H)/H \cong Z_{G}(H)/Z(H)$ as the previous case.  The group $\gg$ is centerless, so we need only determine $Z_{G}(H)$.   We claim it is equal to $\mathbb{Z}_2^2\cong Z(G)$.   Of course, $ Z(G)\subset Z_{G}(H)$, so we need only prove the reverse inclusion.  It is sufficient to show that $Z_{\so{8}}(\gg) = Z(\so{8})$.  But when the standard representation of $\so{8}$ on $\mathbb{R}^8$ is restricted to $\gg$, it splits as a sum of a trivial representation and the standard representation $\mathbb{R}^7$ of $\gg$, and an element $z\in Z_{\so{8}}(\gg)$ must preserve this splitting.  As $\mathbb{R}^7$ is odd-dimensional, the action by $z$  must have an eigenvector on $\mathbb{R}^7$ and since the action by $\gg$ on $\mathbb{R}^7$ is transitive on the unit sphere, all nonzero vectors in $\mathbb{R}^7$ must be eigenvectors of $z$.  It follows that $z = \pm \id$ on $\mathbb{R}^7$.  As $z\in \so{8}$ implies $\det z = 1$, we conclude that $z = \pm \id$ on $\mathbb{R}^8$.  Thus, $z = \pm I\in \so{8}$, so $z\in Z(\so{8})$.  This completes the proof that $N_{H}(G)/G\cong \mathbb{Z}_2^2$.  
\end{proof}

\begin{remark}\label{rem:quotients}
 For $G/H =\su{3}/\mathsf{T}^2$, the subgroups of $S_3$ are determined up to conjugacy by their orders.  It follows that $\su{3}/\mathsf{T}^2$ admits normal homogeneous quotients with fundamental group $\mathbb{Z}_2,\mathbb{Z}_3,$ and $S_3$, and that these spaces are unique up to $G$-equivariant isometry.  The $\mathbb{Z}_2$-quotient admits $\sec > 0$, but the other two nontrivial quotients cannot by Synge's Theorem.

 For $G/H = \su{2}^3/\Delta \su{2}$, the possible quotients are diffeomorphic to $\mathbb{R}P^3\times \mathbb{S}^3$, $\so{4}$, and $\mathbb{R}P^3\times \mathbb{R}P^3$.  To see this, one uses the fact that the $\su{2}^3$-action on $\mathbb{S}^3\times \mathbb{S}^3$ given by $(A,B,C)\ast (x,y) = (Ax B^{-1}, Cy B^{-1})$ is transitive with stabilizer $H$.  In particular, the action is linear, so descends to a transitive action on $\mathbb{R}P^3\times \mathbb{R}P^3$.  Thus, the isotropy group of this action must be a $4$-component extension of $\Delta \su{2}$.  Since we have shown that the maximal such extension has $4$-components, it follows that $G/N_{G}(H)$ is diffeomorphic to $\mathbb{R}P^3\times \mathbb{R}P^3$.  The two double covers (up to diffeomorphism) of $\mathbb{R}P^3\times \mathbb{R}P^3$ are diffeomorphic to $\mathbb{S}^3\times \mathbb{R}P^3$ and $\so{4} = (\mathbb{S}^3\times \mathbb{S}^3)/ \{\pm(\id,\id)\}$.

 Finally, when $G/H = \spin{8}/\gg$, the possible normal homogeneous quotients are diffeomorphic to $\mathbb{R}P^7\times \mathbb{S}^7$, $(\mathbb{S}^7\times \mathbb{S}^7)/\{\pm(\id,\id)\}$, and $\mathbb{R}P^7\times \mathbb{R}P^7$.  To prove this, one can use the fact that the transitive $\spin{8}$-action on $\mathbb{S}^7\times \mathbb{S}^7$ (with isotropy $\gg$) is linear, and then argue as in the case of $G/H = \su{2}^3/\Delta \su{2}$.

 We finally note that for $k \in \{3,7\}$, $\mathbb{R}P^k\times \mathbb{R}P^k$ is orientable and of even dimension.  The same, therefore, applies to any cover of this space.  Hence, by Synge's Theorem, none of these nontrivial quotients of $\mathbb{S}^k\times \mathbb{S}^k$, $k \in \{3,7\}$, can admit metrics of $\sec > 0$.
\end{remark}



\end{document}